\documentclass[a4paper,11pt]{article}

\usepackage{amsmath,amssymb,amsthm}
\usepackage{mathtools}
\usepackage{mathrsfs}
\usepackage{bbm}
\usepackage{stmaryrd}

\usepackage{graphics}
\usepackage{pifont}
\usepackage{epsfig}
\usepackage{graphicx}
\usepackage{tikz}
\usetikzlibrary{arrows.meta,decorations.pathreplacing,calc}

\definecolor{gammablue}{RGB}{0,114,189}
\definecolor{jgray}{gray}{0.92}
\definecolor{overlapblue}{RGB}{222,236,246}
\definecolor{plusorange}{RGB}{253,235,214}
\definecolor{plusline}{RGB}{230,140,40}

\usepackage{enumitem}
\usepackage{indentfirst}
\usepackage[labelsep=period,font=small]{caption}

\makeatletter
\renewcommand{\@seccntformat}[1]{\csname the#1\endcsname.\hspace{0.5em}}
\makeatother

\numberwithin{equation}{section}
\DeclarePairedDelimiter{\norm}{\lVert}{\rVert}
\DeclareMathOperator*{\esssup}{ess\,sup}

\usepackage[titles]{tocloft}

\usepackage{booktabs,tabularx}

\newtheorem{theorem}{Theorem}[section]
\newtheorem{lemma}[theorem]{Lemma}
\newtheorem{proposition}[theorem]{Proposition}

\newtheorem{definition}{Definition}[section]
\newtheorem{remark}{Remark}[section]

\usepackage[colorlinks=true,linkcolor=blue!65!black,
citecolor=blue!65!black,urlcolor=blue!65!black]{hyperref}

\begin{document}
	
\title{\bf Supersonic reacting flows in finite axisymmetric nozzles and local free jets with weak discontinuities}

\author{Hongbing Jiang \ \  Hanchun Yang \ \  Xuzhou Yang}

\date{}
\maketitle
	
{\small
\noindent{\bf Abstract.}
In this paper we investigate the steady axisymmetric supersonic reacting flows without swirl, governed by the three-dimensional steady Zeldovich--von Neumann--D\"oring (ZND) combustion equations, in finite nozzles whose wall is a small $C^{2}$ perturbation of a cylinder and in the jets issuing from their exits. Since heat release makes the reference flow non-constant, we keep the exact cylindrical flow near the symmetry axis and glue it to an outer annular solution through an energy functional, thereby avoiding estimates at the axis. Under uniform supersonicity and acoustic noninteraction conditions, this yields a unique $C^{1}$ flow throughout the nozzle without smallness of the reaction. One of the main difficulties lies in the attachment of the jet under the pressure compatibility condition. Classical $C^{1}$ attachment then requires a first-order compatibility condition, which heat release violates for a constant surrounding pressure. The idea is to construct the jet separately on the two sides of the incoming characteristic from the lip, an approach that yields a local jet with a $C^{2}$ free boundary. The jet is classical when the first-order condition holds. Otherwise, it is continuous and piecewise $C^{1}$, with a single weak discontinuity along that characteristic. We further derive a Riccati equation for the amplitude of this discontinuity at piecewise $C^1$ regularity. As a consequence, when the nozzle is a straight cylinder, the amplitude blows up when the discontinuity first reaches the axis, provided the jet extends that point.
\vspace{0.2cm}
		

\tableofcontents
		
\section{Introduction}
Supersonic flows through nozzles and the jets issuing from them are fundamental to jet engines and rocket technology, and their flow patterns were described by Courant and Friedrichs \cite[Chapter V]{Courant-Friedrichs1948}. In the diverging section of a nozzle, a supersonic gas continues to accelerate as the cross-section widens \cite[Section 5.3]{Anderson2021}, and what happens at the exit depends on the surrounding pressure. The nozzle is said to be underexpanded if its exit pressure exceeds the surrounding pressure and overexpanded if the exit pressure is lower. At the lip, an underexpanded nozzle produces expansion waves, whereas an overexpanded nozzle typically gives rise to oblique shocks. When the two pressures are equal, which we call the pressure compatibility condition at the lip, neither expansion waves nor shocks appear at the lip of a nonreacting nozzle \cite[Section 5.4]{Anderson2021}. Beyond the exit, the gas forms a free jet whose boundary has to be determined together with the flow \cite[Section 148]{Courant-Friedrichs1948}. When the pressure compatibility condition is violated, the waves generated at the lip are reflected at this boundary and lead to the diamond pattern observed in exhaust jets \cite[Section 5.6]{Anderson2021}. Close to the exit, an underexpanded jet is governed by a pattern of shocks and rarefaction waves, as shown by the experiments reviewed in \cite{Franquent2015}, while Zapryagaev, Kiselev and Gubanov \cite{Zapryagaev-Kiselev-Gubanov2018} experimentally investigated how the shock wave structure is formed and how the mixing layer develops along the jet.

In rocket and jet engines, however, exhaust nozzles are frequently axisymmetric, and the gas they carry may still be reacting. Active heat release makes the flow vary along streamlines even in a straight nozzle with a uniform inlet state, where a nonreacting flow would remain constant. In addition, the geometric source terms of the axisymmetric equations are singular at the symmetry axis. This paper studies supersonic reacting flows through finitely long three-dimensional axisymmetric nozzles and their continuation as free jets when the pressure compatibility condition holds at the lip. The existence of a classical flow throughout the nozzle is established first. We then show that heat release may prevent classical attachment of the jet at the lip, even for a straight nozzle in which a nonreacting flow would attach classically. The weak discontinuity that arises in this case is analysed as well, including its amplification near the symmetry axis.

\subsection{Governing equations and formulation of the problem}
Let $\mathbf{x} = (x_{1}, x_{2}, x_{3}) \in \mathbb{R}^{3}$ and $\mathbf{u} = (u_{1}, u_{2}, u_{3})^{\top}$ be the velocity. We assume that the flow is governed by the three-dimensional steady Zeldovich--von Neumann--D\"oring (ZND) combustion equations, which describe an inviscid gas undergoing a one-step irreversible exothermic reaction and read
\begin{equation}\label{three-dimensional-Euler}
\begin{cases}
\nabla \cdot (\rho \mathbf{u}) = 0,\\
\nabla \cdot \bigl(\rho \mathbf{u} \otimes \mathbf{u} + p I_{3}\bigr) = 0,\\
\nabla \cdot \bigl((\rho E + p) \mathbf{u}\bigr) = 0,\\
\nabla \cdot (\rho \mathbf{u} Z) = - \rho \varphi(T)Z.
\end{cases}
\end{equation}
Here $\rho$ denotes the density, $p = p(\rho, S)$ means the pressure, $S$ is the entropy, $E =|\mathbf{u}|^{2}/2 + \mathfrak{e} + \mathfrak{q}_{0} Z$ represents the total energy, $\mathfrak{e} = \mathfrak{e}(\rho, S)$ stands for the specific internal energy, $Z \in [0,1]$ corresponds to the fraction of unburnt gas in the mixture, and all of them are functions of the Cartesian coordinates $\mathbf{x}$. $I_{3}$ is the $3 \times 3$ identity matrix, and the differential operators are taken with respect to $\mathbf{x}$. The positive constant $\mathfrak{q}_{0}$ represents the binding energy per unit mass of unburnt gas. $T$ refers to the temperature, and $\varphi(T)$ is an ignition function. For the polytropic gas, the state equation is
\begin{equation}\label{StateEqs}
p = \mathcal{A}(S) \rho^{\gamma}, \quad \mathcal{A}(S) = (\gamma - 1) \exp\left\{\frac{S - S_{0}}{c_{\nu}}\right\}, \quad \mathfrak{e} = c_{\nu}T, \quad T = \frac{p}{R_{g} \rho}, \quad \gamma = 1 + \frac{R_{g}}{c_{\nu}},
\end{equation}
where $S_{0}$ is an appropriate positive constant, $c_{\nu} > 0$ represents the specific heat at constant volume, and $\gamma \in (1,3)$ denotes the adiabatic constant. The sound velocity and the specific enthalpy of the ideal polytropic gas are
\begin{equation}\label{Sound}
c \doteq \sqrt{\partial_{\rho} p(\rho,S)} = \sqrt{\frac{\gamma p}{\rho}} = \sqrt{c_{\nu} \gamma(\gamma - 1)T}, \quad \mathfrak{h} \doteq \mathfrak{e} + \frac{p}{\rho} = \frac{\gamma p}{(\gamma - 1) \rho} = \frac{c^{2}}{\gamma - 1}.
\end{equation}

The ZND system is a basic model coupling the compressible Euler equations with a one-step irreversible exothermic reaction, and we refer to \cite{Courant-Friedrichs1948} and \cite[pp. 5--8]{Majda1984} for its physical background. It has been studied extensively, and we recall the results most relevant to this paper. For the one-dimensional Cauchy problem, weak solutions of small total variation were constructed locally in time by Ying and Wang \cite{Ying-Wang1981} and by Dafermos and Hsiao \cite{Dafermos-Hsiao1982}, and then globally by Chen and Wagner \cite{Chen-Wagner2003}. The effect of a boundary was considered in the piston problem, where the flow is driven by a moving piston \cite{Ding2017, Hu-Kuang2023, Kuang-Zhao2020, Lai2019}. Closer to the present work are two-dimensional steady supersonic flows, in which, as here, the flow direction plays the role of time evolution. Chen, Xiao and Zhang \cite{Chen-Xiao-Zhang2014} constructed entropy solutions containing a detonation wave attached to a Lipschitz wedge, and Chen, Kuang and Zhang \cite{Chen-Kuang-Zhang2017} extended the study to supersonic flows past Lipschitz bending walls. Contact discontinuities were then included, first over a Lipschitz wall by Xiang, Zhang and Zhao \cite{Xiang-Zhang-Zhao2018} and then in finitely long nozzles by Gao et al. \cite{Gao2025}. These results are two-dimensional and mostly concern entropy solutions of small total variation. In contrast, the present paper deals with a three-dimensional axisymmetric nozzle, where the reacting background is not constant and the symmetry axis introduces singular coefficients. The solutions are classical in the nozzle, and in the jet they are piecewise $C^{1}$ with at most one weak discontinuity.

We consider a nozzle which is a small $C^{2}$ perturbation of a circular cylinder,
\begin{equation}\label{three-dimensional-nozzle}
\mathcal{N}_{f} = \big\{\mathbf{x} \in \mathbb{R}^{3} : 0 < x_{1} < L, \quad x_{2}^{2} + x_{3}^{2} < f(x_{1})^{2} \big\}, \quad f(x_{1}) = R_{0} + \varepsilon \varpi(x_{1}),
\end{equation}
with the entrance $\mathcal{N}_{\text{in}}$, lateral wall $\mathcal{N}_{\text{w}}$, and exit $\mathcal{N}_{\text{e}}$ by
\begin{equation*}
\begin{aligned}
\mathcal{N}_{\text{in}} &= \big\{\mathbf{x} \in \mathbb{R}^{3} : x_{1} = 0, \quad x_{2}^{2} + x_{3}^{2} < R_{0}^{2}\big\},\\
\mathcal{N}_{\text{w}} &= \big\{\mathbf{x} \in \mathbb{R}^{3} : 0 < x_{1} < L, \quad x_{2}^{2} + x_{3}^{2} = f(x_{1})^{2}\big\},\\
\mathcal{N}_{\text{e}} &= \big\{\mathbf{x} \in \mathbb{R}^{3} : x_{1} = L, \quad x_{2}^{2} + x_{3}^{2} < f(L)^{2}\big\}.
\end{aligned}
\end{equation*}
Here $L, R_{0} > 0$ are fixed, $\varepsilon \geq 0$ is the perturbation parameter, and the prescribed perturbation profile $\varpi$ satisfies
\begin{equation}\label{wall-assumptions}
\varpi \in C^{2}([0, L]), \quad \varpi(0) = \varpi^{\prime}(0) = \varpi^{\prime \prime}(0) = 0, \quad \varpi^{\prime},\ \varpi^{\prime \prime} \geq 0, \quad \norm{\varpi}_{C^{2}([0, L])} \leq A_{L} < + \infty,
\end{equation}
where $A_{L}$ be a positive constant.

A uniform supersonic reacting flow arrives at the entrance $\mathcal{N}_{\text{in}}$ and slips along the upper wall $\mathcal{N}_{\text{w}}$, that is,
\begin{equation}\label{interior-boundary-conditions}
\begin{cases}
(\rho, \mathbf{u}, S, Z) = (\rho_{*}, u_{*} \mathbf{e}_{1}, S_{*}, Z_{*}), & \text{on} \quad \mathcal{N}_{\text{in}},\\
\mathbf{u} \cdot \mathbf{n}_{\text{w}} = 0, & \text{on} \quad \mathcal{N}_{\text{w}},
\end{cases}
\end{equation}
where $\mathbf{e}_{1} = (1, 0, 0)^{\top}$,~ $\rho_{*}, u_{*} > 0,~ 0 \leq Z_{*} \leq 1$, and $u_{*} > c_{*} = \sqrt{\gamma p_{*}/\rho_{*}}$ with $p_{*} = \mathcal{A}(S_{*}) \rho_{*}^{\gamma}$. The outward unit normal on the wall is
\begin{equation*}
\mathbf{n}_{\mathrm w} = \frac{\bigl(- f^{\prime}(x_{1}), x_{2}/f(x_{1}), x_{3}/f(x_{1})\bigr)^{\top}}{\sqrt{1 + f^{\prime}(x_{1})^{2}}}.
\end{equation*}
The conditions $f'(0)=f''(0)=0$ provide the zeroth- and first-order compatibility conditions at the entrance. We seek a solution of \eqref{three-dimensional-Euler}, \eqref{interior-boundary-conditions} which is regular in the Cartesian variables and satisfies
\begin{equation}\label{physical-solution}
\rho > 0, \quad T > 0, \quad 0 \leq Z \leq 1, \quad u_{1} > c \quad \text{in} \quad \mathcal{N}_{f}.
\end{equation}
The axial supersonic condition permits evolution in $x_{1}$.

Beyond the exit, a positive surrounding pressure $p_{a} \in C^{1}([L, L + L_{\mathfrak{g}}])$ is prescribed, where $L_{\mathfrak{g}} > 0$ is the length of the interval on which it is given and hence an upper bound for the length of the jet. We seek a length $0 < l \leq L_{\mathfrak{g}}$ and a positive profile $g(x_{1})$ such that the exterior jet occupies
\begin{equation}\label{three-dimensional-jet}
\mathcal{J}_{l}(g) = \big\{\mathbf{x} \in \mathbb{R}^{3} : L < x_{1} < L + l, \quad x_{2}^{2} + x_{3}^{2} < g(x_{1})^{2}\big\}.
\end{equation}
The gas satisfies \eqref{three-dimensional-Euler} in this region and takes the nozzle exit trace as its data at $x_{1} = L$. On the unknown lateral surface
\begin{equation*}
\mathcal{N}_{g} = \big\{\mathbf{x} \in \mathbb{R}^{3} : L < x_{1} < L + l, \quad x_{2}^{2} + x_{3}^{2} = g(x_{1})^{2}\big\},
\end{equation*}
we impose the material surface and pressure conditions, together with attachment at the nozzle lip
\begin{equation}\label{exterior-boundary-conditions}
\begin{cases}
\mathbf{u} \cdot \mathbf{n}_{g} = 0, \quad p = p_{a}(x_{1}), & \text{on} \quad \mathcal{N}_{g}, \\
g(L) = f(L),
\end{cases}
\end{equation}
where $\mathbf{n}_{g}$ is the outward unit normal. A constant $p_{a}$ represents a static atmosphere, and a variable $p_{a}$ an imposed pressure load. Then, we assume the pressure compatibility condition at the lip
\begin{equation}\label{pressure-value-matching}
p_{a}(L) = p_{B},
\end{equation}
that is, the zeroth-order compatibility condition for the attachment of the jet. Here $p_{B}$ represents the nozzle side pressure on the circular lip (see Figure \ref{fig-meridian}), which remains constant there for the axisymmetric flows considered below.

The flows inside and outside the nozzle, which correspond respectively to the boundary value problems \eqref{interior-boundary-conditions} and \eqref{exterior-boundary-conditions}, have been widely investigated for nonreacting flows. In infinitely long divergent nozzles, the geometric expansion keeps supersonic flows globally smooth. Chen and Qu \cite{Chen-Qu2014} established the global existence of two-dimensional isentropic irrotational flow solutions and a sufficient condition for vacuum formation. Xu and Yin \cite{Xu-Yin2015} obtained global supersonic potential flows in three-dimensional divergent nozzles with vacuum at infinity, and Wang and Xin \cite{Wang-Xin2015} constructed global smooth potential flows in infinite expanding planar nozzles. Nonisentropic rotational flows in a semi-infinite divergent duct were treated by Lai \cite{Lai2020}, and the global stability of supersonic flows in three-dimensional divergent nozzles for the steady Euler equations was proved by Xu and Yin \cite{Xu-Yin2021}. In finitely long nozzles, the stability of supersonic contact discontinuities was established in \cite{Huang-Kuang-Wang-Xiang2019}. If the pressure prescribed at the exit lies in a suitable range, the supersonic flow becomes subsonic across a transonic shock inside the nozzle \cite{Courant-Friedrichs1948}. The existence and stability of such shocks were studied for potential flows by Xin and Yin \cite{Xin-Yin2005, Xin-Yin2008}, for the full Euler system by Chen and Yuan \cite{Chen-Yuan2008}, in ducts with general cross-sections by Chen \cite{Chen2008, Chen2009}, and more recently under external forces \cite{Weng-Zhang-Zhou2025, Weng-Xin2026CMP} and three-dimensional perturbations \cite{Weng-Xin-Yuan2021, Weng-Xin2026}. For reacting flows, supersonic contact discontinuities in two-dimensional finitely long nozzles were showed in \cite{Gao2025}.

Outside the nozzle, the flow is bounded by a free boundary carrying the pressure condition, and the boundary condition changes at the lip, where the boundary has a corner. Chen and Qu \cite{Chen-Qu2010} analyzed the interaction of rarefaction waves in a two-dimensional jet stream. Wang and Yin \cite{Wang-Yin2010} established the local structural stability of a three-dimensional centered rarefaction wave around a sharp corner, and then Qu and Xiang \cite{Qu-Xiang2018} studied three-dimensional flows past a concave cornered wedge, where two characteristic free boundaries appear. Supersonic reacting jets issuing from a three-dimensional divergent conical nozzle and from two-dimensional divergent nozzles were demonstrated by Lai and Sheng \cite{Lai-Sheng2023, Lai-Sheng2026}. In these problems, the flow turns around a convex corner or expands into a region of lower pressure, and centered rarefaction waves are generated at the corner or at the lip \cite{Chen-Qu2010, Wang-Yin2010, Lai-Sheng2023, Lai-Sheng2026}. When the pressure compatibility condition \eqref{pressure-value-matching} holds, however, no centered wave forms at the lip. To the best of our knowledge, this case has not been studied, and it is the subject of the present paper.

\subsection{Axisymmetric reformulation and the reference flow}
We consider axisymmetric flows without swirl. Cylindrical coordinates $(x, r, \vartheta)$ are introduced by
\begin{equation*}
x = x_{1}, \quad x_{2} = r \cos \vartheta, \quad x_{3} = r \sin \vartheta,
\end{equation*}
where $r = \sqrt{x_{2}^{2} + x_{3}^{2}} \geq 0$ is the distance to the symmetry axis and $\vartheta \in [0, 2 \pi)$ is the azimuthal angle. Axisymmetry without swirl means that $\rho,~ S,~ Z$ are independent of $\vartheta$ and $\mathbf{u} = (u,\ v \cos \vartheta,\ v \sin \vartheta)^{\top}$ with $u = u(x, r),~ v = v(x, r)$, where $u$ and $v$ denote the axial and radial velocities. Writing $U = (\rho, u, v, S, Z)^{\top}$, the system \eqref{three-dimensional-Euler} reduces for $r > 0$ to
\begin{equation}\label{axisymmetric-two-Euler}
\begin{cases}
\partial_{x} (\rho u) + \partial_{r} (\rho v) = - \dfrac{\rho v}{r},\\
\partial_{x} (\rho u^{2} + p) + \partial_{r} (\rho uv) = - \dfrac{\rho uv}{r},\\
\partial_{x} (\rho uv) + \partial_{r} (\rho v^{2} + p) = - \dfrac{\rho v^{2}}{r},\\
\partial_{x} \big((\rho E + p)u\big) + \partial_{r} \big((\rho E + p)v\big) = - \dfrac{(\rho E + p)v}{r},\\
\partial_{x} (\rho uZ) + \partial_{r} (\rho vZ) = - \dfrac{\rho vZ}{r} - \rho \varphi(T) Z.
\end{cases}
\end{equation}
Since the flow is axisymmetric, the radial velocity vanishes on the symmetry axis,
\begin{equation}\label{axis-compa-conditions}
v(x, 0) = 0.
\end{equation}

These singular coefficients at $r = 0$ in the system \eqref{axisymmetric-two-Euler} are an essential difficulty of axisymmetric nozzle problems. Such problems have been studied for subsonic flows \cite{Bae-Weng2018, Duan-Luo2013, Xie-Xin2010}, for transonic shocks \cite{Fang-Gao2021, Fang-Gao-Xiang-Zhao2024, Weng-Xie-Xin2021} and, more recently, for supersonic flows of the steady Euler--Poisson system \cite{Bae-Park2025, Park2026}. One way to overcome the difficulty caused by the singularity is to derive estimates that hold up to the axis. Xie and Xin \cite{Xie-Xin2010} regularized the equation for the stream function near the axis and obtained uniform estimates and H\"older continuity up to the axis (see also \cite{Duan-Luo2013}). Fang et al. \cite{Fang-Gao-Xiang-Zhao2024} handled the axis singularity by reformulating the problem in higher dimensions, where the singular terms become regular. For the Euler--Poisson system, Bae and Weng \cite{Bae-Weng2018} introduced a Helmholtz decomposition that leads to a singular elliptic equation at the axis, which they solved in weighted H\"older spaces. A similar decomposition was used for supersonic flows by Bae and Park \cite{Bae-Park2025} and Park \cite{Park2026}, who treated the singular terms at the axis directly under compatibility conditions on the data there. Another approach to addressing the singularity difficulty is to use coordinates that remain nondegenerate at the axis. Weng, Xie and Xin \cite{Weng-Xie-Xin2021} introduced a modified Lagrangian transformation that straightens the streamlines in the whole nozzle, including the axis, and this transformation was also used by Fang and Gao \cite{Fang-Gao2021}. The mass coordinates \eqref{mass-coordinate} used in this paper are of the same type. Near the axis, however, the solution is taken to be the exact reacting flow $U_{\text{in}}$, which satisfies the axis condition \eqref{axis-compa-conditions}, and the perturbed flow is established only away from the axis. Hence no estimate near the axis is needed.

In the $(x, r)$ plane, the nozzle problem is posed in $\Omega_{f} = \{(x, r) : 0 < x < L, 0 < r < f(x)\}$ and consists of \eqref{axisymmetric-two-Euler}, \eqref{StateEqs} and the following boundary conditions
\begin{equation}\label{nozzle-problem}
\begin{cases}
U(0, r) = U_{*}, & 0 \leq r \leq R_{0},\\
v(x,f(x)) = f^{\prime}(x) u(x,f(x)), & 0 < x < L,\\
v(x, 0) = 0, & 0 < x < L,
\end{cases}
\end{equation}
\begin{figure}[htbp]
\centering
	\includegraphics[width=0.8\linewidth]{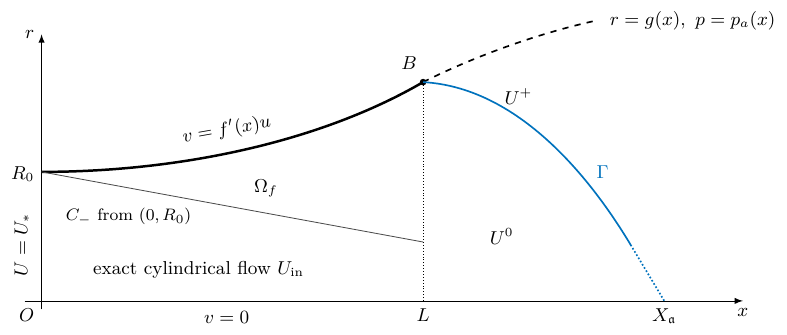} \\	
	\caption{Nozzle flow and the exterior jet in the $(x,r)$ plane.}
	\label{fig-meridian}
\end{figure}
where $U_{*} = (\rho_{*}, u_{*}, 0, S_{*}, Z_{*})^{\top}$. With the exit trace $U_{\text{e}}(r) \doteq U(L, r)$ and $\Omega_{l}(g) = \{(x,r) :\ L < x < L + l,\ 0 < r < g(x)\}$, the exterior free boundary problem consists of \eqref{axisymmetric-two-Euler}, \eqref{StateEqs} and
\begin{equation}\label{jet-problem}
\begin{cases}
U(L, r) = U_{\text{e}}(r), & 0 \leq r \leq f(L),\\
v(x, g(x)) = g^{\prime}(x) u(x, g(x)), & L < x < L + l,\\
p(x, g(x)) = p_{a}(x), & L < x < L + l,\\
v(x,0) = 0, & L < x < L + l,\\
g(L) = f(L).
\end{cases}
\end{equation}

See Figure \ref{fig-meridian}, where $B = (L, f(L))$ denotes the nozzle lip in the $(x, r)$ plane. By a \emph{physical $C^{1}$ solution} of \eqref{nozzle-problem} we mean a function $U \in C^{1}(\overline{\Omega_{f}})$ which satisfies \eqref{axisymmetric-two-Euler}, the prescribed boundary and axis conditions, and the physical constraints $\rho > 0,~ T > 0,~ 0 \leq Z \leq 1,~ u > c$ (cf. \eqref{physical-solution}). For the jet problem \eqref{jet-problem}, a \emph{continuous and piecewise $C^1$ physical solution} is a function $U \in C(\overline{\Omega_{l}(g)})$ for which a characteristic curve of \eqref{axisymmetric-two-Euler} divides $\Omega_{l}(g)$ into two subdomains, on the closure of each of which $U$ is of class $C^{1}$ and has the same properties (see Definition \ref{Def-ContiPieceC1Solu}). Under \eqref{axis-compa-conditions}, the associated Cartesian fields have the same regularity, satisfy \eqref{three-dimensional-Euler} and obey the corresponding physical conditions.

The reference state is the exactly cylindrical reacting flow $U_{\text{in}}(x) = (\rho_{\text{in}}, u_{\text{in}}, 0, S_{\text{in}}, Z_{\text{in}})^{\top}(x)$ with $U_{\text{in}}(0) = U_{*}$. It is determined by the one-dimensional steady reacting Euler equations \eqref{ODE-InnerSolu} and is in general not constant. We require that
\begin{equation}\label{supersonic-ref}
u_{\text{in}}(x)^{2} - c_{\text{in}}(x)^{2} \geq \kappa_{\text{in}} > 0, \quad 0 \leq x \leq L.
\end{equation}
In the normalized mass coordinates
\begin{equation}\label{mass-coordinate}
\xi = x, \quad \eta = \sqrt{\psi/M}, \quad M = \frac{\rho_{*} u_{*} R_{0}^{2}}{2},
\end{equation}
where $\partial_{r} \psi = r \rho u,~ \partial_{x} \psi = -r \rho v,~ \psi(x, 0) = 0$, the axis and the wall correspond to $\eta = 0$ and $\eta = 1$. Fix $0 < a_{0} < \eta_{g} < 1$, where $a_{0}$ is the inner boundary of the outer annular and $\eta_{g}$ stands for the joining level. Denote by $\lambda_{\pm}$ the acoustic characteristic speeds of the flow equations in these coordinates, and choose $\overline{\Lambda} > 0$ such that $\max\{\lambda_{+}, - \lambda_{-}\} \leq \overline{\Lambda}$ on the neighborhood of $U_{\text{in}}$ fixed in Section 3. We assume
\begin{equation}\label{propagation-condition}
\overline{\Lambda} L < 1 - \eta_{g},
\end{equation}
which ensures that the disturbances generated by the wall do not reach the joining level $\eta_{g}$ inside the nozzle. We collect the standing assumptions
\begin{enumerate}[label=(H\arabic*),leftmargin=2.8em,itemsep=1pt]
\item the reaction rate $\varphi$ is nonnegative and of class $C^{2}$ on a neighbourhood of the range of $T_{\text{in}}$;
\item the wall is given by \eqref{three-dimensional-nozzle}--\eqref{wall-assumptions};
\item the inlet state satisfies $\rho_{*}, u_{*} > 0,~ 0 \leq Z_{*} \leq 1$ and $u_{*} > c_{*}$;
\item $U_{\text{in}}$ exists on $[0, L]$, $\rho_{\text{in}}, u_{\text{in}}, T_{\text{in}}$ take values in a compact subset of $(0, \infty)$, and \eqref{supersonic-ref} holds;
\item $\eta_{g}$ satisfy \eqref{propagation-condition}.
\end{enumerate}

\begin{remark}\label{Rem-ignition-function}
A typical reaction rate satisfying \textup{(H1)} is given by the Arrhenius law (cf. \cite{Chen-Kuang-Zhang2017, Chen-Wagner2003, Xiang-Zhang-Zhao2018})
\begin{equation*}
\varphi(T) = k T^{\vartheta_{\mathfrak{g}}} \exp\Big\{- \frac{E_{A}}{\mathcal{R}_{A} T}\Big\},
\end{equation*}
where $E_{A}$ means the activation energy, and $k,~ \vartheta_{\mathfrak{g}},~ \mathcal{R}_{A}$ are positive constants. This function is positive and smooth on $(0, \infty)$, so that \textup{(H1)} holds since $T_{\text{in}}$ takes values in a compact subset of $(0, \infty)$ by \textup{(H4)}.
\end{remark}

\subsection{Main results and key difficulties}
We now state the main results of this paper and explain the key difficulties in their proofs, together with the ideas used to overcome them. The first result is the existence and uniqueness of a classical solution throughout the finite nozzle.

\begin{theorem}[Existence and uniqueness throughout the finite nozzle]\label{Thm-nozzle}
Assume \textup{(H1)--(H5)}. Then there exist constants $\varepsilon_{0}, C > 0$, depending only on the data in \textup{(H1)--(H5)}, such that for $0 \leq \varepsilon \leq \varepsilon_{0}$ the boundary value problem \eqref{axisymmetric-two-Euler}, \eqref{nozzle-problem} admits a unique physical $C^{1}$ solution $U$ in $\Omega_{f}$ satisfying
\begin{equation}\label{nozzle-estimate}
\norm{U - U_{\text{in}}}_{C^{1}(\overline{\Omega_{f}})} \leq C\varepsilon, \quad u^{2} - c^{2} \geq \kappa_{\text{in}}/2 \quad \text{in} \quad \overline{\Omega_{f}}.
\end{equation}
Furthermore, in the mass coordinates \eqref{mass-coordinate}, $U = U_{\text{in}}$ in the region $\{(\xi, \eta) : 0 \leq \eta \leq 1 - \overline{\Lambda} \xi,\ 0 \leq \xi \leq L\}$.
\end{theorem}

\begin{remark}
Theorem \ref{Thm-nozzle} shows that the cylindrical reacting flow $U_{\text{in}}$ is structurally stable under small $C^{2}$ perturbations of the nozzle wall. The last statement of the theorem means that the wall perturbation does not reach the part of the flow near the symmetry axis below the line $\eta = 1 - \overline{\Lambda} \xi$.
\end{remark}

\begin{remark}\label{Rem-nozzle}
Condition \eqref{supersonic-ref} excludes thermal choking, in which the heat release drives $U_{\text{in}}$ to the sonic state $u_{\text{in}} = c_{\text{in}}$ inside the nozzle. Consequently, the flow near the axis, which is $U_{\text{in}}$, remains strictly supersonic in the axial direction throughout the nozzle.
\end{remark}

\begin{remark}
Condition \eqref{propagation-condition} keeps the disturbances generated by the wall away from a neighborhood of the axis. Since $\rho_{\text{in}} u_{\text{in}}$ is constant, one has $\eta = r/R_{0}$ for $U_{\text{in}}$, and the acoustic characteristic speeds of $U_{\text{in}}$ are $\pm \big(R_{0} \sqrt{M_{\text{in}}^{2} - 1}\big)^{-1}$ with $M_{\text{in}} = u_{\text{in}}/c_{\text{in}}$. As $U_{\text{in}}$ belongs to the neighborhood used in \eqref{propagation-condition}, this condition implies
\begin{equation*}
\frac{L}{R_{0}} < (1 - \eta_{g}) \min_{0 \leq x \leq L}\sqrt{M_{\text{in}}(x)^{2} - 1}.
\end{equation*}
Thus the nozzle cannot be too long compared with its radius. Additionally, a larger Mach number $M_{\text{in}}$ results in a corresponding increase in the length $L$ of the nozzle under consideration.
\end{remark}

\begin{table}[htbp]
\centering
\small
\begin{tabularx}{\textwidth}{@{}llX@{}}
\toprule
Zeroth-order condition & First-order condition & Wave at the lip\\
\midrule
$\Delta_{0} = 0$ & $\Delta_{1} = 0$ &  classical $C^{1}$ jet (Theorem \ref{Thm-jet}(i))\\
$\Delta_{0} = 0$ & $\Delta_{1} \neq 0$ & weak discontinuity along $\Gamma$ (Theorems \ref{Thm-jet}(ii), \ref{Thm-amplitude})\\
$\Delta_{0} > 0$ & -- & shock wave \cite{Anderson2021,Courant-Friedrichs1948}\\
$\Delta_{0} < 0$ & -- & centered rarefaction wave \cite{Chen-Qu2010,Lai-Sheng2023,Lai-Sheng2026}\\
\bottomrule
\end{tabularx}
\caption{Compatibility at the lip and the resulting wave.}
\label{tab-compat}
\end{table}

Once the nozzle flow is known, we denote by $U_{\text{e}}$ exit trace and by $p_{\text{e}}$ its the pressure component. The compatibility of the jet at the lip is measured by
\begin{equation}\label{Delta-measure-comp}
\Delta_{0} \doteq p_{a}(L) - p_{\text{e}}(f(L)), \quad
\Delta_{1} \doteq \frac{\mathrm{d} }{\mathrm{d} x} p(x, f(x))\Big|_{x = L^{-}} - p_{a}^{\prime}(L),
\end{equation}
where $\frac{\mathrm{d}}{\mathrm{d} x} p(x, f(x))|_{x = L^{-}} = (\partial_{x}p + f^{\prime}(L) \partial_{r} p)(L, f(L))$. Thus the pressure compatibility condition \eqref{pressure-value-matching} reads $\Delta_{0} = 0$. Since the material surface condition in \eqref{exterior-boundary-conditions} and the continuity of the velocity give $g^{\prime}(L) = f^{\prime}(L)$, a $C^{1}$ attachment also requires  the first-order compatibility condition $\Delta_{1} = 0$.

Table \ref{tab-compat} summarizes the possible situations at the lip, and we focus on its second row. In what follows, $U_{\text{in}}$ also represents the continuation of the reference flow to $x > L$ by \eqref{ODE-InnerSolu}, and $\Gamma$ the incoming acoustic characteristic of \eqref{axisymmetric-two-Euler} issued from the lip $B$ (see Figure \ref{fig:mass}).

\begin{figure}[htbp]
\centering
\includegraphics[width=0.8\linewidth]{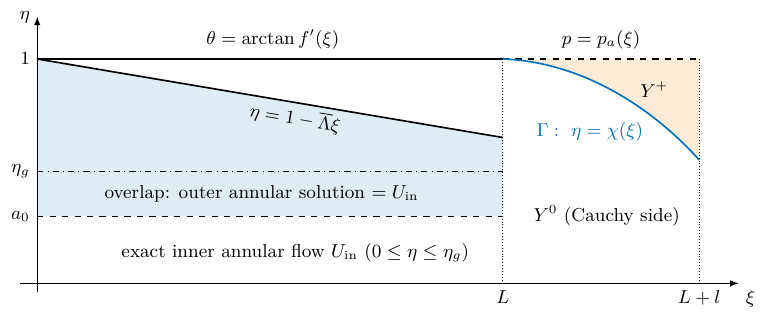} \\	
\caption{Nozzle flow and the exterior jet in the $(\xi, \eta)$ plane.}
\label{fig:mass}
\end{figure}

\begin{theorem}[Local existence of the exterior jet]\label{Thm-jet}
Assume \textup{(H1)--(H5)}, let $U_{\text{e}}$ be the exit trace of the solution of Theorem \ref{Thm-nozzle}, and let $p_{a} \in C^{1}([L, L + L_{\mathfrak{g}}])$ be positive and satisfy the pressure compatibility condition \eqref{pressure-value-matching}. Then there exist $l \in (0, L_{\mathfrak{g}}]$, a free boundary $g \in C^{2}([L, L + l])$ with
\begin{equation*}
g(L) = f(L), \quad g^{\prime}(L) = f^{\prime}(L),
\end{equation*}
and a continuous and piecewise $C^{1}$ physical solution of \eqref{jet-problem} in $\Omega_{l}(g)$, which is of class $C^{1}$ except possibly across $\Gamma$ and coincides with $U_{\text{in}}$ in a neighborhood of the axis. Moreover, any other pair $(\tilde{U}, \tilde{g})$ with these properties on $\Omega_{l}(\tilde{g})$ coincides with $(U, g)$, and the following properties hold.
\begin{enumerate}[label=(\roman*),leftmargin=2em,itemsep=1pt]
\item if $\Delta_{1} = 0$, then $U \in C^{1}(\overline{\Omega_{l}(g)})$, i.e., the jet is classical;
\item if $\Delta_{1} \neq 0$, then there is $l_{1} \in (0, l]$ such that the first derivatives of $U$ have a nonzero jump across $\Gamma \cap \{L < x < L + l_{1}\}$.
\end{enumerate}
\end{theorem}

\begin{remark}\label{Rem-jet}
For a static atmosphere, active reaction leads to the second row of Table \ref{tab-compat} (see Lemma \ref{Lem-C1jet-no-exist}), and hence to a weak discontinuity in the jet. For $\varepsilon = 0$, the nozzle is a straight cylinder, and heat addition increases the pressure of the supersonic flow $U_{\text{in}}$, so that $p_{\text{in}}^{\prime}(L) > 0$ whenever heat release is active at the exit. The constant pressure $p_{a} \equiv p_{\text{in}}(L)$ then yields $\Delta_0 = 0$ and $\Delta_{1} = p_{\text{in}}^{\prime}(L) > 0$. By continuity, the same holds for small $\varepsilon > 0$ with $p_{a} \equiv p_{B}$, since estimate \eqref{nozzle-estimate} indicates $\Delta_{1} = p_{\text{in}}^{\prime}(L) + O(\varepsilon)$.
\end{remark}

Theorem \ref{Thm-jet} is local, and the jump of the first derivatives across $\Gamma$ may grow downstream until the gradient blows up. To study its evolution, we use the mass coordinates \eqref{mass-coordinate} the unknown $Y \doteq (\theta, p, S, Z, r)^{\top},~ \theta = \arctan(v/u)$, where $r = r(\xi, \eta)$ is the inverse radius map. The flow equations then form a quasilinear hyperbolic system for $Y$, with incoming acoustic eigenvalue $\lambda_{-}(\eta, Y)$ and a right eigenvector $R_{-}$ normalized by $(R_{-})_{p} = 1$. In these coordinates
\begin{equation*}
\Gamma = \{(\xi,\eta) :\ \eta = \chi(\xi),\ L < \xi < L + l\}, \quad \chi(L) = 1.
\end{equation*}
It divides $\Omega_{l}(g)$ into the Cauchy side below, determined by the exit data alone, and the pressure side above, influenced by the pressure on the jet boundary (see Figure \ref{fig:mass}). The states on the two sides are denoted by $Y^{0}$ and $Y^{+}$, the jump by $\llbracket V \rrbracket \doteq V^{+} - V^{0}$, and the superscript $c$ indicates evaluation at the common state $Y^{\text{c}}(\xi) = Y^{0}(\xi, \chi(\xi)) = Y^{+}(\xi, \chi(\xi))$. The amplitude of the weak discontinuity $\mathfrak{a}(\xi) \doteq \llbracket \partial_{\eta} p \rrbracket(\xi, \chi(\xi))$ determines this jump completely, and Theorem \ref{Thm-amplitude} (i) shows that
\begin{equation}\label{jump-relations}
\llbracket \partial_{\eta} Y \rrbracket = \mathfrak{a} R_{-}^{\text{c}}, \quad \llbracket \partial_{\xi} Y \rrbracket = -\lambda_{-}^{\text{c}} \mathfrak{a} R_{-}^{\text{c}}.
\end{equation}

\begin{theorem}[Evolution of the weak discontinuity]\label{Thm-amplitude}
Let $(U, g)$ be the solution of Theorem \ref{Thm-jet} with $\Delta_{1} \neq 0$. Then the following statements hold.
\begin{enumerate}[label=(\roman*),leftmargin=2em,itemsep=2pt]
\item The jump relations \eqref{jump-relations} hold on $\Gamma$, and at the lip
\begin{equation}\label{expression-aL}
\mathfrak{a}(L) = \frac{\Delta_{1}}{\lambda_{-} \big(1, Y_{\text{e}}(1)\big)}, \quad Y_{\text{e}}(\eta) = Y(L, \eta).
\end{equation}
\item The amplitude $\mathfrak{a}$ is of class $C^{1}$ along $\Gamma$ and satisfies the Riccati equation
\begin{equation}\label{Riccati-relation}
\mathfrak{a}^{\prime} + \mathfrak{b}_{1} \mathfrak{a} + \mathfrak{b}_{2} \mathfrak{a}^{2} = 0,
\end{equation}
where $\mathfrak{b}_{1},~ \mathfrak{b}_{2}$ are given explicitly by \eqref{riccati-quadratic-coefficient}. Consequently, with $\mathfrak{B}_{1}(\xi) = \int_{L}^{\xi} \mathfrak{b}_{1}(s) \mathrm{d} s$,
\begin{equation}\label{Riccati-solution}
\mathfrak{a}(\xi) = \frac{\mathfrak{a}(L) \exp\{-\mathfrak{B}_{1}(\xi)\}}{1 + \mathfrak{a}(L) \int_{L}^{\xi} \mathfrak{b}_{2}(s) \exp\{-\mathfrak{B}_{1}(s)\} \mathrm{d} s}
\end{equation}
for $L \leq \xi \leq \xi_{1}$, on every interval $[L, \xi_{1}]$ on which the jet can be continued with the same single-interface structure and with $\chi > 0$.
\item Assume in addition that $\varepsilon = 0$, that heat release is active at the exit and that $p_{a} \equiv p_{\text{in}}(L)$, so that $\Delta_{1} = p_{\text{in}}^{\prime}(L) > 0$ and, by \eqref{expression-aL}, $\mathfrak{a}(L) < 0$. Let $\xi_{\mathfrak{a}}$ be the position at which the incoming acoustic characteristic of $U_{\text{in}}$ issued from $(L, 1)$ first reaches the axis $\eta = 0$, and suppose that $U_{\text{in}}$ remains uniformly positive and supersonic on $[L, \xi_{\mathfrak{a}}]$. If the jet can be continued on every compact subinterval of $[L, \xi_{\mathfrak{a}})$ with the same single-interface structure, then it coincides with $U_{\text{in}}$ on its Cauchy side, and there is a constant $C_{\mathfrak{a}} < 0$ such that
\begin{equation}\label{axis-blowup}
\mathfrak{a}(\xi) \sqrt{\chi(\xi)} \longrightarrow C_{\mathfrak{a}} \quad \text{as} \quad \xi \uparrow \xi_{\mathfrak{a}},
\end{equation}
where $C_{\mathfrak{a}}$ is given by \eqref{AmpAsympBehav}. Furthermore, since $\llbracket \partial_{r} p \rrbracket = \mathfrak{a}/R_{0}$ on $\Gamma$ and $\partial_{r}p = 0$ on the Cauchy side, $\partial_{r} p$ on the pressure side tends to $- \infty$ as $\xi \uparrow \xi_{\mathfrak{a}}$.
\end{enumerate}
\end{theorem}

\begin{remark}\label{Rem-amplitude}
Formula \eqref{Riccati-solution} shows two amplification mechanisms for $\mathfrak{a}$. The vanishing of the denominator corresponds to the one-dimensional nonlinear steepening of \cite{John1974, Lax1964, Liu1979}, here modified by the reaction and the geometry. The geometric part of $\exp\{-\mathfrak{B}_{1}\}$ becomes singular as the interface approaches the axis (see also \cite{Chen-Katri-Hu-Shen2025} for time-dependent radially symmetric flows), and part~(iii) makes this second mechanism quantitative. While parts (i) and (ii) require nothing beyond Theorem~\ref{Thm-jet}, this quantitative result assumes that the jet can be continued up to $\xi_{\mathfrak{a}}$, which is not verified here.
\end{remark}

The problem formulated above differs significantly from the nonreacting nozzle problems and from the expanding jets in \cite{Chen-Qu2010,Lai-Sheng2023,Lai-Sheng2026}. In fact, it is a reacting flow problem with an axis singularity, in which heat release makes the background flow non-constant and breaks the first-order compatibility at the lip, while the axial symmetry introduces singular coefficients at the axis. There are three main difficulties in the analysis, which arise from these two features.

\textbf{Difficulty 1. Construction of the nozzle flow near the symmetry axis.} The coefficients of \eqref{axisymmetric-two-Euler} are singular at the axis, and the reaction makes the background flow non-constant with source terms that are not small. Consequently, the semi-global theory \cite{LiTT1994,Li-Rao-Jin2000,Li-Yu1985} does not apply directly, and the flow cannot be treated as a small perturbation of a constant state. Estimates up to the axis would, in addition, require extra regularity and compatibility conditions on the data.

\textbf{Difficulty 2. Jet attachment at the nozzle lip.} The heat release leads to $\Delta_{1} \neq 0$ for a constant surrounding pressure, so that no $C^{1}$ jet exists, and no centered wave forms at the lip either. The constructions in \cite{Chen-Qu2010,Lai-Sheng2023,Lai-Sheng2026}, which are built around such a wave, are therefore unavailable, and the jet has to be built on both sides of the characteristic $\Gamma$, which is itself unknown. A further complication is that the full trace cannot be imposed on the characteristic boundary $\Gamma$, although continuity across $\Gamma$ requires all components to match.

\textbf{Difficulty 3. Evolution of the weak discontinuity.} The obstacle is that the jet is only piecewise $C^{1}$, hence the classical transport law for the jump amplitude, which differentiates the system once more \cite{Jeffrey1976, Varley-Cumberbatch1965}, cannot be used. Nor do the blow-up arguments of \cite{Lai-Sheng2023,Lai-Sheng2026} apply, since they rely on a centered wave and on classical regularity. Besides, the coefficients of the amplitude equation contain the reaction and the singular geometric terms.

In conclusion, the analysis has to deal with a non-constant reacting background, a singularity at the axis, and a jet that is only piecewise $C^{1}$. For the first difficulty, we perturb around the exact reacting flow $U_{\text{in}}$ rather than around a constant state. In particular, the solution is taken to be $U_{\text{in}}$ itself near the axis, and the perturbed flow is constructed only on an annulus in the mass coordinates (see Section 3), where the coefficients are regular and the source term vanishes at $U_{\text{in}}$. In this way, no estimate near the axis is needed, and the reaction need not be small. To glue the two parts, we introduce an energy functional and show that it vanishes identically (see Lemma \ref{Lem-GlueSolution}), therefore the annular solution coincides with $U_{\text{in}}$ on their overlap. For the second difficulty, we first extend the exit data across the lip and solve a Cauchy problem in a fixed domain (see Lemma \ref{Lem-OutsideCau-ContinuationFront}), which determines $\Gamma$ and the state below it from the nozzle flow alone. We then reduce the corner problem \eqref{OutsidePressureside-Problem} on the pressure side to the functional characteristic boundary value problem of Li and Yu \cite{Li-Yu1985}. In order to match all components across $\Gamma$, four of them are prescribed on $\Gamma$, and the fifth is recovered from the tangential equation along it. For the third difficulty, instead of differentiating the system, we write the equation for the incoming acoustic component in integral form along characteristics on each side of $\Gamma$. Passing to the limit on $\Gamma$, we obtain an exact Riccati equation for the amplitude at piecewise $C^{1}$ regularity (see Lemmas \ref{Lem-ProjectedDerivativeTraces}--\ref{Lem-Riccatiamplitude}). By integrating this equation explicitly when the nozzle is a straight cylinder, we demonstrate that the amplitude blows up as $\Gamma$ first reaches the axis, provided the jet can be continued up to that point.

\subsection{Contribution and structure of the paper}
The main contributions of this paper are as follows.

\textbf{Contribution 1.} Inside the nozzle, the existing two-dimensional results on reacting flows are extended to a three-dimensional axisymmetric geometry and to a reaction of arbitrary strength. Furthermore, the cylindrical reacting flow is shown to be structurally stable under small wall perturbations.

\textbf{Contribution 2.} At the lip, this flow meets the surrounding gas under the pressure compatibility condition, a regime that, to the best of our knowledge, has not been studied before. Here we reveal an obstruction to classical attachment that is specific to reacting flows, since heat release breaks the first-order compatibility condition.

\textbf{Contribution 3.} The weak discontinuity produced in this way propagates into the jet, and for a straight nozzle its amplitude blows up exactly when the discontinuity first reaches the symmetry axis. This identifies geometric focusing as a mechanism for the loss of regularity in reacting jets.

\textbf{Contribution 4.} From the physical point of view, our results complement the classical description of nozzle flows. In this description \cite[Section 5.4]{Anderson2021}, a nonreacting nozzle whose exit pressure equals the surrounding pressure produces no waves of any kind at the exit. When heat release continues beyond the exit, however, a weak discontinuity issues from the lip even if the two pressures are equal, and it is amplified as it approaches the symmetry axis. This suggests that, in reacting exhaust jets, disturbances may concentrate near the axis even under the pressure compatibility condition.

Whether this concentration actually leads to a shock near the axis, and how such a shock would relate to the intercepting shocks in \cite[Section 148]{Courant-Friedrichs1948} and \cite{Lai-Sheng2023,Lai-Sheng2026}, remains open. On the mathematical side, it continues to be a challenge to remove the continuation assumption in Theorem \ref{Thm-amplitude} (iii) (see Remark \ref{Rem-amplitude}). We will address the case $\Delta_{0} > 0$, in which a shock is expected to issue from the lip, in future work.

At the end of this introduction, we describe briefly the structure of the paper. Section 2 establishes the exact inner annular solution. In Section 3, the boundaries are straightened by the mass coordinates, and the local existence for general boundary value problems of quasilinear hyperbolic systems is proved. Uniform a priori estimates then yield the global existence of the outer annular solution in the nozzle. In Section 4, the global existence of the nozzle flow is obtained by an energy functional. In Section 5, we derive the local existence of the classical $C^{1}$ jet and of the continuous and piecewise $C^{1}$ jet with a weak discontinuity. The evolution of the weak discontinuity is studied in the last section.

\section{Inner annular solution}
In this section, we construct an exactly cylindrical reacting flow, which provides the solution near the symmetry axis and serves as the reference flow for the subsequent annular problem.

Given any $R \in (0, R_{0}]$, set
\begin{equation}\label{Innerannular-Solu}
U_{\text{in}}(x, r) = \big(\rho_{\text{in}}(x), u_{\text{in}}(x), 0, S_{\text{in}}(x), Z_{\text{in}}(x)\big), \qquad U_{\text{in}}(0, r) = U_{*}
\end{equation}
in the straight cylinder $\Omega = \Bigl\{(x, r) : 0 \leq x \leq L, \ 0 \leq r \leq R\Bigr\}$. Then $\partial_{r} U_{\text{in}} = 0$ and $v_{\text{in}}/r = 0$, including its continuous extension at $r = 0$. Accordingly, the radial momentum equation holds identically, and the rest of the equations can be simplified to
\begin{equation}\label{ODE-InnerSolu}
\begin{cases}
\big(\rho_{\text{in}} u_{\text{in}}\big)^{\prime} = 0, \\
\rho_{\text{in}} u_{\text{in}} u_{\text{in}}^{\prime} + p_{\text{in}}^{\prime} = 0,\\
u_{\text{in}} S_{\text{in}}^{\prime} = \dfrac{\mathfrak{q}_{0} \varphi(T_{\text{in}}) Z_{\text{in}}}{T_{\text{in}}}, \\
u_{\text{in}} Z_{\text{in}}^{\prime} = - \varphi(T_{\text{in}}) Z_{\text{in}},
\end{cases}
\end{equation}
where the prime means $\mathrm{d}/\mathrm{d} x$.

Introduce the following inlet constants
\begin{equation}\label{Inlet-Const}
\mathfrak{j} = \rho_{*} u_{*}, \quad \beta_{*} = u_{*} + \frac{p_{*}}{\mathfrak{j}} = u_{*} + \frac{c_{*}^{2}}{\gamma u_{*}}, \quad B_{*} = \frac{u_{*}^{2}}{2} + \mathfrak{h}_{*} + \mathfrak{q}_{0} Z_{*}.
\end{equation}
Integration of \eqref{ODE-InnerSolu} gives
\begin{equation*}
\rho_{\text{in}} u_{\text{in}} = \mathfrak{j}, \quad \mathfrak{j} u_{\text{in}} + p_{\text{in}} = \mathfrak{j} u_{*} + p_{*} = \mathfrak{j} \beta_{*}.
\end{equation*}
Applying $\mathrm{d} \mathfrak{h} = T \mathrm{d} S + \mathrm{d} p/\rho$ and \eqref{ODE-InnerSolu} yields
\begin{equation*}
\Bigg(\frac{u_{\text{in}}^{2}}{2} + \mathfrak{h}_{\text{in}} + \mathfrak{q}_{0} Z_{\text{in}}\Bigg)^{\prime} = \frac{\mathfrak{j} u_{\text{in}}^{\prime} + p_{\text{in}}^{\prime}}{\rho_{\text{in}}} + T_{\text{in}} S_{\text{in}}^{\prime}  + \mathfrak{q}_{0} Z_{\text{in}}^{\prime} = 0.
\end{equation*}
Consequently the three first integrals of \eqref{ODE-InnerSolu} are
\begin{equation}\label{First-Integral}
\rho_{\text{in}} u_{\text{in}} = \mathfrak{j}, \quad p_{\text{in}} = \mathfrak{j} (\beta_{*} - u_{\text{in}}), \quad \mathscr{E} (u_{\text{in}}) + \mathfrak{q}_{0} Z_{\text{in}} = B_{*},
\end{equation}
where
\begin{equation}\label{mathscr{E}-root}
\mathscr{E}(u) \doteq \frac{u^{2}}{2} + \frac{\gamma u (\beta_{*} - u)}{\gamma - 1} = - \frac{(\gamma + 1)}{2(\gamma - 1)} \big(u - u_{s}\big)^{2} + \mathscr{E}_{m}, \quad
u_{s} \doteq \frac{\gamma \beta_{*}}{\gamma + 1}, \quad \mathscr{E}_{m} \doteq \frac{\gamma^{2} \beta_{*}^{2}}{2(\gamma^{2} - 1)}.
\end{equation}
Using $c^{2}(u) = \gamma u (\beta_{*} - u)$ reads
\begin{equation}\label{Super-root}
u^{2} - c^{2}(u) = (\gamma + 1) u ( u - u_{s}).
\end{equation}
In particular
\begin{equation*}
u_{*} - u_{s} = \frac{u_{*}^{2} - c_{*}^{2}}{(\gamma + 1) u_{*}} > 0, \quad \beta_{*} - u_{*} = \frac{c_{*}^{2}}{\gamma u_{*}}> 0.
\end{equation*}
which implies $u_{s} < u_{*} < \beta_{*}$.

Define $\Pi(Z) = \mathscr{E}_{m} - B_{*} + \mathfrak{q}_{0} Z$. Then combining \eqref{mathscr{E}-root} and \eqref{Super-root}, we obtain
\begin{equation}\label{Inner-Solu-u}
u(Z) = u_{s} + \sqrt{\frac{2(\gamma - 1)}{\gamma + 1} \Pi(Z)}.
\end{equation}
For $\Pi(Z) > 0$ and $u(Z) < \beta_{*}$, we let
\begin{equation}\label{Inner-Solu-pS}
\begin{aligned}
\rho(Z) = \frac{\mathfrak{j}}{u(Z)}, \quad p(Z) = \mathfrak{j}(\beta_{*} - u(Z)), \\
T(Z) = \frac{u(Z) (\beta_{*} - u(Z))}{R_{g}}, \quad S(Z) = S_{0} + c_{\nu} \log \Big(\frac{p(Z)}{(\gamma - 1) \rho^{\gamma}}\Big).
\end{aligned}
\end{equation}
On this open admissible branch, every expression is smooth as an algebraic function of $Z$. At $Z = Z_{*}$, the expressions \eqref{Inner-Solu-u}--\eqref{Inner-Solu-pS} give $u_{*},\ \rho_{*},\ p_{*},\ T_{*},\ S_{*}$. The only remaining unknown is determined by
\begin{equation}\label{ODEInner-Solu-Z}
\begin{cases}
Z_{\text{in}}^{\prime} = \mathcal{G}(Z_{\text{in}}),\\
Z_{\text{in}}(0) = Z_{*},
\end{cases}
\end{equation}
where $\mathcal{G}(Z) \doteq - \varphi(T(Z)) Z/u(Z)$. Regarding the initial value problem \eqref{ODEInner-Solu-Z} for the above ordinary differential equation, we have the following lemma.
\begin{lemma}
For the initial value problem \eqref{ODEInner-Solu-Z}, under the assumption that its states are supersonic, there exists a unique cylindrical supersonic solution. Moreover, if the reaction rate function $\varphi(T)$ is $C^{2}$, the solution is $C^{3}$ in $x$. In addition, a sufficient condition for the solution to be continued to every finite $x \geq 0$ with positive physical quantities is
\begin{equation}\label{SuffCond-BackExtend}
\mathfrak{q}_{0} Z_{*} \leq (1 - \vartheta_{*}) D_{*}, \quad \vartheta_{*} \in (0, 1), \quad D_{*} \doteq \frac{\big(u_{*}^{2} - c_{*}^{2}\big)^{2}}{2 (\gamma^{2} - 1) u_{*}^{2}}.
\end{equation}
\end{lemma}

\begin{proof}
Thanks to the classical existence and uniqueness theory for solutions of ordinary differential equations, the initial value problem has a unique smooth solution on $[0, d_{Z})$, where $d_{Z}$ is the lifespan of this solution. Multiplying both sides of \eqref{ODEInner-Solu-Z} by $\exp \big(\int_{0}^{x}\varphi(T(Z_{\text{in}}(t)))/u(Z_{\text{in}}(t)) \mathrm{d} t\big)$ yields
\begin{equation}\label{Inner-Solu-Z}
Z_{\text{in}}(x) = Z_{*} \exp \Bigg(- \int_{0}^{x} \frac{\varphi(T(Z_{\text{in}}(t)))}{u(Z_{\text{in}}(t))} \mathrm{d} t\Bigg),
\end{equation}
which implies $0 \leq Z_{\text{in}}(x) \leq Z_{*} \leq 1$ and $Z_{\text{in}}(x)$ is nonincreasing. Additionally, the rate assumption makes $\mathcal{G} \in C^{2}$, and then $Z_{\text{in}}(x) \in C^3$.

Define $u_{\text{in}}, \rho_{\text{in}}, p_{\text{in}}, T_{\text{in}}, S_{\text{in}}$ by substituting $Z = Z_{\text{in}}(x)$ into the algebraic formulas \eqref{Inner-Solu-u}--\eqref{Inner-Solu-pS} and set $v_{\text{in}} = 0$. Then
\begin{equation*}
(\rho_{\text{in}} u_{\text{in}})^{\prime} = 0, \qquad \rho_{\text{in}} u_{\text{in}} u_{\text{in}}^{\prime} + p_{\text{in}}^{\prime} = (\mathfrak{j} u_{\text{in}} + p_{\text{in}})^{\prime} = 0,
\qquad u_{\text{in}} Z_{\text{in}}^{\prime} = - \varphi(T_{\text{in}}) Z_{\text{in}}.
\end{equation*}
The derivative of the algebraic Bernoulli relation gives
\begin{equation*}
0 = u_{\text{in}} u_{\text{in}}^{\prime} + \mathfrak{h}_{\text{in}}^{\prime} + \mathfrak{q}_{0} Z_{\text{in}}^{\prime}
= u_{\text{in}} u_{\text{in}}^{\prime} + \frac{p_{\text{in}}^{\prime}}{\rho_{\text{in}}} + T_{\text{in}} S_{\text{in}}^{\prime} + \mathfrak{q}_{0} Z_{\text{in}}^{\prime}
= T_{\text{in}} S_{\text{in}}^{\prime} + \mathfrak{q}_{0} Z_{\text{in}}^{\prime}.
\end{equation*}
Consequently $u_{\text{in}} S_{\text{in}}^{\prime} = \mathfrak{q}_{0} \varphi(T_{\text{in}}) Z_{\text{in}}/T_{\text{in}}$. Thus \eqref{ODE-InnerSolu} holds. In the original cylinder,
\begin{equation*}
\partial_{r} p_{\text{in}} = 0,\quad u_{\text{in}} \partial_{x} v_{\text{in}} + v_{\text{in}} \partial_{r} v_{\text{in}} = 0, \quad v_{\text{in}}/r=0,
\quad v_{\text{in}}|_{r = R_{0}} = 0,
\end{equation*}
which means radial momentum and wall slip hold identically.

It follows from \eqref{mathscr{E}-root} that
\begin{equation}\label{remainingheat}
\mathscr{E}_{m} - \mathscr{E}(u_{*}) = \frac{\gamma + 1}{2(\gamma - 1)}(u_{*} - u_{s})^{2} = D_{*}, \quad \Pi(Z_{\text{in}}(x)) = D_{*} - \mathfrak{q}_{0} (Z_{*} - Z_{\text{in}}(x)).
\end{equation}
Then combining the above identities and the condition \eqref{SuffCond-BackExtend}, we have $\vartheta_{*} D_{*} \leq \Pi(Z_{\text{in}}) \leq D_{*}$.
Equations \eqref{Inner-Solu-u} and \eqref{Inner-Solu-Z} give the explicit bounds
\begin{equation}\label{Bound-InnerSolu}
\begin{aligned}
u_{m} \leq u_{\text{in}} \leq u_{*}, \quad \frac {\mathfrak{j}}{u_{*}} \leq \rho_{\text{in}} \leq \frac {\mathfrak{j}}{u_{m}},\quad
p_{*} \leq p_{\text{in}}  \leq \mathfrak{j}(\beta_{*} - u_{m}), \\
\frac{u_{m}(\beta_{*} - u_{*})}{R_{g}} \leq T_{\text{in}} \leq \frac{u_{*}(\beta_{*} - u_{m})}{R_{g}},\quad
u_{\text{in}}^{2} - c_{\text{in}}^{2}  \geq (\gamma + 1) u_{m} \sqrt{\vartheta_{*} (u_{*} - u_{s})} > 0,
\end{aligned}
\end{equation}
where
\begin{equation*}
u_{m} \doteq u_{s} + \sqrt{\vartheta_{*} (u_{*} - u_{s})} > u_{s}.
\end{equation*}
It is easy to see that all lower bounds are strictly positive. The interval $[0, Z_{*}]$ has a compact neighborhood on which $u$ and $\beta_{*} - u$ retain positive bounds, and $\mathcal{G}$ and $\mathcal{G}^{\prime}$ are uniformly bounded. If a maximal endpoint $X < \infty$ existed, the boundedness of $Z_{\text{in}}^{\prime}$ makes $Z_{\text{in}}(x)$ Cauchy as $x \uparrow X$, with limit in $[0, Z_{*}]$. The contraction construction at that limit extends the scalar solution beyond $X$. This contradicts maximality. This proof is complete.
\end{proof}

For the above inner annular solution, we also have the following property.
\begin{lemma}
For the constructed inner annular solution, it holds that
\begin{align}
u_{\text{in}}^{\prime} &= - \frac{(\gamma - 1) \mathfrak{q}_{0} \varphi(T_{\text{in}}) Z_{\text{in}}}{u_{\text{in}}^{2} - c_{\text{in}}^{2}}, \label{Deriv-u}\\
p_{\text{in}}^{\prime} &= \frac{(\gamma - 1) \mathfrak{q}_{0} \rho_{\text{in}} \varphi(T_{\text{in}}) Z_{\text{in}} u_{\text{in}}}{u_{\text{in}}^{2} - c_{\text{in}}^{2}} \geq 0 \label{Deriv-p}.
\end{align}
The pressure derivative is positive exactly where $ \mathfrak{q}_{0} \varphi(T_{\text{in}}) Z_{\text{in}} > 0$.
\end{lemma}

\begin{proof}
Differentiating $\mathscr{E}(u_{\text{in}}) + \mathfrak{q}_{0} Z_{\text{in}} = B_{*}$ and combining
\begin{equation*}
\mathscr{E}^{\prime}(u) = - \frac{\gamma + 1}{\gamma - 1}(u - u_{s}) = - \frac{u^{2} - c^{2}(u)}{(\gamma - 1)u}.
\end{equation*}
with $Z_{\text{in}}^{\prime} = - \varphi(Z_{\text{in}}) Z_{\text{in}}/u_{\text{in}}$, we derive
\begin{equation*}
-\frac{u_{\text{in}}^2 - c_{\text{in}}^2}{(\gamma - 1) u_{\text{in}}}u_{\text{in}}^{\prime} - \frac{\mathfrak{q}_{0} \varphi(T_{\text{in}}) Z_{\text{in}}}{u_{\text{in}}} = 0,
\end{equation*}
which is \eqref{Deriv-u}. Then from $p_{\text{in}}^{\prime} = - \mathfrak{j} u_{\text{in}}^{\prime}$ and $\mathfrak{j} = \rho_{\text{in}} u_{\text{in}}$ we arrive at \eqref{Deriv-p}. Alternatively, eliminate $u_{\text{in}}^{\prime}$ between $\mathfrak{j} u_{\text{in}}^{\prime} + p_{\text{in}}^{\prime} = 0$ and $u_{\text{in}} p_{\text{in}}^{\prime} + \rho_{\text{in}} c_{\text{in}}^2 u_{\text{in}}^{\prime} = (\gamma - 1) \mathfrak{q}_{0} \rho_{\text{in}} \varphi(T_{\text{in}}) Z_{\text{in}}$ to obtain the same formula.
\end{proof}

\section{Outer annular solution}
In this section, we establish the existence of the outer annular flow, which is a small perturbation of the cylindrical reacting inner solution from Section 2. Specifically, after reformulating the problem in the mass coordinates, we construct a local solution and extend it to the whole outer annulus by means of uniform a priori estimates.

\subsection{Reformulation by the mass coordinates}
By mass conservation, we introduce the stream function $\psi(x,r)$, such that
\begin{equation}\label{Stream-Func}
\partial_{r} \psi = r \rho u, \quad \partial_{x} \psi = -r \rho v, \quad \psi(x,0) = 0.
\end{equation}
Meanwhile, we define the following transformation
\begin{equation}\label{Axi-Trans}
\begin{cases}
\xi = x,\\
\eta = \sqrt{\psi/M},
\end{cases}
\end{equation}
where $M = \mathfrak{j} R_{0}^{2}/2$. Then the Jacobian of the transformation is
\begin{equation*}
\frac{\partial(\xi, \eta)}{\partial(x, r)} = \begin{vmatrix}
1 & 0 \\
-\dfrac{r \rho v}{2M \eta} & \dfrac{r \rho u}{2M \eta}
\end{vmatrix}= \frac{r \rho u}{2M \eta}.
\end{equation*}
Furthermore, with the slip boundary condition, differentiating the stream function at the upper wall leads to
\begin{equation*}
\frac{\mathrm{d}}{\mathrm{d} x} \psi(x, f(x)) = \partial_{x} \psi(x, f(x)) + f^{\prime}(x) \partial_{r} \psi(x, f(x)) = 0.
\end{equation*}
It follows that the wall is the streamline $\psi(x, f(x)) = M$, so that its new position becomes $\eta = 1$.

Under this transformation \eqref{Axi-Trans}, we obtain $r(\xi, 0) = 0$ and
\begin{equation}\label{Inverse-Radius}
\partial_{\xi} r = \frac{v}{u} = \tan \theta, \quad \partial_{\eta} r = \frac{2M \eta}{r \rho u}.
\end{equation}
Therefore, we derive
\begin{equation}
r(\xi, \eta) = \Bigg(4M \int_{0}^{\eta} \frac{t}{\rho u(\xi, t)} \mathrm{d} t\Bigg)^{\frac{1}{2}}.
\end{equation}
Then, it follows after direct computations that, under the above transformation \eqref{Axi-Trans}, the system \eqref{axisymmetric-two-Euler} reduces to
\begin{equation}\label{GovernEq-xieta}
\begin{aligned}
\partial_{\xi}\Big(\frac{2M \eta}{r \rho u}\Big) - \partial_{\eta} \Big(\frac{v}{u}\Big) &= 0,\\
\partial_{\xi} \Big(\frac{u^{2} + v^{2}}{2}\Big) + \frac{\partial_{\xi} p}{\rho} &= 0,\\
\partial_{\xi} v + \frac{r \partial_{\eta} p}{2M \eta} &= 0,\\
\partial_{\xi} S &= \frac{\mathfrak{q}_{0} \varphi(T) Z}{uT},\\
\partial_{\xi} Z &= -\frac{\varphi(T) Z}{u}.
\end{aligned}
\end{equation}
From the second equation of \eqref{GovernEq-xieta}, we deduce $\rho q \partial_{\xi} q + \partial_{\xi} p = 0$. Combining it and the difinition of $\mathfrak{h}$, we conclude that $T \partial_{\xi} S + \mathfrak{q}_{0} \partial_{\xi} Z = 0$. Thus, we obtain
\begin{equation*}
\partial_{\xi} B_{tot} = q \partial_{\xi} q + \frac{\partial_{\xi} p}{\rho} + T \partial_{\xi} S + \mathfrak{q}_{0} \partial_{\xi} Z = 0,
\end{equation*}
where $B_{tot} \doteq q^{2}/2 + \mathfrak{h} + \mathfrak{q}_{0} Z$ represents the Bernoulli's function. Since the incoming flow is uniform, we have $B_{tot} = B_{*}$, consequently,
\begin{equation}\label{rhoquv-inverse}
\rho = \Bigg(\frac{p}{(\gamma - 1) \exp \Big(\frac{S - S_{0}}{c_{\nu}}\Big)}\Bigg)^{\frac{1}{\gamma}}, \quad q = \sqrt{2\Big(B_{*} - h(p, S) - \mathfrak{q}_{0} Z\Big)}, \quad u = q \cos \theta, \quad v = q \sin \theta.
\end{equation}

Further computation yields that the system \eqref{GovernEq-xieta} can be rewritten as
\begin{align}
\mathfrak{a}_{1} \partial_{\xi} \theta + \mathfrak{a}_{2} \partial_{\xi} p + \partial_{\eta} p &= 0,\label{ac-eq1}\\
\mathfrak{a}_{2} \partial_{\xi} \theta + \mathfrak{a}_{3} \partial_{\xi} p + \partial_{\eta} \theta &= \mathfrak{f} - \frac{\mathfrak{k} \theta}{\eta}, \label{ac-eq2}\\
\partial_{\xi} S &= \frac{\mathfrak{q}_{0} \varphi(T) Z}{uT}, \label{entropy-eq}\\
\partial_{\xi} Z &= - \frac{\varphi(T) Z}{u},\label{reaction-eq}\\
\partial_{\xi} r &= \tan \theta, \label{radius-eq}
\end{align}
where
\begin{align*}
&\mathfrak{a}_{1} = \frac{2M \eta q \cos \theta}{r}, \quad \mathfrak{a}_{2} = -\frac{2M \eta \sin \theta}{r \rho q}, \quad \mathfrak{a}_{3} = \frac{2M \eta \cos \theta (q^{2} - c^{2})}{r \rho^{2} c^{2} q^{3}}, \\ &\mathfrak{f} = \frac{2M \eta H}{r \rho^{2} c^{2} q^{2}}, \quad H = (\gamma - 1) \mathfrak{q}_{0} \rho \varphi(T) Z, \quad
\mathfrak{k} = \frac{2M \eta^{2}}{r^{2} \rho q} \bar{k}(\theta), \quad \bar{k}(\theta) = \begin{cases}
\dfrac{\sin \theta}{\theta}, & \theta \neq 0,\\
0,& \theta = 0.
\end{cases}
\end{align*}

\begin{remark}\label{Recon-GovernEqs}
Clearly, the equations \eqref{entropy-eq} and (\ref{reaction-eq}) are hyperbolic transport equations. Moreover, the equations \eqref{ac-eq1} and \eqref{ac-eq2} can be rewritten in the matrix form as follows
\begin{equation}\label{acoustic-eq}
\mathfrak{A} \partial_{\xi} \begin{pmatrix}
\theta \\ p
\end{pmatrix} + \mathfrak{J} \partial_{\eta} \begin{pmatrix}
\theta \\ p
\end{pmatrix} = \mathfrak{F},
\end{equation}
where
\begin{equation*}
\mathfrak{A} = \begin{pmatrix}
\mathfrak{a}_{1} & \mathfrak{a}_{2}\\
\mathfrak{a}_{2} & \mathfrak{a}_{3}
\end{pmatrix}, \quad
\mathfrak{J} = \begin{pmatrix}
0 & 1\\
1 & 0
\end{pmatrix}, \quad
\mathfrak{F} = \begin{pmatrix}
0 \\ \mathfrak{f} - \frac{\mathfrak{f} \theta}{\eta}
\end{pmatrix}.
\end{equation*}
Direct computation derives
\begin{equation*}
\Delta \doteq | \mathfrak{A} | = \mathfrak{a}_{1} \mathfrak{a}_{3} - \mathfrak{a}_{2}^{2} = \Big(\frac{2M \eta}{r}\Big)^{2} \frac{u^{2} - c^{2}}{\rho^{2} c^{2} q^{2}},
\end{equation*}
which implies that the matrix $\mathfrak{A}$ is positive definite when $u^{2} > c^{2}$.
\end{remark}

In summary, with $Y = (\theta, p, S, Z, r)^{\top}$, the above equations \eqref{ac-eq1}--\eqref{radius-eq} can be expressed in the following matrix form
\begin{equation}\label{GovernEq-MatrixForm}
\partial_{\xi} Y + \mathscr{A}(\eta, Y) \partial_{\eta} Y = \mathscr{F}(\eta, Y),
\end{equation}
where
\begin{equation*}
\begin{aligned}
\mathscr{A} &= \operatorname{diag}\big(\mathfrak{A}^{-1} \mathfrak{J}, 0, 0, 0\big), \quad \mathscr{F} = \Bigg(\mathfrak{A}^{-1} \mathfrak{F}, \frac{\mathfrak{q}_{0} \varphi(T) Z}{uT}, -\frac{\varphi(T) Z}{u}, \tan \theta\Bigg)^{\top}, \\
&\mathfrak{A}^{-1} \mathfrak{F} = \Bigg(\frac{u}{\rho q^{2} (u^{2} - c^{2})}\Big(H - \frac{\rho c^{2} v}{r}\Big),\ \frac{u}{u^{2} - c^{2}}\Big(H - \frac{\rho c^{2} v}{r}\Big)\Bigg)^{\top}.
\end{aligned}
\end{equation*}
By direct calculation, the matrix $\mathscr{A}$ has eigenvalues
\begin{equation}\label{eigenvalues}
\lambda_{0} = 0 \ (\text{trpie}), \quad \lambda_{\pm} = \frac{-\mathfrak{a}_{2} \pm \sqrt{\mathfrak{a}_{1} \mathfrak{a}_{3}}}{\Delta} = \frac{r \rho c}{2M \eta} \frac{cv \pm u \sqrt{q^{2} - c^{2}}}{u^{2} - c^{2}},
\end{equation}
with corresponding left and right eigenvectors
\begin{equation*}
\ell_{01} = \mathbf{e}_{s}^{\top}, \ \ell_{02} = \mathbf{e}_{z}^{\top}, \ \ell_{03} = \mathbf{e}_{r}^{\top}, \ \ell_{\pm} = \Big(\pm \frac{1}{2 \sigma}, \frac{1}{2}, 0, 0, 0\Big),
\end{equation*}
and
\begin{equation*}
R_{01} = \mathbf{e}_{s},\ R_{02} = \mathbf{e}_{z}, \ R_{03} = \mathbf{e}_{r},\ R_{\pm} = (\pm \sigma, 1, 0, 0, 0)^{\top},
\end{equation*}
where $\sigma \doteq \sqrt{\mathfrak{a}_{3}/\mathfrak{a}_{1}}$ and $\mathbf{e}_{\theta}, \mathbf{e}_{p}, \mathbf{e}_{s}, \mathbf{e}_{z}, \mathbf{e}_{r}$ form a standard basis in $\mathbb{R}^{5}$ associated with $Y = (\theta, p, S, Z, r)^{\top}$.

As the solution near the axis was constructed in Section 2 via the inner annular solution, we next investigate the solution away from the axis. Here the governing system \eqref{GovernEq-MatrixForm} does not exhibit a singularity of type $1/r$ (or $1/\eta$). Hence, we first present the admissible set needed to construct the outer annular solution. We consider the transformed system \eqref{GovernEq-MatrixForm} on the open coefficient domain
\begin{equation}\label{Admiss-set}
\begin{aligned}
\mathcal{O}_{\text{adm}} \doteq& \Bigl\{(\eta, Y) \in \mathbb{R}^{6} : \eta > 0,\ r > 0,\ p > 0,\ \theta \in (-\pi/2, \pi/2),\ (p, S) \in \mathcal{D}_{\text{th}},\\
& Z \in (-\delta_{Z}, 1 + \delta_{Z}),\ \rho(p, S) > 0,\ T(p, S) > 0,\ c(p, S) > 0,\ u(p, S, Z) > c(p, S) \Bigr\},
\end{aligned}
\end{equation}
where $\delta_{Z} > 0$ and $\mathcal{D}_{\text{th}}$ is an open domain on which the thermodynamic functions $\rho(p, S),\ T(p, S),\ c(p, S)$ and  $\mathfrak{h}(p, S)$ are defined and possess the requisite smoothness.

By means of the above coordinate transformation \eqref{Axi-Trans} and the introduction of the variable $Y$, the system is reduced to a formally simpler system \eqref{ac-eq1}--\eqref{radius-eq}. Consequently, the subsequent discussion is devoted primarily to the system \eqref{ac-eq1}--\eqref{radius-eq}. It is found, however, that the global existence of solutions in the original physical space $(x, r)$ requires that $r = r(x,\eta)$ satisfy the second equation of \eqref{Inverse-Radius}. To this end, the following lemma is first given.

\begin{lemma}\label{Lem-RadiusCon}
Let $0 \leq \xi_{0} < \xi_{1}$ and $0 < a_{0} < 1$. Suppose $Y \in C^{1}\big([\xi_{0}, \xi_{1}] \times [a_{0}, 1]; \mathbb{R}^{5}\big)$ be a solution of the system (\ref{ac-eq1})--(\ref{radius-eq}) satisfying $r > 0,\ \rho > 0,\ u > 0$ in $[\xi_{0}, \xi_{1}] \times [a_{0}, 1]$. If
\begin{equation}\label{Radius-Constr}
r(\xi_{0}, \eta) \partial_{\eta} r(\xi_{0}, \eta) = \frac{2M \eta}{\rho(\xi_{0}, \eta) u(\xi_{0}, \eta)}, \quad \eta \in [a_{0}, 1],
\end{equation}
then it holds throughout $[\xi_{0}, \xi_{1}] \times [a_{0}, 1]$.
\end{lemma}

\begin{proof}
Let $\mathfrak{D}(\xi, \eta) \doteq r(\xi, \eta) \partial_{\eta} r(\xi, \eta) - \mathfrak{b}(\xi, \eta)$ and $\mathfrak{b}(\xi, \eta) \doteq 2M \eta/\big(\rho(\xi, \eta) u(\xi, \eta)\big)$. In what follows, we compute $\partial_{\xi} \mathfrak{D}(\xi, \eta)$.

On the one hand, combining \eqref{GovernEq-xieta} and the state equation \eqref{StateEqs} yields
\begin{equation*}
\partial_{\xi} \rho = \frac{\partial_{\xi} p - H/u}{c^{2}}, \quad \partial_{\xi} q = - \frac{\partial_{\xi} p}{\rho q},
\end{equation*}
and hence
\begin{equation*}
\frac{\partial_{\xi} \mathfrak{b}}{\mathfrak{b}} = \frac{H}{\rho u c^{2}} - \frac{(q^{2} - c^{2}) \partial_{\xi} p}{\rho q^{2} c^{2}} + \tan \theta \partial_{\xi} \theta.
\end{equation*}
Moreover, multiplication of \eqref{ac-eq2} by $r \sec^{2} \theta/\mathfrak{b}$ gives
\begin{equation*}
- \tan \theta \partial_{\xi} \theta + \frac{(q^{2} - c^{2}) \partial_{\xi} p}{\rho q^{2} c^{2}} + \frac{r \sec^{2} \theta}{\mathfrak{b}} \partial_{\eta} \theta + \frac{\tan \theta}{r} = \frac{H}{\rho u c^{2}}.
\end{equation*}
Subtracting the above two equations derives
\begin{equation}\label{partial_xi-b}
\partial_{\xi} \mathfrak{b} = r \sec^{2} \theta \partial_{\eta} \theta + \frac{\mathfrak{b} \tan \theta}{r}.
\end{equation}

On the other hand, by integrating \eqref{radius-eq} from $\xi_{0}$ to $\xi$, we obtain
\begin{equation*}
r(\xi, \eta) = r(\xi_{0}, \eta) + \int_{\xi_{0}}^{\xi} \tan \theta(t, \eta) \mathrm{d} t.
\end{equation*}
Then, we have
\begin{equation*}
\partial_{\eta} r(\xi, \eta) = \partial_{\eta} r(\xi_{0}, \eta) + \int_{\xi_{0}}^{\xi} \sec^{2} \theta(t, \eta) \partial_{\eta} \theta(t, \eta) \mathrm{d} t.
\end{equation*}
Furthermore, using $\theta \in C^{1}$, differentiation with respect to $\xi$ with $\eta$ held fixed deduces $\partial_{\xi} \Big(\partial_{\eta} r(\xi, \eta)\Big) = \sec^{2} \theta(\xi, \eta) \partial_{\eta} \theta(\xi, \eta)$. Thus, we read
\begin{equation}\label{partial_xi-radius}
\partial_{\xi} \Big(r \partial_{\eta} r\Big) = \tan \theta \partial_{\eta} r + r \sec^{2} \theta \partial_{\eta} \theta.
\end{equation}

In summary, it follows from (\ref{partial_xi-b}) and (\ref{partial_xi-radius}) that
\begin{equation*}
\partial_{\xi} \mathfrak{D} = \partial_{\xi} \big(r \partial_{\eta} r\big) - \partial_{\xi} \mathfrak{b} = \frac{\tan \theta}{r} \mathfrak{D}.
\end{equation*}
Integrating directly, we get
\begin{equation}
\mathfrak{D}(\xi, \eta) = \mathfrak{D}(\xi_{0}, \eta) \exp \Bigg(\int_{\xi_{0}}^{\xi} \frac{\tan \theta(t, \eta)}{r(t, \eta)} \mathrm{d} t\Bigg).
\end{equation}
Therefore, applying \eqref{Radius-Constr}, we obtain $\mathfrak{D}(\xi_{0}, \eta) = 0$, which implies $r \partial_{\eta} r = 2M \eta/(\rho u)$ in $[\xi_{0}, \xi_{1}] \times [a_{0}, 1]$. This completes the proof.
\end{proof}

\begin{remark}\label{MassCoord-InnerSolu}
Finally, at the end of this section, the specific form of the previously constructed inner annular solution \eqref{Innerannular-Solu} in mass coordinates is described. Under the transformation \eqref{Stream-Func}, we have
\begin{equation}
\psi_{\text{in}}(x, r) = \int_{0}^{r} t \rho_{\text{in}} u_{\text{in}} \mathrm{d} t = \frac{\mathfrak{j} r^{2}}{2}, \quad \eta = \sqrt{\frac{\psi_{\text{in}}}{M}} = \frac{r}{R_{0}}.
\end{equation}
Thus the exact inner annular solution in mass coordinates is
\begin{equation}\label{InnerSolu-MassCoord}
Y_{\text{in}}(\xi, \eta) = (0, p_{\text{in}}(\xi), S_{\text{in}}(\xi), Z_{\text{in}}(\xi), R_{0} \eta).
\end{equation}
A direct computation yields
\begin{equation*}
\partial_{\eta} Y_{\text{in}} = R_{0} \mathbf{e}_{r}, \quad \mathscr{A}(\eta, Y_{\text{in}}) \partial_{\eta} Y_{\text{in}} = 0, \quad \partial_{\xi} r_{\text{in}} = 0 = \tan \theta_{\text{in}}, \quad \partial_{\eta} r_{\text{in}} = R_{0} = \frac{2M \eta}{r_{\text{in}} \rho_{\text{in}} u_{\text{in}}}.
\end{equation*}
Therefore, applying \eqref{ODE-InnerSolu} and \eqref{acoustic-eq}, we find $\partial_{\xi} Y_{\text{in}} + \mathscr{A}(\eta, Y_{\text{in}}) \partial_{\eta} Y_{\text{in}} = \mathscr{F}(\eta, Y_{\text{in}})$ on any fixed outer annular $a_{0} \leq \eta \leq 1$.
\end{remark}

\subsection{Local solution for the outer annular problem}
In this subsection, we establish the local $C^{1}$ solvability of the outer annular problem. We first specify a compact admissible set on which the coefficient and characteristic bounds are uniform.

Fix $a_{0} > 0$, and set $\Omega_{\text{ann}} \doteq [0, L] \times [a_{0}, 1]$. Let $Y_{\text{in}}(\xi, \eta)$ be the cylindrical inner solution constructed in Section 2. By its admissibility on $[0, L]$,
\begin{align*}
p_{\text{in}} \geq p_{\text{min}} \doteq& \min_{\xi \in [0, L]} p_{\text{in}} > 0, \quad \rho_{\text{in}} \geq \rho_{\text{min}} \doteq \min_{\xi \in [0, L]} \rho_{\text{in}} > 0, \quad u_{\text{in}} \geq u_{\text{min}} \doteq \min_{\xi \in [0, L]} u_{\text{in}} > 0, \\
&T_{\text{in}} \geq T_{\text{min}} \doteq \min_{\xi \in [0, L]} T_{\text{in}} > 0, \quad d_{\text{min}} \doteq \min_{\xi \in [0, L]} \big(u_{\text{in}}^{2} - c_{\text{in}}^{2}\big) > 0.
\end{align*}
For $\delta_{\text{adm}} > 0$, we define
\begin{equation}\label{compact-set}
\mathcal{K}_{\delta_{\text{adm}}} \doteq \Biggl\{\big(\eta, Y(\xi, \eta)\big) \in [a_{0}, 1] \times \mathbb{R}^{5} : \text{there exists} \ \xi \in [0, L] \ \text{such that} \ \norm{Y - Y_{\text{in}}}_{L^{\infty}} \leq \delta_{\text{adm}}\Biggr\}.
\end{equation}
By compactness of the inner graph and continuity of the state reconstruction, we may choose
\begin{equation*}
0 < \delta_{\text{adm}} < \min \Bigl\{\frac{R_{0} a_{0}}{2},\ \frac{p_{\text{min}}}{2},\ \frac{\pi}{4}\Bigr\}
\end{equation*}
sufficiently small that $\mathcal{K}_{\delta_{\text{adm}}}$ is a compact subset of $\mathcal{O}_{\text{amd}}$, and throughout $\mathcal{K}_{\text{adm}}$
\begin{equation*}
\begin{aligned}
&r \geq \frac{R_{0} a_{0}}{2} > 0, \quad p \geq \frac{p_{\min}}{2} > 0, \quad |\theta| \leq \frac{\pi}{4},\\
\rho \geq \frac{\rho_{\text{min}}}{2} > 0,& \quad u \geq \frac{u_{\text{min}}}{2} > 0, \quad T \geq \frac{T_{\text{min}}}{2} > 0, \quad u^{2} - c^{2} \geq \frac{d_{\text{min}}}{2},
\end{aligned}
\end{equation*}
and
\begin{equation*}
\lambda_{+}(\eta, Y) > 0 > \lambda_{-}(\eta, Y).
\end{equation*}
Write
\begin{align*}
\underline{\Lambda} \doteq \frac{1}{2} \min_{(\eta, Y) \in \mathcal{K}_{\delta_{\text{adm}}}} \Bigl\{\lambda_{+}(\eta, Y), \ - \lambda_{-}(\eta, Y)\Bigr\} > 0,\\
\overline{\Lambda} \doteq 2 \max_{(\eta, Y) \in \mathcal{K}_{\delta_{\text{adm}}}} \Bigl\{\lambda_{+}(\eta, Y), \ - \lambda_{-}(\eta, Y)\Bigr\} < +\infty.
\end{align*}
Therefore, we obtain
\begin{equation}\label{Bound-lambda}
- \overline{\Lambda} \leq \lambda_{-} \leq - \underline{\Lambda} < 0 = \lambda_{0} < \underline{\Lambda} \leq \lambda_{+} \leq \overline{\Lambda}.
\end{equation}

To facilitate the investigation of the existence of solutions inside and outside the nozzle, we consider the boundary value problem for a quasilinear hyperbolic system in general form. Let $\xi = \xi_{0}$, with $\xi_{0} \in [0, L]$, be a prescribed initial section. Let $L_{b} > 0$ be such that the boundary data are prescribed on $[\xi_{0}, \xi_{0} + L_{b}]$. We seek a local solution of the boundary value problem
\begin{equation}\label{annular-ibvp}
\begin{cases}
\partial_{\xi} Y + \mathscr{A}(\eta, Y) \partial_{\eta}Y = \mathscr{F}(\eta,Y), & (\xi, \eta) \in (\xi_{0}, \xi_{0} + \iota) \times (a_{0}, 1),\\
Y(\xi_{0}, \eta) = Y_{0}(\eta), & \eta \in (a_{0}, 1),\\
B_{a} Y(\xi, a_{0}) = h_{a}(\xi), & \xi \in (\xi_{0}, \xi_{0} + \iota),\\
B_{b} Y(\xi, 1) = h_{b}(\xi), & \xi \in (\xi_{0}, \xi_{0} + \iota),
\end{cases}
\end{equation}
where $0 < \iota \leq L_{b}$ will be determined below, and $B_{a}, B_{b} \in \{\mathbf{e}_{\theta}^{\top}, \mathbf{e}_{p}^{\top}\}$ stand for boundary operators.

Let $R_{\pm}$ denote the acoustic right eigenvectors with the normalization fixed above. The incoming acoustic fields at $\eta = a_{0}$ and $\eta = 1$ correspond to $R_{+}$ and $R_{-}$, respectively. Their explicit expressions yield a constant $\beta_{\text{nz}} > 0$ such that
\begin{equation}\label{annular-boundary-nondegeneracy}
|B_{a} R_{+}(a_{0}, Y)| \geq \beta_{\text{nz}}, \quad |B_{b} R_{-}(1, Y)| \geq \beta_{\text{nz}}
\end{equation}
for all admissible boundary states.

Assume that $Y_{0} \in C^{1}([a_{0}, 1]; \mathbb{R}^{5}), \ h_{a}, h_{b} \in C^{1}([\xi_{0}, \xi_{0} + L_{b}])$, and that, for a fixed constant $M_{0} > 0$,
\begin{equation}\label{annular-data-bounds}
\begin{aligned}
\norm{Y_{0} - Y_{\text{in}}(\xi_{0}, \cdot)}_{C^{0}([a_{0}, 1])} & \leq \frac{\delta_{\text{adm}}}{2},\\
\norm{Y_{0}}_{C^{1}([a_{0}, 1])} + \norm{h_{a}}_{C^{1}([\xi_{0}, \xi_{0} + L_{b}])} + \norm{h_{b}}_{C^{1}([\xi_{0}, \xi_{0} + L_{b}])} & \leq M_{0}.
\end{aligned}
\end{equation}
At the initial corners $(\xi_{0}, a_{0})$ and $(\xi_{0}, 1)$, impose the zeroth-order compatibility conditions
\begin{equation}\label{annular-compatibility-zero}
B_{a} Y_{0}(a_{0}) = h_{a}(\xi_{0}), \quad B_{b} Y_{0}(1) = h_{b}(\xi_{0}),
\end{equation}
and the first-order compatibility conditions
\begin{equation}\label{annular-compatibility-one}
\begin{aligned}
B_{a} \Big[\mathscr{F}(a_{0}, Y_{0}(a_{0})) - \mathscr{A}(a_{0}, Y_{0}(a_{0})) Y_{0}^{\prime}(a_{0}) \Big] & = h_{a}^{\prime}(\xi_{0}),\\
B_{b} \Big[\mathscr{F}(1, Y_{0}(1)) - \mathscr{A}(1, Y_{0}(1)) Y_{0}^{\prime}(1) \Big] & = h_{b}^{\prime}(\xi_{0}).
\end{aligned}
\end{equation}
The identities in \eqref{annular-compatibility-one}
follow by differentiating the boundary conditions with
respect to $\xi$ and evaluating the system at the initial
corners.

For the outer annular problem in the nozzle, we take $B_{a} = B_{b} = \mathbf{e}_{\theta}^{\top}, \ h_{a} = 0,\ h_{b} = \arctan f^{\prime}(\xi)$. Whereas outside the nozzle, the prescribed pressure condition at the upper boundary is represented by $B_{b} = \mathbf{e}_{p}^{\top}, \ h_{b} = p_{a}(\xi)$. The following proposition establishes local $C^{1}$ solvability of \eqref{annular-ibvp} under the preceding assumptions.

\begin{proposition}\label{Prop-LocalExist-innozzle}
Under the assumptions stated above \eqref{annular-data-bounds}--\eqref{annular-compatibility-one}, there exist constants $0 < \iota_{*} \leq L_{b}, \ C_{*} > 0$, such that the problem \eqref{annular-ibvp} admits a unique solution $Y \in C^{1}(Q_{\iota_{*}}; \mathbb{R}^{5})$ satisfying
\begin{equation*}
(\eta, Y(\xi, \eta)) \in \mathcal{K}_{\delta_{\text{adm}}}, \quad \norm{Y}_{C^{1}(Q_{\iota_{*}})} \leq C_{*},
\end{equation*}
where $Q_{\iota_{*}} = \{(\xi, \eta) : \xi_{0} \leq \xi \leq \xi_{0} + \iota_{*},\ a_{0} \leq \eta \leq 1\}$. Furthermore, uniqueness holds among $C^{1}$ solutions satisfying $(\eta, Y) \in \mathcal{K}_{\delta_{\text{adm}}}$. The constants $\iota_{*}$ and $C_{*}$ depend only on the fixed coefficient and characteristic bounds, $a_{0}$, $\delta_{\text{adm}}$, $M_{0}$, and $L_{b}$. In particular, they may be chosen uniformly in $\xi_{0}$ and in the data satisfying the preceding assumptions, independently of the continuity moduli of $Y_{0}^{\prime}$, $h_{a}^{\prime}$, and $h_{b}^{\prime}$.
\end{proposition}

\begin{proof}
We write $\mathscr{D}W \doteq (\partial_{\xi}W, \partial_{\eta}W)$ to represent the partial derivatives of $W$. Throughout the proof, $C$ stands for a positive constant depending only on the fixed coefficient and characteristic bounds, $C_{\text{dat}}$ may additionally depend on $M_{0}$, and $|\cdot|_{\infty}$ denotes the maximum of the absolute values of the components.

\textbf{Step 1. Linearized problem.} Fix $K > 0$, and let $V \in C^{1}(Q_{\iota}; \mathbb{R}^{5})$ satisfying
\begin{equation*}
V(\xi_{0}, \eta) = Y_{0}(\eta), \quad (\eta, V) \in \mathcal{K}_{\delta_{\text{adm}}}, \quad \norm{\mathscr{D}V}_{L^{\infty}} \leq K.
\end{equation*}
We then consider the following linear boundary problem
\begin{equation}\label{ann-loc-frozen}
\begin{cases}
\partial_{\xi}W + A_{V} \partial_{\eta}W = F_{V}, & (\xi, \eta) \in (\xi_{0}, \xi_{0} + \iota) \times (a_{0}, 1),\\
W(\xi_{0}, \eta) = Y_{0}(\eta), & \eta \in (a_{0}, 1),\\
B_{a} W(\xi, a_{0}) = h_{a}(\xi), & \xi \in (\xi_{0}, \xi_{0} + \iota),\\
B_{b} W(\xi, 1) = h_{b}(\xi), & \xi \in (\xi_{0}, \xi_{0} + \iota),
\end{cases}
\end{equation}
where
\begin{equation*}
A_{V}(\xi, \eta) \doteq \mathscr{A}(\eta, V(\xi, \eta)), \quad F_{V}(\xi, \eta) \doteq \mathscr{F}(\eta, V(\xi, \eta)).
\end{equation*}

The matrices formed by the left and right eigenvectors of $A_{V}$ are denoted by $L_{V}$ and $R_{V}$, respectively, and $D_{V} \doteq \operatorname{diag}\{\lambda_-,\lambda_+,0,0,0\}$. Then $\zeta \doteq L_{V} W$ satisfies
\begin{equation}\label{ann-loc-characteristic-system}
\partial_{\xi} \zeta + D_{V} \partial_{\eta} \zeta = C_{V} \zeta + f_{V},
\end{equation}
where $C_{V} = \big(\partial_{\xi} L_{V} + D_{V} \partial_{\eta} L_{V}\bigr) R_{V}, \ f_{V} = L_{V} F_{V}$. In addition,
\begin{equation}\label{ann-loc-CV-bound}
\norm{C_{V}}_{L^{\infty}} \leq C(1 + K).
\end{equation}
The value on the initial section is $\zeta(\xi_{0}, \eta) \doteq \zeta_{0}(\eta) = L_{V}(\xi_{0}, \eta) Y_{0}(\eta)$. At $\eta = a_{0}$, the incoming and outgoing acoustic indices are $+$ and $-$, respectively. At $\eta = 1$, they are $-$ and $+$. Denoting these indices by $\mathfrak{i}$ and $\mathfrak{o}$, and noting that $B_{j} R_{k} = 0 \ (k = 3, 4, 5)$ for the zero characteristic fields, we find that the boundary conditions $B_{j} W(\xi, j) = h_{j}(\xi)$ takes the form
\begin{equation}\label{ann-loc-boundary-characteristic}
\zeta_{\mathfrak{i}}(\xi, \eta_{j}) = \alpha_{j}(\xi) \zeta_{\mathfrak{o}}(\xi, \eta_{j}) + g_{j}(\xi),
\end{equation}
where
\begin{equation*}
\eta_{a} = a_{0}, \quad \eta_{b} = 1, \quad \alpha_{j} = - \frac{B_{j} R_{\mathfrak{o}}(\xi, \eta_{j})}{B_{j} R_{\mathfrak{i}}(\xi, \eta_{j})}, \quad g_{j} = \frac{h_{j}(\xi)}{B_{j} R_{\mathfrak{i}}(\xi, \eta_{j})}, \quad j \in \{a, b\}.
\end{equation*}
Therefore, applying \eqref{annular-boundary-nondegeneracy} yields $|\alpha_{j}| \leq C$.
	
Let $\Gamma_{k}(s; \xi, \eta)$ be the backward $C_{k}$ characteristic determined by
\begin{equation*}
\frac{\mathrm{d}}{\mathrm{d} s} \Gamma_{k}(s; \xi, \eta) = \lambda_{k} \bigl(s, \Gamma_{k}(s; \xi, \eta)\bigr), \quad \Gamma_{k}(\xi; \xi, \eta) = \eta.
\end{equation*}
Here $\lambda_{i}(s, \eta)$ represents the corresponding eigenvalue of $A_{V}(s, \eta)$. Choose
\begin{equation}\label{ann-loc-geometric-restriction}
\iota \leq \min\Big\{L_{b},\ 1,\ \frac{1 - a_{0}}{4 \overline{\Lambda}}\Big\}.
\end{equation}
If this $C_{i}$ characteristic reaches the initial section directly, integration produces
\begin{equation}\label{ann-loc-direct-characteristic}
\zeta_{k}(\xi, \eta) = \zeta_{0, k} \bigl(\Gamma_{k}(\xi_{0}; \xi, \eta)\bigr) + \int_{\xi_{0}}^{\xi} \bigl[(C_{V} \zeta)_{k} + (f_{V})_{k}\bigr] \bigl(s, \Gamma_{k}(s; \xi, \eta)\bigr) \mathrm{d} s.
\end{equation}
In particular, with respect to a zero characteristic field, the same formula applies with $\Gamma_{k}(s; \xi, \eta) = \eta$. If the backward characteristic first intersects an incoming boundary at $(\varsigma, \eta_{j})$, relation \eqref{ann-loc-boundary-characteristic} holds there. It follows from \eqref{ann-loc-geometric-restriction} that the outgoing backward $C_{k}$ characteristic emanating from this point attains the initial section $\xi = \xi_{0}$ without meeting the opposite boundary. Consequently,
\begin{equation}\label{ann-loc-reflected-characteristic}
\begin{aligned}
\zeta_{k}(\xi, \eta) = g_{j}(\varsigma) + \alpha_{j}(\varsigma) \zeta_{0, \mathfrak{o}} \bigl(\Gamma_{\mathfrak{o}}(\xi_{0}; \varsigma, \eta_{j})\bigr)& + \alpha_{j}(\varsigma) \int_{\xi_{0}}^{\varsigma} \bigl[(C_{V} \zeta)_{\mathfrak{o}} + (f_{V})_{\mathfrak{o}}\bigr] \bigl(s, \Gamma_{\mathfrak{o}}(s; \varsigma, \eta_{j})\bigr) \mathrm{d} s\\
&+ \int_{\varsigma}^{\xi} \bigl[(C_{V} \zeta)_{k} + (f_{V})_{k}\bigr] \bigl(s, \Gamma_{k}(s; \xi, \eta)\bigr) \mathrm{d} s.
\end{aligned}
\end{equation}

Let $\Phi_{\text{lc}}$ be defined by the right hand sides of \eqref{ann-loc-direct-characteristic}-- \eqref{ann-loc-reflected-characteristic} with $C_{V} \zeta$ replaced by zero. The linear operator $\mathcal{V}$ is given by
\begin{equation}\label{ann-loc-Volterra-operator}
(\mathcal{V} \zeta)_{k}(\xi, \eta) =
\begin{cases}
\displaystyle
\int_{\xi_{0}}^{\xi} (C_{V} \zeta)_{k} \bigl(s, \Gamma_{k}(s; \xi, \eta)\bigr) \mathrm{d} s,& \text{in the case of } \eqref{ann-loc-direct-characteristic},\\
\begin{aligned}
&\int_{\varsigma}^{\xi} (C_{V} \zeta)_{k} \bigl(s, \Gamma_{k}(s; \xi, \eta)\bigr) \mathrm{d} s\\
&\quad + \alpha_{j}(\varsigma) \int_{\xi_{0}}^{\varsigma} (C_{V} \zeta)_{\mathfrak{o}} \bigl(s, \Gamma_{\mathfrak{o}}(s; \varsigma, \eta_{j})\bigr) \mathrm{d} s,
\end{aligned} & \text{in the case of } \eqref{ann-loc-reflected-characteristic}.
\end{cases}
\end{equation}
In the second case, $k = \mathfrak{i}$ is the incoming acoustic index at $\eta = \eta_{j}$, and $\mathfrak{o}$ is the corresponding outgoing index. The characteristic formulas \eqref{ann-loc-characteristic-system} are therefore equivalent to
\begin{equation}\label{ann-loc-Volterra-system}
\zeta = \Phi_{\text{lc}} + \mathcal{V} \zeta.
\end{equation}
The zeroth-order compatibility conditions \eqref{annular-compatibility-zero} ensure that the two representations agree on the characteristics issuing from the initial corners. Thus $\Phi_{\text{lc}} \in C^{0}(Q_\iota; \mathbb{R}^{5})$, and $\mathcal{V}$ maps this space into itself. Moreover,
\begin{equation}\label{ann-loc-Volterra-estimate}
\norm{(\mathcal{V} \zeta)(\xi, \cdot)}_{L^{\infty}} \leq C(1 + K) \int_{\xi_{0}}^{\xi} \norm{\zeta(s, \cdot)}_{L^{\infty}} \mathrm{d} s.
\end{equation}
Induction then shows
\begin{equation}\label{ann-loc-factorial-estimate}
\norm{\mathcal{V}^{m}} \leq \frac{[C(1 + K) \iota]^{m}}{m!},
\end{equation}
where $\norm{\mathcal{V}^{m}}$ represents the norm of the operator $\mathcal{V}^{m}$. Hence $\zeta = \sum_{m = 0}^{\infty} \mathcal{V}^{m} \Phi_{\text{lc}}$ converges uniformly and solves \eqref{ann-loc-Volterra-system}. If $d = \mathcal{V} d$, then $d = \mathcal{V}^{m} d$ for all $m \geq 1$. Letting $m \to \infty$ in \eqref{ann-loc-factorial-estimate} gives $d = 0$. This establishes existence and uniqueness of the linear problem \eqref{ann-loc-frozen}. In particular, keeping $V$ fixed, $F_V$ is replaced by an arbitrary $G \in C^{0}(Q_{\iota}; \mathbb{R}^{5})$ and zero boundary data are prescribed for $W(\xi, \eta)$. The same characteristic formulas yield
\begin{equation*}
\zeta = \Phi_{G} + \mathcal{V} \zeta \quad \text{and} \quad \norm{\Phi_G(\xi,\cdot)}_{L^{\infty}} \leq C \int_{\xi_{0}}^{\xi} \norm{G(s, \cdot)}_{L^{\infty}} \mathrm{d} s.
\end{equation*}
Combining this bound with the estimate for $\mathcal{V}$ and the uniform bound for $R_{V}$, then applying Gronwall's inequality, we derive
\begin{equation}\label{ann-loc-zero-data-estimate}
\norm{W(\xi, \cdot)}_{L^{\infty}} \leq C \exp\{C \iota (1 + K)\} \int_{\xi_{0}}^{\xi} \norm{G(s, \cdot)}_{L^{\infty}} \mathrm{d} s.
\end{equation}

\textbf{Step 2. First-order derivative estimates.} We begin with a formal derivation, in which the solution and its coefficients are assumed to be smooth. Set $P(\xi, \eta) = \partial_{\eta} W(\xi, \eta)$. Differentiating the equation formally yields
\begin{equation}\label{ann-loc-differentiated-frozen}
\partial_{\xi}P + A_{V} \partial_{\eta} P = \partial_{\eta} F_{V} - (\partial_{\eta} A_{V}) P.
\end{equation}
On account of
\begin{equation*}
\partial_{\eta} A_{V} = \partial_{\eta} \mathscr{A}(\eta, V) + \sum_{m = 1}^{5} \frac{\partial \mathscr{A}(\eta, V)}{\partial Y_{m}}(\eta, V) \partial_{\eta} V_{m},
\end{equation*}
and similarly for $F_{V}$, we arrive at
\begin{equation}\label{ann-loc-coefficient-derivative-bound}
\norm{\partial_{\eta} A_{V}}_{L^{\infty}} + \norm{\partial_{\eta} F_{V}}_{L^{\infty}} \leq C(1 + K).
\end{equation}
	
Differentiation of $B_{j} W = h_{j}$ with respect to $\xi$ and using the governing system gives $B_{j} A_{V} P = B_{j} F_{V} - h_{j}^{\prime}$. Thus, for $\mathfrak{p} \doteq L_{V} P$,
\begin{equation}\label{ann-loc-derivative-boundary}
\mathfrak{p}_{\mathfrak{i}} = - \frac{\lambda_{\mathfrak{o}} B_{j} R_{o}}{\lambda_{\mathfrak{i}} B_{j} R_{\mathfrak{i}}} \mathfrak{p}_{\mathfrak{o}} + \frac{B_{j} F_{V} - h_{j}^{\prime}}{\lambda_{\mathfrak{i}} B_{j} R_{i}}.
\end{equation}
The denominators are bounded away from zero. Noting that the first-order compatibility conditions \eqref{annular-compatibility-one} ensure agreement at the initial corners between \eqref{ann-loc-derivative-boundary} and $P(\xi_{0}, \eta) = Y_{0}^{\prime}(\eta)$ at the initial corners, we deduce that in characteristic variables, \eqref{ann-loc-differentiated-frozen} becomes
\begin{equation}\label{ann-loc-governed-derivetive-eq}
\partial_{\xi} \mathfrak{p} + D_{V} \partial_{\eta} \mathfrak{p} = \widetilde{C}_{V} \mathfrak{p} + L_{V} \partial_{\eta} F_{V},
\end{equation}
where
\begin{equation*}
\widetilde{C}_{V} = \bigl(\partial_{\xi} L_{V} + D_{V} \partial_{\eta} L_{V} - L_{V} \partial_{\eta} A_{V}\bigr) R_{V}.
\end{equation*}
Recalling \eqref{ann-loc-coefficient-derivative-bound}, we get $\norm{\widetilde{C}_{V}}_{L^{\infty}} \leq C(1 + K)$. Applying the characteristic construction of Step 1 to this system and employing $\partial_{\xi} W = F_{V} - A_{V} P$, we establish
\begin{equation}\label{ann-loc-linear-C1-estimate}
\norm{\mathscr{D} W}_{L^{\infty}} \leq \bigl(C_{\mathrm{dat}} + C \iota(1 + K)\bigr) \exp\{C \iota (1 + K)\}.
\end{equation}

To justify these calculations, take smooth approximations $V_{m} \to V$ in $C^{1}(Q_{\iota})$, and set
\begin{equation*}
Y_{0, m}(\eta) = V_{m}(\xi_{0}, \eta), \quad A_{m} = \mathscr{A}(\eta, V_{m}), \quad F_{m} = \mathscr{F}(\eta, V_{m}).
\end{equation*}
Then $Y_{0, m} \to Y_{0}$ in $C^{1}([a_{0}, 1])$, while
$A_{m} \to A_{V}$ and $F_{m} \to F_{V}$ in $C^{1}(Q_{\iota})$. For sufficiently large $m$, the approximations remain in the fixed coefficient neighborhood, satisfy uniform characteristic bounds, and obey $\norm{\mathscr{D} V_{m}}_{L^{\infty}} \leq K + 1$. For $j \in \{a, b\}$, select smooth functions $\widetilde{h}_{j, m} \to h_{j}$ in $C^{1}([\xi_{0}, \xi_{0} + L_{b}])$, and define
\begin{equation}\label{ann-approx-corrected-data}
\begin{aligned}
h_{j,m}(\xi) \doteq & \widetilde{h}_{j, m}(\xi) + B_{j} Y_{0, m}(\eta_{j}) - \widetilde{h}_{j, m}(\xi_{0})\\
&+ (\xi - \xi_{0})\Bigl\{B_{j}\bigl[F_{m}(\xi_{0}, \eta_{j}) - A_{m}(\xi_{0}, \eta_{j}) Y_{0, m}^{\prime} (\eta_{j})\bigr] - \widetilde{h}_{j, m}^{\prime}(\xi_{0})\Bigr\}.
\end{aligned}
\end{equation}
These data satisfy both corner compatibility conditions exactly. The coefficients of $1$ and $\xi - \xi_{0}$ in the correction tend to zero by the original compatibility conditions. Hence $h_{j, m} \to h_{j}$ in $C^{1}([\xi_{0}, \xi_{0} + L_{b}])$. Let $W_{m}$ solve the corresponding frozen linear problem \eqref{ann-loc-frozen}. The smooth characteristic construction and matching first order corner data give $W_{m} \in C^{2}(Q_{\iota})$, with $C^{2}$ regularity in each the open characteristic subregions. The preceding estimates \eqref{ann-loc-linear-C1-estimate} yield
\begin{equation}\label{ann-approx-uniform-derivative-bound}
\norm{\mathscr{D} W_{m}}_{L^{\infty}} \leq \bigl(C_{\text{dat}} + C \iota(1 + K)\bigr) \exp\{C \iota(1 + K)\} \leq M_{K},
\end{equation}
where $M_{K}$ can be chosen independently of $m$ and $0 < \iota \leq 1$.

\textbf{Stpe 3. Estimates of the continuity modulus.} Let $\mu_{m}(h)$ denote the continuity modulus of $\mathscr{D} W_{m}$
\begin{equation*}
\mu_{m}(h) \doteq \sup_{\substack{ (\xi, \eta), (\widetilde{\xi}, \widetilde{\eta}) \in Q_{\iota} \\ |\xi - \widetilde{\xi}| + |\eta - \widetilde{\eta}| \leq h}} \Big|\mathscr{D} W_{m}(\xi, \eta) - \mathscr{D} W_{m}(\widetilde{\xi}, \widetilde{\eta})\Big|_{\infty}.
\end{equation*}
The known coefficients and data in the differentiated characteristic formulas converge uniformly, and thus possess a common continuity modulus $\mu_{*}$, that has been enlarged to include $h$. Indeed, for instance,
\begin{equation*}
|Y_{0, m}^{\prime}(\eta) - Y_{0, m}^{\prime}(\widetilde{\eta})|_{\infty} \leq 2 \norm{Y_{0, m}^{\prime} - Y_{0}^{\prime}}_{C^{0}([a_{0}, 1])} + |Y_{0}^{\prime}(\eta) - Y_{0}^{\prime}(\widetilde{\eta})|_{\infty}.
\end{equation*}
Given $h > 0$, the first term is small provided $m$ is sufficiently large, and the second is small when $|\eta-\widetilde\eta|$ is small. Noting that the uniform continuity of the finitely many remaining functions yields the same conclusion for all $m$, we treat the remaining known terms in an identical manner. Taking the maximum of the resulting moduli and adding $h$, we obtain a common nondecreasing function $\mu_{*}$ such that
\begin{equation*}
\mu_{*}(h) \geq h, \quad \mu_{*}(h) \longrightarrow 0 \quad \text{as} \quad h \downarrow 0.
\end{equation*}

Set $P_{m} = \partial_{\eta} W_m, \  \mathfrak{p}_{m} = L_{V_{m}} P_{m}$. Combining \eqref{ann-approx-uniform-derivative-bound} and the uniform Lipschitz bound for $L_{V_{m}}$, we get
\begin{equation*}
|\mathfrak{p}_{m}(\xi, \eta) - \mathfrak{p}_{m}(\widetilde{\xi}, \widetilde{\eta})|_{\infty} \leq C \mu_{m}(h) + C_{K}h
\end{equation*}
for points at distance at most $h$. Consequently, the differences of the integrands in the differentiated characteristic formulas \eqref{ann-loc-governed-derivetive-eq} are bounded by $C_{K} \bigl(\mu_{*}(h) + \mu_{m}(h)\bigr)$. As in Step 1, the outgoing boundary traces are eliminated by integration back to the initial section, whereby all remaining unknown terms are contained in integrals. Thanks to the uniform Lipschitz continuity of the characteristic curves and their intersection maps with the initial section and boundaries, a comparison of the corresponding integral representations yields
\begin{equation}\label{ann-approx-continuity-modulus}
\mu_{m}(h) \leq C_{K} \mu_{*}(C_{0}h) + C_{K} \iota \mu_{m}(C_{0}h), \quad C_{0} \geq 1.
\end{equation}
Here the endpoint variations are absorbed by $\mu_{*}(h) \geq h$, and the factor $\iota$ comes from the integration lengths. The estimate for $\partial_{\xi} W_{m}$ is derived from $\partial_{\xi} W_{m} = F_{m} - A_{m} P_{m}$. For points on opposite sides of a corner characteristic, the same comparison relies on the matching derivative traces. The constants in \eqref{ann-approx-continuity-modulus} depend only on the uniform bounds, not on $m$ or the particular continuity modulus. Taking $\iota$ so that $C_{K} \iota < 1$, and then iterating \eqref{ann-approx-continuity-modulus}, we arrive at
\begin{equation}\label{ann-approx-common-modulus-estimate}
\sup_{m} \mu_{m}(h) \leq C_{K} \sum_{\ell = 0}^{N-1} (C_{K} \iota)^\ell \mu_{*}(C_{0}^{\ell + 1}h) + 2M_{K} (C_{K} \iota)^N.
\end{equation}
With $N$ chosen large first and $h \downarrow 0$ subsequently, one obtains $\lim_{h \downarrow 0} \sup_{m} \mu_{m}(h) = 0$. Thus $\mathscr{D} W_{m}$ is equicontinuous.

Applying the bounds \eqref{annular-data-bounds} and \eqref{ann-approx-uniform-derivative-bound} to the boundary data, we deduce a uniform bound for $W_{m}$. As a result, the existence of a subsequence converging in $C^{1}(Q_{\iota})$ follows from the Arzel\`a–Ascoli theorem and the fundamental theorem of calculus. Moreover, its limit solves the original frozen problem \eqref{ann-loc-nonlinear-iteration} and coincides with the continuous solution constructed in Step 1. Hence, this solution belongs to $C^{1}$, and \eqref{ann-loc-linear-C1-estimate} is valid for the original data.

\textbf{Step 4. Nonlinear iteration and uniform convergence.} Set $Y^{0}(\xi, \eta) = Y_{0}(\eta)$. For each $n \geq 0$, define $Y^{n+1}$ by the linear boundary value problem
\begin{equation}\label{ann-loc-nonlinear-iteration}
\begin{cases}
\partial_{\xi} Y^{n+1} + \mathscr{A}(\eta, Y^{n}) \partial_{\eta} Y^{n+1} = \mathscr{F}(\eta, Y^{n}), & (\xi, \eta) \in (\xi_{0}, \xi_{0} + \iota) \times (a_{0}, 1),\\
Y^{n+1}(\xi_{0}, \eta) = Y_{0}(\eta), & \eta \in (a_{0}, 1),\\
B_{j} Y^{n+1}(\xi, j) = h_{j}(\xi), & j \in \{a, b\}, \quad \xi \in (\xi_{0}, \xi_{0} + \iota).
\end{cases}
\end{equation}
As $Y^{n}(\xi_{0}, \eta) = Y_{0}(\eta) \ (n \geq 0)$, the compatibility conditions of zeroth- and first-order at the corners of the iteration problem \eqref{ann-loc-nonlinear-iteration} are satisfied. Choose
\begin{equation*}
K > \max \{M_{0}, 2C_{\text{dat}} + 1\}.
\end{equation*}
By reducing $\iota$ and using \eqref{ann-loc-linear-C1-estimate}, we infer from $\norm{\mathscr{D} Y^{n}}_{L^{\infty}} \leq K$ that $\norm{\mathscr{D} Y^{n+1}}_{L^{\infty}} \leq K$. Furthermore,
\begin{equation*}
\norm{Y^{n+1}(\xi, \cdot) - Y_{0}}_{L^{\infty}} \leq K (\xi - \xi_{0}).
\end{equation*}
If $K \iota \leq \delta_{\text{adm}}/4$, the initial assumption in \eqref{annular-data-bounds} implies
\begin{equation}\label{ann-loc-iterate-admissibility}
\norm{Y^{n+1}(\xi, \cdot) - Y_{\text{in}}(\xi_{0}, \cdot)}_{L^{\infty}} \leq \frac{3 \delta_{\text{adm}}}{4}.
\end{equation}
Thus $(\eta, Y^{n+1}(\xi, \eta)) \in \mathcal{K}_{\delta_{\text{adm}}}$, which indicates that the iterates remain admissible, and the construction is well-defined on a common interval.

For $n \geq 1$, put $\mathfrak{Y}^{n} = Y^{n} - Y^{n-1}$. Subtracting successive equations in \eqref{ann-loc-nonlinear-iteration}, we find
\begin{equation*}
\partial_{\xi} \mathfrak{Y}^{n+1} + \mathscr{A}(\eta, Y^{n}) \partial_{\eta} \mathfrak{Y}^{n+1} = \mathscr{F}(\eta, Y^{n}) - \mathscr{F}(\eta, Y^{n-1}) - \bigl(\mathscr{A}(\eta, Y^{n}) - \mathscr{A}(\eta, Y^{n-1})\bigr) \partial_{\eta} Y^{n}.
\end{equation*}
The boundary data for $\mathfrak{Y}^{n+1}$ vanish as well. With its source bounded by $C(1 + K)|\mathfrak{Y}^{n}|$, recalling \eqref{ann-loc-zero-data-estimate} provides
\begin{equation*}
\norm{\mathfrak{Y}^{n+1}}_{L^{\infty}} \leq C \iota (1 + K) \exp\{C\iota (1 + K)\} \norm{\mathfrak{Y}^{n}}_{L^{\infty}}.
\end{equation*}
Therefore, we select $\iota$ in such a way that the coefficient is at most $1/2$. Accordingly, $Y^{n}$ converges uniformly to a function $Y$.

\textbf{Step 5. $C^{1}$ convergence and existence.} For $h \geq 0$, the joint continuity modulus of $\mathscr{D} Y^{n}$ and the continuity modulus at fixed data are defined below
\begin{equation}\label{ann-loc-joint-continuous-modulus}
\begin{aligned}
&\omega_{n}(h) \doteq \sup_{\substack{ (\xi, \eta), (\widetilde{\xi}, \widetilde{\eta}) \in Q_\iota \\ |\xi - \widetilde{\xi}| + |\eta - \widetilde{\eta}| \leq h}} \Big|\mathscr{D} Y^{n}(\xi, \eta) - \mathscr{D} Y^{n}(\widetilde{\xi}, \widetilde{\eta})\Big|_{\infty},\\
\omega_{\text{dat}}(h) \doteq h +& \sup_{\substack{\eta,  \widetilde{\eta} \in [a_{0}, 1] \\  |\eta - \widetilde{\eta}| \leq h}} \Big|Y_{0}^{\prime}(\eta) - Y_{0}^{\prime}(\widetilde{\eta})\Big|_{\infty} + \sum_{j \in \{a, b\}} \sup_{\substack{\xi,  \widetilde{\xi} \in [\xi_{0}, \xi_{0} + L_{b}] \\  |\xi - \widetilde{\xi}| \leq h}} \Big|h_{j}^{\prime}(\xi) - h_{j}^{\prime}(\widetilde{\xi})\Big|_{\infty}.
\end{aligned}
\end{equation}
In view of the uniform boundedness of the first derivatives established above, we arrive at $0 \leq \omega_{n}(h) \leq 2K$. In conjunction with the definition of $\omega_{\text{dat}}$ and the boundedness \eqref{annular-data-bounds} of the boundary values, one shows $\omega_{\text{dat}}(h) \to 0$ as $h \to 0$.

By applying the first derivative characteristic integral relations justified in Step 2 to the linear problem defining $Y^{n+1}$, we note that their coefficients depend on $\eta,\ Y^{n}$ and $\mathscr{D} Y^{n}$. Consequently, by virtue of the uniform $C^{2}$ coefficient bounds and the bound for $\mathscr{D} Y^{n}$, their differences at nearby points are controlled by $C_{K} (h + \omega_{n}(h))$. The unknown derivative factors contribute an additional term $C_{K} \omega_{n+1}(h)$. The characteristic curves and their intersection maps are uniformly Lipschitz. Hence, when the characteristic formulas are compared at points of distance at most $h$, the prescribed derivative data contribute at most $C_{K} \omega_{\text{dat}}(C_{0}h)$. By expressing the outgoing boundary derivatives through integration back to the initial section, all unknown derivative terms are kept inside integrals of length at most $\iota$. Their variations are controlled by $\omega_{n}$ and $\omega_{n+1}$, which correspond to the preceding and current iterates, respectively. A comparison of the integral representations yields the estimate for $\partial_{\eta} Y^{n+1}$, while the identity $\partial_{\xi} Y^{n+1} = \mathscr{F}(\eta, Y^{n}) - \mathscr{A}(\eta, Y^{n}) \partial_{\eta} Y^{n+1}$ provides the corresponding estimate for $\partial_{\xi} Y^{n+1}$. By means of the matching derivative traces across the corner characteristics, we obtain on the whole of $Q_{\iota}$
\begin{equation}\label{ann-loc-nonlinear-modulus} \omega_{n+1}(h) \leq C_{K} \omega_{\text{dat}}(C_{0}h) + C_{K} \iota \bigl(\omega_{n}(C_{0}h) + \omega_{n+1}(C_{0}h)\bigr).
\end{equation}
The constants depend only on the fixed bounds and $K$, not on $n$ or the particular data modulus.
	
Set
\begin{equation*}
\Omega_{\text{nzz}}(h) \doteq \sup_{n \geq 0} \omega_{n}(h) \leq 2K.
\end{equation*}
Taking $C_{0} \geq 1$ and reducing $\iota$ so that $2C_{K} \iota < 1$, we obtain
\begin{equation*}
\Omega_{\text{nzz}}(h) \leq C_{K} \omega_{\text{dat}}(C_{0}h) + 2C_{K} \iota \Omega_{\text{nzz}}(C_{0}h).
\end{equation*}
Hence, for every positive integer $N$,
\begin{equation*}
\Omega_{\text{nzz}}(h) \leq C_{K} \sum_{\ell = 0}^{N-1} (2C_{K} \iota)^{\ell} \omega_{\text{dat}}(C_{0}^{j + 1}h) + 2K (2C_{K} \iota)^{N}.
\end{equation*}
First choose $N$ sufficiently large, then let $h \downarrow 0$. This proves $\Omega_{\text{nzz}}(h) \to 0$, and therefore the first derivatives are equicontinuous. Invoking the Arzel\`a–Ascoli theorem, one can extract a subsequence of $\mathscr{D} Y^{n}$ that converges uniformly. An application of the fundamental theorem of calculus, together with the uniform convergence of $Y^{n}$,  identifies its limit with $\mathscr{D} Y$. Therefore, $Y \in C^{1}(Q_{\iota})$. Since every convergent subsequence of $\mathscr{D} Y^{n}$ possesses the same limit, relative compactness entails the convergence of the entire sequence $Y^{n} \to Y$ in $C^{1}(Q_{\iota})$. Passing to the limit in the iteration equations and boundary conditions establishes that $Y$ solves the nonlinear problem and satisfies the asserted bounds.

\textbf{Step 6. Uniqueness.} For two $C^{1}$ solutions $Y$ and $\widetilde{Y}$ with $(\eta, Y),\ (\eta, \widetilde{Y}) \in \mathcal{K}_{\delta_{\text{adm}}}$, their difference $Y_{\text{ndif}} = Y - \widetilde{Y}$ satisfies
\begin{equation*}
\partial_{\xi}Y_{\text{ndif}} + \mathscr{A}(\eta, Y) \partial_{\eta}Y_{\text{ndif}} = \mathscr{F}(\eta, Y) - \mathscr{F}(\eta, \widetilde{Y}) - \bigl(\mathscr{A}(\eta, Y) - \mathscr{A}(\eta, \widetilde{Y})\bigr) \partial_{\eta} \widetilde{Y}
\end{equation*}
with zero boundary data. Applying the boundedness of the first derivatives of the solutions, we deduce from \eqref{ann-loc-zero-data-estimate} that
\begin{equation*}
\norm{Y_{\text{ndif}}(\xi,\cdot)}_{L^{\infty}} \leq C \int_{\xi_{0}}^{\xi} \norm{Y_{\text{ndif}}(s, \cdot)}_{L^{\infty}} \mathrm{d} s,
\end{equation*}
where $C$ may additionally depend on their $C^{1}$ norms. Gronwall's inequality thereby yields $Y_{\text{ndif}} = 0$.
	
Finally, the upper bounds on $\iota$ are determined by the fixed coefficient and characteristic bounds, $a_{0},\ \delta_{\text{adm}},\ M_{0}$ and $L_{b}$. Consequently, a uniform positive length $\iota_{*}$ can be chosen for all data satisfying the stated bounds and compatibility conditions. In the equicontinuity arguments, $\iota_{*}$ remains fixed as the distance $h$ between comparison points tends to zero.  These arguments therefore require no further reduction of $\iota_{*}$, and $\iota_{*}$ is independent of the continuity moduli of $Y_{0}^{\prime},\ h_{a}^{\prime}$ and $h_{b}^{\prime}$. This completes the proof.
\end{proof}

\subsection{Uniform a priori estimates}
Let $W(\xi, \eta) = (w_{1}, w_{2}, w_{3}, w_{4}, w_{5})^{\top} \doteq Y(\xi, \eta) - Y_{\text{in}}(\xi, \eta)$. Then we have
\begin{equation}\label{Diff-GovernEq-W}
\partial_{\xi} W + \mathscr{A}^{1}(\xi, \eta, W) \partial_{\eta} W = \mathscr{F}^{1}(\xi, \eta, W),
\end{equation}
where
\begin{equation*}
\mathscr{A}^{1}(\xi, \eta, W) \doteq \mathscr{A}(\eta, Y_{\text{in}}(\xi, \eta) + W), \quad \mathscr{F}^{1}(\xi, \eta, W) \doteq \mathscr{F}(\eta, Y_{\text{in}}(\xi, \eta) + W) - \mathscr{F}(\eta, Y_{\text{in}}(\xi, \eta)).
\end{equation*}
For ease of subsequent discussion, its component form is written out as follows
\begin{equation}
\begin{aligned}
\partial_{\xi} w_{1} - \frac{\mathfrak{a}_{2}}{\Delta} \partial_{\eta} w_{1} + \frac{\mathfrak{a}_{3}}{\Delta} \partial_{\eta} w_{2} &= \mathscr{F}_{1}^{1},\\
\partial_{\xi} w_{2} + \frac{\mathfrak{a}_{1}}{\Delta} \partial_{\eta} w_{1} + \frac{\mathfrak{a}_{2}}{\Delta} \partial_{\eta} w_{2} &= \mathscr{F}_{2}^{1},\\
\partial_{\xi} w_{3} &= \mathscr{F}_{3}^{1},\\
\partial_{\xi} w_{4} &= \mathscr{F}_{4}^{1},\\
\partial_{\xi} w_{5} &= \mathscr{F}_{5}^{1},
\end{aligned}
\end{equation}
where
\begin{align*}
&\frac{\mathfrak{a}_{1}}{\Delta} = \frac{r \rho^{2} c^{2} q^{3} \cos w_{1}}{2M \eta (u^{2} - c^{2})}, \quad - \frac{\mathfrak{a}_{2}}{\Delta} = \frac{r \rho c^{2} q \sin w_{1}}{2M \eta (u^{2} - c^{2})}, \quad \frac{\mathfrak{a}_{3}}{\Delta} = \frac{r \cos w_{1} (q^{2} - c^{2})}{2M \eta q (u^{2} - c^{2})}, \quad \mathscr{F}_{1}^{1} = - \frac{\mathfrak{a}_{2}}{\Delta} \big(\mathfrak{f} - \frac{\mathfrak{k} w_{1}}{\eta}\big), \\
&\mathscr{F}_{2}^{1} = \frac{\mathfrak{a}_{1}}{\Delta} \big(\mathfrak{f} - \frac{\mathfrak{k} w_{1}}{\eta}\big) - p_{\text{in}}^{\prime}, \quad \mathscr{F}_{3}^{1} = \frac{\mathfrak{q}_{0} \varphi(T) Z}{uT} - \frac{\mathfrak{q}_{0} \varphi(T_{\text{in}}) Z_{\text{in}}}{u_{\text{in}} T_{\text{in}}}, \quad \mathscr{F}_{4}^{1} = - \frac{\varphi(T) Z}{u} + \frac{\varphi(T_{\text{in}}) Z_{\text{in}}}{u_{\text{in}}}, \\
& \mathscr{F}_{5}^{1} = \tan w_{1}, \quad (w_{1}, w_{2}, w_{3}, w_{4}, w_{5}) = (\theta, p - p_{\text{in}}, S - S_{\text{in}}, Z - Z_{\text{in}}, r - R_{0} \eta).
\end{align*}
The corresponding boundary conditions read
\begin{equation}\label{EqW-BoundaryCons}
W(0, \eta) = 0, \quad w_{1}(\xi, a_{0}) = 0, \quad w_{1}(\xi, 1) = h_{w}(\xi),
\end{equation}
while the second equation of \eqref{Inverse-Radius} becomes
\begin{equation*}
\partial_{\eta} w_{5} = \frac{2M \eta}{(R_{0} \eta + w_{5}) \rho q \cos w_{1}} - R_{0}.
\end{equation*}

The above results show that the boundary value problem \eqref{Diff-GovernEq-W}, \eqref{EqW-BoundaryCons} has a local solution. Hence, one may assume that there exists $0 < X < L$ such that the problem \eqref{Diff-GovernEq-W}, \eqref{EqW-BoundaryCons} has a unique $C^{1}$ solution on
\begin{equation*}
\Omega_{X} = \Big\{(\xi, \eta) : 0 < \xi < X, a_{0} < \eta < 1\Big\}.
\end{equation*}
To establish a uniform $C^{1}$ norm estimate for the solution, the following series of lemmas is employed to obtain the desired bound.

Before stating the estimate of this subsection, we fix the norms used below. For $\mathsf{x} = (x_{1}, x_{2}, x_{3}, x_{4}, x_{5})^{\top}$, $\mathsf{y} = (y_{1}, y_{2}, y_{3}, y_{4}, y_{5})^{\top} \in \mathbb{R}^{5}$ and $A = (a_{ij})_{5 \times 5} \in \mathbb{R}^{5 \times 5}$, let $F : \mathbb{R}^{5} \times \mathbb{R}^{5} \to \mathbb{R}^{5}$ be a bilinear function. The vector norm is taken to be the standard Euclidean norm
\begin{equation*}
|\mathsf{x}| \doteq \sqrt{\sum_{i = 1}^{5} x_{i}^{2}}.
\end{equation*}
The norm of the matrix $A$ is chosen to be its induced operator norm
\begin{equation*}
\norm{A}_{\text{mat}} \doteq \sup_{|\mathsf{x}| = 1} |A \mathsf{x}|.
\end{equation*}
The norm of the bilinear function $F$ is defined below
\begin{equation*}
\norm{F}_{\text{bil}} \doteq \sup_{|\mathsf{x}| = |\mathsf{y}| = 1} |F[\mathsf{x}, \mathsf{y}]|.
\end{equation*}
Furthermore, the $L^{\infty}$ norms of vector valued and matrix valued functions are given by
\begin{equation*}
\norm{\mathsf{x}}_{L^{\infty}(\Omega)} \doteq \esssup_{(\xi, \eta) \in \Omega}|\mathsf{x}(\xi, \eta)| \quad \text{and} \quad \norm{A}_{L^{\infty}(\Omega)} \doteq \esssup_{(\xi, \eta) \in \Omega} \norm{A(\xi, \eta)}_{\text{mat}}.
\end{equation*}

\begin{lemma}\label{Lem-ReflectCharac-Est}
Consider the system
\begin{equation}\label{Axi-CharacEq}
\begin{cases}
\partial^{-} z_{-} = \mathfrak{Z}_{-},\\
\partial^{+} z_{+} = \mathfrak{Z}_{+}, \quad (\xi, \eta) \in \Omega_{X},\\
\partial^{0} z_{0} = \mathfrak{Z}_{0},
\end{cases}
\end{equation}
with boundary conditions
\begin{equation}\label{Axi-BoundaryConds}
\begin{cases}
(z_{-}, z_{+}, z_{0})(0, \eta) = (z_{-}^{0}, z_{+}^{0}, z_{0}^{0})(\eta), & \eta \in (a_{0}, 1),\\
z_{+}(\xi, a_{0}) = z_{+}^{a_{0}}(\xi), & \xi \in (0, X),\\
z_{-}(\xi, 1) = z_{-}^{1}(\xi), & \xi \in (0, X),
\end{cases}
\end{equation}
where
\begin{equation*}
\partial^{i} \doteq \partial_{\xi} + \lambda_{i} \partial_{\eta} \quad (i = +, -, 0).
\end{equation*}
Assume that \\
(i). $\mathfrak{Z}_{j} \in C^{0}(\overline{\Omega_{X}}) \ (j = +, -, 0)$;\\
(ii). there exists a constant $d_{0} > 0$ such that $|z_{j}(0, \eta)| \leq d_{0} \ (j = +, -, 0)$;\\
(iii). on the upper and lower boundaries,
\begin{equation}\label{Incoming-Rela1}
z_{-}(\xi, 1) = c_{b}(\xi) z_{+}(\xi, 1) + d_{b}(\xi)
\end{equation}
and
\begin{equation}\label{Incoming-Rela2}
z_{+}(\xi, a_{0}) = c_{a}(\xi) z_{-}(\xi, a_{0}) + d_{a}(\xi)
\end{equation}
hold, respectively, and constant $R_{b} > 0$ exists such that $|c_{a}|, |c_{b}|, |d_{a}|, |d_{b}| \leq R_{b}$. Then
\begin{equation}\label{Axi-zero-Est}
\norm{(z_{+}, z_{-}, z_{0})}_{L^{\infty}(\overline{\Omega_{X}})} \leq \mathcal{C}_{X} \Big(d_{0} + R_{b} + \int_{0}^{X} \max_{i \in \{+, -, 0\}} \norm{\mathfrak{Z}_{i}(t, \cdot)}_{L^{\infty}} \mathrm{d} t\Big),
\end{equation}
where
\begin{equation*}
\mathcal{C}_{X} = (M_{X} + 1) R_{a}^{M_{X}}, \quad M_{X} = 1 + \left\lfloor \frac{\overline{\Lambda} X}{1 - a_{0}} \right\rfloor, \quad R_{a} = \max(1, R_{b}).
\end{equation*}
\end{lemma}

\begin{proof}
Take any $Q = (\xi, \eta) \in \Omega_{X}$. For the characteristic equation corresponding to the zero eigenvalue, as $\lambda_{0} = 0$, the backward $C_{0}$ characteristic from arrives directly at the entrance. Direct integration then yields
\begin{equation*}
z_{0}(\xi, \eta) = z_{0}(0, \eta) + \int_{0}^{\xi} \mathfrak{Z}_{0}(t, \eta) \mathrm{d}t,
\end{equation*}
so that
\begin{equation*}
|z_{0}(\xi, \eta)| \leq d_{0} + \int_{0}^{X} \norm{\mathfrak{Z}_{0}(t, \cdot)}_{L^{\infty}} \mathrm{d} t \leq \mathcal{C}_{X} \Big(d_{0} + R_{b} + \int_{0}^{X} \max_{i \in \{+, -, 0\}} \norm{\mathfrak{Z}_{i}(t, \cdot)}_{L^{\infty}} \mathrm{d} t\Big).
\end{equation*}

Consider the backward characteristic curve of $C_{i} \ \big(i \in \bigl\{+, -\bigr\}\big)$ passing through $Q$, which satisfies
\begin{equation}\label{Axi_Charac-curve}
\frac{\mathrm{d} \Gamma_{i}(t; \xi, \eta)}{\mathrm{d} t} = \lambda_{i}(t, \Gamma_{i}(t; \xi, \eta)), \quad \Gamma_{i}(\xi; \xi, \eta) = \eta.
\end{equation}
The $C^{1}$ regularity of wave speed guarantees a unique curve until its first backward intersection with $x = 0$ or the upper and lower boundaries. In addition, the sign of the wave speed implies that a backward $C_{+}$ characteristic curve can hit only $x = 0$ or the lower boundary, whereas a $C_{-}$ characteristic only $x = 0$ or the upper boundary. If the backward characteristic first intersects a boundary, denote the intersection point by $B_{11} = (\xi_{1}, \eta_{1})$, Direct integration of the characteristic equation \eqref{Axi-CharacEq} gives
\begin{equation*}
z_{i}(\xi, \eta) = z_{i}(\xi_{1}, \eta_{1}) + \int_{\xi_{1}}^{\xi} \mathfrak{Z}_{i}(t, \Gamma_{i}(t; \xi, \eta)) \mathrm{d} t.
\end{equation*}
At this point, impose the incoming boundary conditions \eqref{Incoming-Rela1}--\eqref{Incoming-Rela2} and continue backward tracing along the outgoing characteristic family. Repeat this process until the entrance boundary is reached.

Without loss of generality, let the backward $C_{i}$ characteristic from $Q$ meet the upper and lower boundaries $m$ times ($n \geq 0$) before reaching $\xi = 0$, with abscissae $\xi = \xi_{0} > \xi_{1} > \cdots > \xi_{m} > 0$. From the fixed sign of the wave speed and the incoming relations \eqref{Incoming-Rela1}--\eqref{Incoming-Rela2}, it follows that consecutive intersections with the upper and lower boundaries satisfy
\begin{equation}
1 - a_{0} = \Bigg|\int_{\xi_{k + 1}}^{\xi_{k}} \lambda_{i_{k}}(t, \Gamma_{k}(t)) \mathrm{d} t\Bigg| \leq \overline{\Lambda}(\xi_{k} - \xi_{k + 1}), \quad 1 \leq k < m.
\end{equation}
Summing yields $(m - 1)(1 - a_{0}) \leq \overline{\Lambda} X$, and hence $m \leq M_{X}$.  Moreover, if the backward $C_{i}$ characteristic from $Q$ intersected the upper and lower boundaries infinitely many times, then $n \leq M_{X}$ for every finite $n$, which is a contradiction.

For the $k$-th segment $(0 \leq k \leq m)$, let family $i_{k}$ on $[\xi_{k+1}, \xi_{k}]$, and define
\begin{equation*}
I_{k} = \int_{\xi_{k+1}}^{\xi_{k}} \mathfrak{Z}_{i_{k}}(t, \Gamma_{k}(t)) \mathrm{d} t, \quad \alpha_{k} = c_{j_{k}}(\xi_{k}), \quad \beta_{k} = d_{j_{k}}(\xi_{k}) \quad (1 \leq k \leq m).
\end{equation*}
In the case of only one boundary contact, direct integration combined with the incoming relations \eqref{Incoming-Rela1}--\eqref{Incoming-Rela2} yields
\begin{equation*}
z_{i_{0}}(\xi, \eta) = \alpha_{1} z_{i_{1}}(0, \Gamma_{1}(0)) + \beta_{1} + I_{0} + \alpha_{1} I_{1}.
\end{equation*}
For two boundary contacts, we compute segment by segment. The first segment, from $Q$ to $B_{11}$, gives
\begin{equation*}
z_{i_{0}}(\xi, \eta) = \alpha_{1} z_{i_{1}}(\xi_{1}, \eta_{1}) + \beta_{1} + I_{0}.
\end{equation*}
The second, from $B_{11}$ to $B_{12}$, produces
\begin{equation*}
z_{i_{1}}(\xi_{1}, \eta_{1}) = \alpha_{2} z_{i_{2}}(\xi_{2}, \eta_{2}) + \beta_{2} + I_{1}.
\end{equation*}
and the third, from $B_{12}$ to the entrance, leads to
\begin{equation*}
z_{i_{2}}(\xi_{2}, \eta_{2}) = z_{i_{2}}(0, \Gamma_{2}(0)) + I_{2}.
\end{equation*}
Substituting these into the relation, one obtains
\begin{equation*}
z_{i_{0}}(\xi, \eta) = \alpha_{1} \alpha_{2} z_{i_{2}}(0, \Gamma_{2}(0)) + \beta_{1} + \alpha_{1} \beta_{2} + I_{0} + \alpha_{1} I_{1} + \alpha_{1} \alpha_{2} I_{2}.
\end{equation*}
For general intersection points, induction directly shows
\begin{equation}\label{Path-Inte}
z_{i_{0}}(\xi, \eta) = \Pi_{m} z_{i_{m}}(0, \Gamma_{m}(0)) + \sum_{k = 1}^{m} \Pi_{m-1} \beta_{k} + \sum_{k = 0}^{m} \Pi_{k} I_{k},
\end{equation}
where
\begin{equation*}
\Pi_{0} = 1, \quad \Pi_{k} = \Pi_{j = 1}^{k} \alpha_{j}.
\end{equation*}

In view of $|\alpha_{k}| \leq R_{b} \leq R_{a} \ (R_{a} \geq 1)$, we conclude $|\Pi_{k}| \leq R_{a}^{k} \leq R_{a}^{m}$. Also, integration over each segment deduces $|I_{k}| \leq \int_{\xi_{k+1}}^{\xi_{k}} \max_{i \in \{+, -, 0\}} \norm{\mathfrak{Z}_{i}(t, \cdot)}_{L^{\infty}} \mathrm{d} t$. Given that these intervals possess mutually disjoint interiors and exactly cover $[0, \xi]$, we arrive at
\begin{equation*}
\sum_{k = 0}^{m} |I_{k}| \leq \sum_{k = 0}^{m} \int_{\xi_{k+1}}^{\xi_{k}} \max_{i \in \{+, -, 0\}} \norm{\mathfrak{Z}_{i}(t, \cdot)}_{L^{\infty}} \mathrm{d} t = \int_{0}^{\xi} \max_{i \in \{+, -, 0\}} \norm{\mathfrak{Z}_{i}(t, \cdot)}_{L^{\infty}} \mathrm{d} t.
\end{equation*}
Therefore, recalling \eqref{Path-Inte} gets
\begin{equation}
\begin{aligned}
|z_{i_{0}}(\xi, \eta)| &\leq R_{a}^{m} d_{0} + \sum_{i = 1}^{m} R_{a}^{m} R_{b} + R^{m} \sum_{k = 0}^{m} |I_{k}|\\
&\leq R_{a}^{M_{X}} \Big(d_{0} + m R_{b} + \int_{0}^{X} \max_{i \in \{+, -, 0\}} \norm{\mathfrak{Z}_{i}(t, \cdot)}_{L^{\infty}} \mathrm{d} t\Big)\\
&\leq \big(M_{X} + 1\big) R_{a}^{M_{X}} \Big(d_{0} + R_{b} + \int_{0}^{X} \max_{i \in \{+, -, 0\}} \norm{\mathfrak{Z}_{i}(t, \cdot)}_{L^{\infty}} \mathrm{d} t\Big).
\end{aligned}
\end{equation}
This completes the proof.
\end{proof}

\begin{lemma}\label{Lem-Zero-OrderEst}
Let $W \in C^{1}(\overline{\Omega_{X}}; \mathbb{R}^{5})$ solve \eqref{Diff-GovernEq-W}, \eqref{EqW-BoundaryCons} in the fixed admissible neighborhood $\mathcal{K}_{\delta_{\text{adm}}}$. Define
\begin{equation*}
\mathcal{N}(t) = \sup_{0 \leq \xi \leq t} \Big(\norm{W(\xi, \cdot)}_{L^{\infty}} + \norm{\partial_{\eta} W(\xi, \cdot)}_{L^{\infty}}\Big).
\end{equation*}
Then
\begin{equation}\label{Zero-order-Esti}
\sup_{0 \leq \xi \leq X} \norm{W(\xi, \cdot)}_{L^{\infty}} \leq \mathcal{C}_{L} \norm{h_{w}}_{C^{0} ([0, X])} + \mathcal{C}_{L} \int_{0}^{X} \Big(\mathcal{N}(t) + \mathcal{N}(t)^{2}\Big) \mathrm{d} t,
\end{equation}
where $\mathcal{C}_{L}$ is a positive constant depending only on $L$.
\end{lemma}

\begin{proof}
Write $\mathcal{Z}_{i} = \ell_{i} W \ (i = \pm, 01, 02, 03)$ and $\mathcal{Z} = (\mathcal{Z}_{1}, \mathcal{Z}_{2}, \cdots, \mathcal{Z}_{5})^{\top}$. Specifically,
\begin{equation}\label{Rela-ZW}
\mathcal{Z}_{-} = - \frac{1}{2 \sigma} w_{1} + \frac{1}{2} w_{2}, \quad \mathcal{Z}_{+} = \frac{1}{2 \sigma} w_{1} + \frac{1}{2} w_{2}, \quad \mathcal{Z}_{01} = w_{3}, \quad \mathcal{Z}_{02} = w_{4}, \quad \mathcal{Z}_{03} = w_{5}.
\end{equation}
Hence, we have
\begin{equation*}
w_{1} = \sigma (\mathcal{Z}_{+} - \mathcal{Z}_{-}), \quad w_{2} = \mathcal{Z}_{+} + \mathcal{Z}_{-}.
\end{equation*}

The nonlinear equation \eqref{Diff-GovernEq-W} gives
\begin{equation*}
\partial^{i} W = \partial_{\xi} W + \lambda_{i} \partial_{\eta} W = \mathscr{F}^{1} + (\lambda_{i} I_{5} - \mathscr{A}^{1}) \partial_{\eta} W.
\end{equation*}
Using $\ell_{i} \mathscr{A}^{1} = \lambda_{i} \ell_{i} \ (i = \pm, 01, 02, 03)$ and differentiating the product $\mathcal{Z}_{i} = \ell_{i} W$ yields
\begin{equation}\label{CharacEq-Z}
\partial^{i} \mathcal{Z}_{i} = \ell_{i} \mathscr{F}^{1} + (\partial^{i} \ell_{i}) W,
\end{equation}
with the complete chain rule
\begin{equation*}
\partial^{i} \ell_{i} = \partial_{\xi} \ell_{i} + \lambda_{i} \partial_{\eta} \ell_{i} + \partial_{W} \ell_{i} \big[\mathscr{F}^{1} + (\lambda_{i} I_{5} - \mathscr{A}^{1}) \partial_{\eta} W\big].
\end{equation*}
More precisely,
\begin{equation}\label{CharacEq-Zcomp}
\begin{aligned}
\partial^{-} \mathcal{Z}_{-} &= -\frac{1}{2 \sigma} \mathscr{F}_{1}^{1} + \frac{1}{2} \mathscr{F}_{2}^{1} + \frac{w_{1}}{2 \sigma^{2}} \partial^{-} \sigma,\\
\partial^{+} \mathcal{Z}_{+} &= \frac{1}{2 \sigma} \mathscr{F}_{1}^{1} + \frac{1}{2} \mathscr{F}_{2}^{1} - \frac{w_{1}}{2 \sigma^{2}} \partial^{+} \sigma,\\
\partial^{0} \mathcal{Z}_{01} &= \mathscr{F}_{3}^{1},\\
\partial^{0} \mathcal{Z}_{02} &= \mathscr{F}_{4}^{1},\\
\partial^{0} \mathcal{Z}_{03} &= \mathscr{F}_{5}^{1},
\end{aligned}
\end{equation}
where
\begin{equation*}
\partial^{\pm} \sigma = \partial_{\xi} \sigma + \lambda_{\pm} \partial_{\eta} \sigma + \partial_{W} \sigma \big[\mathscr{F}^{1} + (\lambda_{\pm} I_{5} - \mathscr{A}^{1}) \partial_{\eta} W\big].
\end{equation*}

Next, we show that the right hand side of \eqref{CharacEq-Zcomp} above is bounded. In view of the fact that $W$ is a solution of the system \eqref{Diff-GovernEq-W}, \eqref{EqW-BoundaryCons} within the fixed admissible set, one may choose $\delta_{\text{adm}}$ such that for every $(\eta, W) \in \mathcal{K}_{\delta_{\text{adm}}}$, we have every segment $(\eta, Y_{\text{in}} + tW) \ (0 \leq t \leq 1)$ remains in $\mathcal{K}_{\delta_{\text{adm}}}$ and  $\eta \geq a_{0},\ \rho \geq \rho_{*} > 0,\ T \geq T_{*} > 0,\ u \geq u_{*} > 0,\ u^{2} - c^{2} \geq d_{\text{min}} > 0$. Thus there exists $\sigma_{*}, \sigma^{*}, C_{f} > 0$ with
\begin{equation*}
0 < \sigma_{*} < \sigma < \sigma^{*}, \quad C_{f}^{-1} |W| \leq |\mathcal{Z}| \leq C_{f} |W|.
\end{equation*}
Moreover, by virtue of the state equation and the ignition function $\varphi \in C^{2}$, it follows that $\mathscr{F} \in C^{2}$ in some open neighborhood of $\mathcal{K}_{\delta_{\text{adm}}}$. We then define
\begin{align*}
\mathcal{M}_{1} &\doteq \max_{(\eta, Y) \in \mathcal{K}_{\delta_{\text{adm}}}} \norm{\partial_{Y} \mathscr{F}(\eta, Y)}_{\text{mat}}, \\
\mathcal{M}_{2} &\doteq \max_{(\eta, Y) \in \mathcal{K}_{\delta_{\text{adm}}}} \norm{\partial_{\eta Y} \mathscr{F}(\eta, Y)}_{\text{mat}}, \\
\mathcal{M}_{3} &\doteq \max_{(\eta, Y) \in \mathcal{K}_{\delta_{\text{adm}}}} \norm{\partial_{YY} \mathscr{F}(\eta, Y)}_{\text{bil}}.
\end{align*}
By the fundamental theorem of calculus, we obtain
\begin{equation}\label{UpperBound-F1}
|\mathscr{F}^{1}(\xi, \eta, W)| = \Bigg|\int_{0}^{1} \partial_{Y} \mathscr{F}(\eta, Y_{\text{in}} + tW)W \mathrm{d} t \Bigg| \leq \mathcal{M}_{1} |W|.
\end{equation}
Differentiating with $\xi, W$ fixed deduces
\begin{align*}
\partial_{\eta} \mathscr{F}^{1}(\xi, \eta, W) &= \partial_{\eta} \mathscr{F}(\eta, Y_{\text{in}} + W) - \partial_{\eta} \mathscr{F}(\eta, Y_{\text{in}}) + \big[\partial_{Y} \mathscr{F}(\eta, Y_{\text{in}} + W) - \partial_{Y} \mathscr{F}(\eta, Y_{\text{in}})\big] \partial_{\eta} Y_{\text{in}}\\
&= \int_{0}^{1} \bigg\{\partial_{\eta Y} \mathscr{F}(\eta, Y_{\text{in}} + tW)W + \partial_{YY} \mathscr{F}(\eta, Y_{\text{in}} + tW)[W, \partial_{\eta} Y_{\text{in}}]\bigg\} \mathrm{d} t.
\end{align*}
Consequently, recalling $\partial_{\eta} Y_{\text{in}} = R_{0} \textbf{e}_{r}$ derives
\begin{equation}\label{UpperBound-DerivF1}
| \partial_{\eta} \mathscr{F}^{1}| \leq (\mathcal{M}_{2} + R_{0} \mathcal{M}_{3}) |W|.
\end{equation}
According to the above expressions for $\partial^{i} \ell_{i}$ and $\partial^{\pm} \sigma$, the above boundednesses \eqref{UpperBound-F1}--\eqref{UpperBound-DerivF1} mean that $|\partial^{i} \ell_{i}| + |\partial^{\pm} \sigma| \leq \mathcal{C} \big(1 + |W| + |\partial_{\eta} W |\big)$ for some positive constant $\mathcal{C}$. Therefore, if $\mathfrak{Z}_{i}^{0} \ (i = 1,2,\cdots,5)$ denotes the right hand side of \eqref{CharacEq-Z}, then
\begin{equation}\label{UpperBound-Z}
\begin{aligned}
&| \mathfrak{Z}_{i}^{0} | \leq \mathcal{C} \Big(|W| + |W|^{2} + |W| \cdot |\partial_{\eta} W|\Big),\\
&\max_{i} \norm{\mathfrak{Z}_{i}^{0}(t, \cdot)}_{L^{\infty}} \leq \mathcal{C} \big(\mathcal{N}(t) + \mathcal{N}(t)^{2}\big).
\end{aligned}
\end{equation}

Combining \eqref{Rela-ZW} and the boundary conditions \eqref{EqW-BoundaryCons} leads to
\begin{equation}
\mathcal{Z}_{+}(\xi, a_{0}) = \mathcal{Z}_{-}(\xi, a_{0}), \quad \mathcal{Z}_{-}(\xi, 1) = \mathcal{Z}_{+}(\xi, 1) - \frac{h_{w}(\xi)}{\sigma(\xi, 1)}.
\end{equation}
Hence the coefficient $R_{b} = \max \big\{1, \sigma_{*}^{-1} \norm{h_{w}}_{C^{0}([0, X])}\big\}$ and $\mathcal{Z}_{i}(0, \eta) = 0 \ (i = 1,2, \cdots, 5)$. In conclusion, applying Lemma \ref{Lem-ReflectCharac-Est} and \eqref{UpperBound-Z}, we infer
\begin{equation}
\sup_{0 \leq \xi \leq X} \norm{W(\xi, \cdot)}_{L^{\infty}} \leq C_{f} \norm{Z}_{L^{\infty}} \leq \mathcal{C}_{L} \norm{h_{w}}_{C^{0}([0, X])} + C_{L} \int_{0}^{X} \big(\mathcal{N}(t) + \mathcal{N}(t)^{2}\big) \mathrm{d} t.
\end{equation}
This completes the proof.
\end{proof}

\begin{lemma}\label{Lem-Firstorder-CharacDecomp}
Under the assumptions of Lemma \ref{Lem-Zero-OrderEst}. Write $\mathcal{P} = \partial_{\eta} W,\ \zeta = (\zeta_{1}, \zeta_{2}, \cdots, \zeta_{5})^{\top}, \ \zeta_{i} = \ell_{i} \mathcal{P}$. Then the derivative equation is
\begin{equation}
\partial_{\xi} \mathcal{P} + \mathscr{A}^{1} \partial_{\eta} \mathcal{P} = \mathscr{H}_{P} \doteq \partial_{\eta} \mathscr{F}^{1} + \partial_{W} \mathscr{F}^{1} \mathcal{P} - \partial_{\eta} \mathscr{A}^{1} \mathcal{P} - \partial_{W} \mathscr{A}^{1}[\mathcal{P}] \mathcal{P}
\end{equation}
in distributions, and classically if $W \in C^{2}(\overline{\Omega_{X}}; \mathbb{R}^{5})$. Here $\partial_{W} \mathscr{A}^{1} [\mathcal{P}]$ denotes the derivative of the matrix-valued function $\mathscr{A}^{1}$ with respect to $W$ in the direction $\mathcal{P} :~ \partial_{W} \mathscr{A}^{1} [\mathcal{P}] \doteq \sum_{m = 1}^{5} \mathcal{P}_{m} \partial_{W_{m}} \mathscr{A}^{1}$. Consequently,
\begin{equation*}
\Big(\partial_{W} \mathscr{A}^{1} [\mathcal{P}] \mathcal{P}\Big)_{i} \doteq \sum_{j, m = 1}^{5} \frac{\partial \mathscr{A}_{ij}}{\partial W_{m}} \mathcal{P}_{m} \mathcal{P}_{j} \quad (i = 1, 2, \cdots, 5).
\end{equation*}
Its characteristic decomposition is
\begin{equation}\label{FirstEq-CharacDecomp}
\partial^{i} \zeta_{i} = \mathscr{H}_{i} \doteq \ell_{i} \mathscr{H}_{P} + (\partial^{i} \ell_{i}) \mathcal{P}.
\end{equation}
For every $C_{i}$ characteristic segment $\eta = \Gamma_{i}(\xi)$ lying in $\Omega_{X}$, we have
\begin{equation}\label{C1Charsolution-Est}
\zeta_{i}(\xi_{2}, \Gamma_{i}(\xi_{2})) - \zeta_{i}(\xi_{1}, \Gamma_{i}(\xi_{1})) = \int_{\xi_{1}}^{\xi_{2}} \mathscr{H}_{i}(t, \Gamma_{i}(t)) \mathrm{d} t.
\end{equation}
In particular,
\begin{equation}\label{UpperBound-Hi}
| \mathscr{H}_{i} | \leq \mathcal{C} \big(|W| + | \mathcal{P} | + | \mathcal{P} |^{2} + |W| \cdot | \mathcal{P} |\big),
\end{equation}
where the constant $\mathcal{C} > 0$ depends only on the fixed coefficient and the inner anuular solution.
\end{lemma}

\begin{proof}
The present proof is organized into the following three steps.

\textbf{Step 1}. When $W$ is a smooth function, differentiation of the system \eqref{Diff-GovernEq-W} with respect to $\eta$ leads to its $j$-th equation ($j = 1, 2, \cdots, 5$)
\begin{equation*}
\partial_{\xi} \mathcal{P}_{j} + \sum_{k = 1}^{5} a_{jk} \partial_{\eta} \mathcal{P}_{k} = \partial_{\eta} \mathscr{F}_{j}^{1} - \sum_{k = 1}^{5} (\partial_{\eta} a_{jk}) \mathcal{P}_{k},
\end{equation*}
where
\begin{equation*}
\mathscr{A}^{1} = (a_{jk})_{5 \times 5}, \quad \partial_{\eta} \mathscr{F}_{j}^{1} = \partial_{\eta} \mathscr{F}_{j}^{1} + \sum_{m = 1}^{5} \frac{\partial \mathscr{F}_{j}^{1}}{\partial w_{m}} \mathcal{P}_{m}, \quad \partial_{\eta} a_{jk} = \partial_{\eta} a_{jk} + \sum_{m = 1}^{5}\frac{\partial a_{jk}}{\partial w_{m}} \mathcal{P}_{m}.
\end{equation*}
Therefore, we obtain
\begin{equation}\label{FirstEq-P}
\partial_{\xi} \mathcal{P}_{j} + \sum_{k = 1}^{5} a_{jk} \partial_{\eta} \mathcal{P}_{k} = (\mathscr{H}_{P})_{j},
\end{equation}
where
\begin{equation*}
(\mathscr{H}_{P})_{j} \doteq \partial_{\eta} \mathscr{F}_{j}^{1} + \sum_{m = 1}^{5} \frac{\partial \mathscr{F}_{j}^{1}}{\partial w_{m}} \mathcal{P}_{m} - \sum_{k = 1}^{5} \partial_{\eta} a_{jk} \mathcal{P}_{k} - \sum_{k, m = 1}^{5} \frac{\partial a_{jk}}{\partial w_{m}} \mathcal{P}_{m} \mathcal{P}_{k}.
\end{equation*}

Combining $\zeta_{i} = \ell_{i} \mathcal{P} = \sum_{j = 1}^{5} \ell_{ij} \mathcal{P}_{j}$ and \eqref{FirstEq-P}, it follows that
\begin{equation}
\begin{aligned}
\partial^{i} \zeta_{i} &= \sum_{j = 1}^{5} (\partial^{i} \ell_{ij}) \mathcal{P}_{j} + \sum_{j = 1}^{5} \ell_{ij} (\mathscr{H}_{P})_{j} + \sum_{k = 1}^{5}\Bigg(\lambda_{i} \ell_{ik} - \sum_{j = 1}^{5} \ell_{ij} a_{jk}\Bigg) \partial_{\eta} \mathcal{P}_{k}\\
&= \ell_{i} \mathscr{H}_{P} + (\partial^{i} \ell_{i}) \mathcal{P} = \mathscr{H}_{i}.
\end{aligned}
\end{equation}
Specifically, noting $\zeta_{i} = \ell_{i} \mathcal{P}$ yields
\begin{equation}
\zeta_{-} = - \frac{\mathcal{P}_{1}}{2 \sigma} + \frac{\mathcal{P}_{2}}{2}, \quad
\zeta_{+} = \frac{\mathcal{P}_{1}}{2 \sigma} + \frac{\mathcal{P}_{2}}{2}, \quad (\zeta_{3}, \zeta_{4}, \zeta_{5}) = (\mathcal{P}_{3}, \mathcal{P}_{4}, \mathcal{P}_{5}).
\end{equation}
Then
\begin{equation}\label{Rela-Pzeta}
\mathcal{P}_{1} = \sigma(\zeta_{+} - \zeta_{-}), \quad \mathcal{P}_{2} = \zeta_{+} + \zeta_{-}, \quad C_{f}^{-1} |P| \leq |\zeta| \leq C_{f} |P|.
\end{equation}
Hence, the component form of \eqref{FirstEq-CharacDecomp} is given as follows
\begin{equation}
\begin{aligned}
\partial^{-} \zeta_{-} &= \frac{(\mathscr{H}_{P})_{2}}{2} - \frac{(\mathscr{H}_{P})_{1}}{2 \sigma} + \frac{\mathcal{P}_{1}}{2 \sigma^{2}} \partial^{-} \sigma,\\
\partial^{+} \zeta_{+} &= \frac{(\mathscr{H}_{P})_{2}}{2} + \frac{(\mathscr{H}_{P})_{1}}{2 \sigma} - \frac{\mathcal{P}_{1}}{2 \sigma^{2}} \partial^{+} \sigma,\\
\partial^{0} \zeta_{3} &= \partial_{\xi} \mathcal{P}_{3} = \sum_{m = 1}^{5} \frac{\partial \mathscr{F}_{3}^{1}}{\partial w_{m}} \mathcal{P}_{m},\\
\partial^{0} \zeta_{4} &= \partial_{\xi} \mathcal{P}_{4} = \sum_{m = 1}^{5} \frac{\partial \mathscr{F}_{4}^{1}}{\partial w_{m}} \mathcal{P}_{m},\\
\partial^{0} \zeta_{5} &= \partial_{\xi} \mathcal{P}_{5} = \sec^{2} w_{1} \mathcal{P}_{1},
\end{aligned}
\end{equation}
where the subscript in $(\mathscr{H}_{P})_{2}$ denotes the second element of the vector $\mathscr{H}_{P}$.

We next turn to the case $W \in C^{1}(\overline{\Omega_{X}}; \mathbb{R}^{5})$. In this case, $\mathcal{P}$ is continuous, whereas the coefficients $\mathscr{A}^{1},\ \mathscr{F}^{1},\ \ell_{i}, \ \lambda_{i}$ are all of class $C^{1}(\overline{\Omega_{X}})$. Differentiating \eqref{Diff-GovernEq-W} with respect to $\eta$ in distributions gives
\begin{equation}\label{Distri-Deriv0}
\partial_{\xi} \mathcal{P} + \partial_{\eta} (\mathscr{A}^{1} \mathcal{P}) = \partial_{\eta} \mathscr{F}^{1} + \partial_{W} \mathscr{F}^{1} \mathcal{P}.
\end{equation}
Equivalently, for any $\bar{\psi} \in C_{c}^{\infty}(\Omega_{X})$ and $j \in \big\{1,2,3,4,5\big\}$, there holds
\begin{equation}\label{Distri-Deriv1}
\iint_{\Omega_{X}} \Big\{\mathcal{P}_{j} \partial_{\xi} \bar{\psi} + (\mathscr{A}^{1} \mathcal{P})_{j} \partial_{\eta} \bar{\psi} + (\partial_{\eta} \mathscr{F}^{1} + \partial_{W} \mathscr{F}^{1}) \bar{\psi} \Big\} \mathrm{d} \xi \mathrm{d} \eta = 0.
\end{equation}
The distribution $\mathscr{A}^{1} \partial_{\eta} \mathcal{P}$ is interpreted as $\partial_{\eta} (\mathscr{A}^{1} \mathcal{P}) - \partial_{\eta} \mathscr{A}^{1} \mathcal{P}$. By the arbitrariness of $\bar{\psi}$, choose a test function $(\ell_{i})_{j} \bar{\psi}$, and then sum over $j$ to obtain
\begin{equation}\label{Distri-Deriv2}
\begin{aligned}
&\iint_{\Omega_{X}} \Big\{(\ell_{i} \mathcal{P}) \partial_{\xi} \bar{\psi} + (\ell_{i} \mathscr{A}^{1} \mathcal{P}) \partial_{\eta} \bar{\psi} + \big(\partial_{\xi} \ell_{i} \mathcal{P} + \partial_{\eta} \ell_{i} \mathscr{A}^{1} \mathcal{P} + \ell_{i} \partial_{\eta} \mathscr{F}^{1} + \ell_{i} \partial_{W} \mathscr{F}^{1} \mathcal{P}\big) \bar{\psi} \Big\} \mathrm{d} \xi \mathrm{d} \eta\\
=& \iint_{\Omega_{X}} \Big\{\zeta_{i} \partial_{\xi} \bar{\psi} + \lambda_{i} \zeta_{i} \partial_{\eta} \bar{\psi} + \big(\partial_{\xi} \ell_{i} \mathcal{P} + \partial_{\eta} \ell_{i} \mathscr{A}^{1} \mathcal{P} + \ell_{i} \partial_{\eta} \mathscr{F}^{1} + \ell_{i} \partial_{W} \mathscr{F}^{1} \mathcal{P}\big) \bar{\psi} \Big\} \mathrm{d} \xi \mathrm{d} \eta\\
=& 0,
\end{aligned}
\end{equation}
where the second equality above follows from $\zeta_{i} = \ell_{i} \mathcal{P}$ and $\ell_{i} \mathscr{A}^{1} \mathcal{P} = \lambda_{i} \zeta_{i}$. Further differentiation of both sides of $\ell_{i} \mathscr{A}^{1} = \lambda_{i} \ell_{i}$ with respect to $\eta$ immediately yields
\begin{equation*}
\partial_{\eta} \ell_{i} \mathscr{A}^{1} \mathcal{P} = \partial_{\eta} \lambda_{i} \ell_{i} \mathcal{P} + \lambda_{i} \partial_{\eta} \ell_{i} \mathcal{P} - \ell_{i} \partial_{\eta} \mathscr{A}^{1} \mathcal{P}.
\end{equation*}
Then, substituting the resulting equation into \eqref{Distri-Deriv2} derives
\begin{equation*}
\begin{aligned}
&\partial_{\xi} \ell_{i} \mathcal{P} + \partial_{\eta} \ell_{i} \mathscr{A}^{1} \mathcal{P} + \ell_{i} \partial_{\eta} \mathscr{F}^{1} + \ell_{i} \partial_{W} \mathscr{F}^{1} \mathcal{P}\\
=& \partial_{\xi} \ell_{i} \mathcal{P} + \lambda_{i} \partial_{\eta} \ell_{i} \mathcal{P} + \partial_{\eta} \lambda_{i} \ell_{i} \mathcal{P} + \ell_{i} \big(\partial_{\eta} \mathscr{F}^{1} + \partial_{W} \mathscr{F}^{1} \mathcal{P} - \partial_{\eta} \mathscr{A}^{1} \mathcal{P} - \partial_{W} \mathscr{A}^{1}[\mathcal{P}] \mathcal{P}\big)\\
=& \partial^{i} \ell_{i} \mathcal{P} + \partial_{\eta} \lambda_{i} \zeta_{i} + \ell_{i} \mathscr{H}_{P}.
\end{aligned}
\end{equation*}
Consequently, \eqref{Distri-Deriv2} reduces to
\begin{equation*}
\iint_{\Omega_{X}} \Big\{\zeta_{i} \partial_{\xi} \bar{\psi} + \lambda_{i} \zeta_{i} \partial_{\eta} \bar{\psi} + (\partial_{\eta} \lambda_{i} \zeta_{i} + \mathscr{H}_{i}) \bar{\psi} \Big\} \mathrm{d} \xi \mathrm{d} \eta = 0,
\end{equation*}
which implies
\begin{equation}\label{Distri-CharEq-zeta}
\partial_{\xi} \zeta_{i} + \partial_{\eta} (\lambda_{i} \zeta_{i}) = \mathscr{H}_{i} + (\partial_{\eta} \lambda_{i}) \zeta_{i} \quad \text{in} \quad \mathcal{D}^{\prime}(\Omega_{X}).
\end{equation}

\textbf{Step 2}. We now proceed to derive \eqref{C1Charsolution-Est}. Take any $(\xi_{0}, \eta_{0}) \in \Omega_{X}$, choose $a_{0} < a_{-} < \eta_{0} < a_{+} < 1$, and define $\mathfrak{I_{1}} \doteq (a_{-}, a_{+}),\ \mathfrak{d}_{1} \doteq \min \big\{a_{-} - a_{0}, 1 - a_{+}\big\} > 0$. For any $a \in \mathfrak{I}_{1}$, consider the initial value problem
\begin{equation}\label{CharTubeEq-Diff}
\partial_{\xi} \Phi_{i}(\xi, a) = \lambda_{i}(\xi, \Phi_{i}(\xi, a)), \quad \Phi(\xi_{0}, a) = a.
\end{equation}
Since $\lambda_{i} \in C^{1}$, the classical theory of ordinary differential equations guarantees a local $C^{1}$ solution. Moreover, from $|\lambda_{i}| \leq \overline{\Lambda}$, select
\begin{equation*}
0 < \mathfrak{h}_{1} < \min\big\{\xi_{0}, X - \xi_{0}, \mathfrak{d}_{1}/\overline{\Lambda}\big\}, \quad \mathcal{J}_{1} = (\xi_{0} - \mathfrak{h}_{1}, \xi_{0} + \mathfrak{h}_{1}).
\end{equation*}
Hence, we obtain $|\Phi_{i}(\xi, a) - a| \leq \overline{\Lambda} | \xi - \xi_{0} | \leq \mathfrak{d}_{1}$, which indicates that the the trajectory remains within a compact subinterval of $(a_{0}, 1)$. Let $\eta = \Gamma_{i}(\xi)$ be the $C_{i}$ characteristic passing through $(\xi_{0}, \eta_{0})$. Then we know that $\Gamma_{i}(\xi) = \Phi_{i}(\xi, \eta_{0})$ hold on their common interval of definition.

Set $J_{i}(\xi, a) = \partial_{a} \Phi_{i}(\xi, a)$. Differentiating the integral formulation of \eqref{CharTubeEq-Diff} with respect to $a$ yields
\begin{equation*}
J_{i}(\xi, a) = 1 + \int_{\xi_{0}}^{\xi} \partial_{\eta} \lambda_{i}(t, \Phi_{i}(t, a)) J_{i}(t, a) \mathrm{d} t.
\end{equation*}
Therefore, we get
\begin{equation*}
\partial_{\xi} J_{i}(\xi, a) = \partial_{\eta} \lambda_{i}(\xi, \Phi(\xi, a)) J_{i}(\xi, a), \quad J_{i} (\xi_{0}, a) = 1,
\end{equation*}
and
\begin{equation}\label{CharCoord-Jacobian}
J_{i}(\xi, a) = \exp\Bigg(\int_{\xi_{0}}^{\xi} \partial_{\eta} \lambda_{i} (t, \Phi_{i}(t, a)) \mathrm{d} t\Bigg) > 0.
\end{equation}
Define $\mathfrak{T}_{i} \doteq \big\{(\xi, \Phi_{i}(\xi, a)) : (\xi, a) \in \mathcal{J}_{1} \times \mathfrak{I}_{1}\}$ and $\Psi_{i} : \mathcal{J}_{1} \times \mathfrak{I}_{1} \to \mathfrak{T}_{i}, \ \Psi_{i}(\xi, a) = (\xi, \Phi_{i}(\xi, a))$. The determinant of the Jacobian matrix being positive, $\det D \Psi_{i} = J_{i} > 0$, and $\Phi_{i}(\xi, \cdot)$ being strictly increasing, one concludes that $\Psi_{i}$ is a $C^{1}$ diffeomorphism.

Write $\widehat{\zeta}_{i}(\xi, a) \doteq \zeta_{i}(\xi, \Phi_{i}(\xi, a)), \ \widehat{\mathscr{H}}_{i}(\xi, a) \doteq \mathscr{H}_{i}(\xi, \Phi_{i}(\xi, a))$. The weak formulation of \eqref{Distri-CharEq-zeta} on $\mathfrak{T}_{i}$ is
\begin{equation}
\iint_{\mathfrak{T}_{i}} \Big\{\zeta_{i} \big(\partial_{\xi} \bar{\psi} + \lambda_{i} \partial_{\eta} \bar{\psi} \big) + \big[\mathscr{H}_{i} + (\partial_{\eta} \lambda_{i}) \zeta_{i}\big] \bar{\psi} \Big\} \mathrm{d} \xi \mathrm{d} \eta = 0.
\end{equation}
Take a compactly supported $C^{1}$ test function satisfying $\phi(\xi, a) = \bar{\psi}(\xi, \Phi(\xi, a))$ and change variables $\eta = \Phi_{i}(\xi, a)$. Then we derive $\partial_{\xi} \phi = (\partial_{\xi} \bar{\psi} + \lambda_{i} \partial_{\eta} \bar{\psi}) (\xi, \Phi_{i}(\xi, a))$, thus
\begin{equation}\label{WeakFormul-J1I1}
\iint_{\mathcal{J}_{1} \times \mathfrak{I}_{1}} \Big\{\widehat{\zeta}_{i} J_{i} \partial_{\xi} \phi + \big(\widehat{\mathscr{H}}_{i} J_{i} + \widehat{\zeta}_{i} \partial_{\xi} J_{i}\big) \phi \Big\} \mathrm{d} a \mathrm{d} \xi = 0.
\end{equation}
Consider the following test function $\phi(\xi, a) = \phi_{1}(\xi) \phi_{2}(a),\ \phi_{1} \in C_{c}^{\infty}(\mathcal{J}_{1}),\ \phi_{2} \in C_{c}^{\infty}(\mathfrak{I}_{1})$. Substituting it into the above equation gives
\begin{equation*}
\int_{\mathfrak{I}_{1}} \phi_{2}(a) \Bigg\{\int_{\mathcal{J}_{1}} \Big[\widehat{\zeta}_{i}(\xi, a) J_{i}(\xi, a) \phi_{1}^{\prime}(\xi) + \big(\widehat{\mathscr{H}}_{i}(\xi, a) J_{i}(\xi, a) + \widehat{\zeta}_{i}(\xi, a) \partial_{\xi} J_{i}(\xi, a)\big) \phi_{1}(\xi) \Big] \mathrm{d} \xi \Bigg\} \mathrm{d} a = 0.
\end{equation*}
For each $\phi_{1}(a)$, the expression in brackets is continuous in $a$. It therefore vanishes for every $a \in \mathfrak{I}_{1}$, and hence
\begin{equation}
\partial_{\xi} (\widehat{\zeta}_{i} J_{i})(\cdot, a) = \big(\widehat{\mathscr{H}}_{i} J_{i} + \widehat{\zeta}_{i} \partial_{\xi} J_{i}\big)(\cdot, a) \quad \text{in} \quad \mathcal{D}^{\prime}(\mathcal{J}_{1}).
\end{equation}
Fix $a \in \mathfrak{I}_{1}$ and $\xi_{*} \in \mathcal{J}_{1}$. The continuous function $\widehat{\zeta}_{i} J_{i}(\xi, a) - \int_{\xi_{*}}^{\xi} \big(\widehat{\mathscr{H}}_{i} J_{i} + \widehat{\zeta}_{i} \partial_{\xi} J_{i}\big)(t, a) \mathrm{d} t$ has zero distributional derivative in $\xi$, so it is constant. Thus
\begin{equation*}
\widehat{\zeta}_{i}(\xi, a) J_{i}(\xi, a) = \widehat{\zeta}_{i}(\xi_{*}, a) J_{i}(\xi_{*}, a) + \int_{\xi_{*}}^{\xi} \big(\widehat{\mathscr{H}}_{i} J_{i} + \widehat{\zeta}_{i} \partial_{\xi} J_{i}\big)(t, a) \mathrm{d} t.
\end{equation*}
It follows that $\widehat{\zeta}_{i}(\cdot, a) J_{i}(\cdot, a) \in C^{1}(\mathcal{J}_{1})$. Applying $J_{i}(\xi, a) > 0$ leads to
\begin{equation*}
\partial_{\xi} \widehat{\zeta}_{i} = \partial_{\xi} \Big(\frac{\widehat{\zeta}_{i} J_{i}}{J_{i}}\Big) = \frac{\partial_{\xi} (\widehat{\zeta}_{i} J_{i}) J_{i} - (\widehat{\zeta}_{i} J_{i}) \partial_{\xi} J_{i}}{J_{i}^{2}} = \widehat{\mathscr{H}}_{i}.
\end{equation*}
Therefore, for $\xi_{1} < \xi_{2}$ in $\mathcal{J}_{1}$, we infer
\begin{equation*}
\widehat{\zeta}_{i}(\xi_{2}, a) - \widehat{\zeta}_{i}(\xi_{1}, a) = \int_{\xi_{1}}^{\xi_{2}} \widehat{\mathscr{H}}_{i}(t, a) \mathrm{d} t.
\end{equation*}
Taking $a = \eta_{0}$ and recalling $\Gamma_{i}(\xi) = \Phi_{i}(\xi, \eta_{0})$ shows (\ref{C1Charsolution-Est}) hold in $\mathcal{J}_{1} \times \mathfrak{I}_{1}$. Subsequently, by virtue of the arbitrariness of $(\xi_{0}, \eta_{0})$, the result holds throughout the region $\Omega_{X}$.

\textbf{Step 3}. As a final step, we estimate $\mathscr{H}_{i}$. As in Lemma \ref{Lem-Zero-OrderEst}, a suitable $\delta_{\text{adm}}$ can be chosen so that $\ell_{i}, \partial_{\xi} \ell_{i}, \partial_{\eta} \ell_{i}, \partial_{W} \ell_{i}, \lambda_{i}, \mathscr{A}^{1}, \partial_{\eta} \mathscr{A}^{1}, \partial_{W} \mathscr{A}^{1}$ and $\partial_{W} \mathscr{F}^{1}$ are uniformly bounded in the fixed neighborhood $\mathcal{K}_{\delta_{\text{adm}}}$. Furthermore, applying \eqref{UpperBound-F1} and \eqref{UpperBound-DerivF1} yields that the terms of $\mathscr{H}_{i}$ satisfy
\begin{align*}
&\big| \ell_{i} \partial_{\eta} \mathscr{F}^{1} \big| \leq \mathcal{C} |W|, \quad \big| \ell_{i} \partial_{W} \mathscr{F}^{1} \mathcal{P} \big| + \big| \ell_{i} \partial_{\eta} \mathscr{A}^{1} \mathcal{P} \big| \leq \mathcal{C} | \mathcal{P} |, \quad \big| \ell_{i} \partial_{W} \mathscr{A}^{1} [\mathcal{P}] \mathcal{P} \big| \leq \mathcal{C} | \mathcal{P} |^{2},\\
&\Big| \big(\partial_{\xi} \ell_{i} + \lambda_{i} \partial_{\eta} \ell_{i}\big) \mathcal{P} \Big| \leq \mathcal{C} | \mathcal{P} |, \quad \big| (\partial_{W} \ell_{i} \mathscr{F}^{1}) \mathcal{P} \big| \leq \mathcal{C} |W| | \mathcal{P} |, \quad \Big| \big(\partial_{W} \ell_{i} [ \lambda_{i} I_{5} - \mathscr{A}^{1}]\big) \mathcal{P} \Big| \leq \mathcal{C} | \mathcal{P} |^{2}.
\end{align*}
Finally, summation of the above inequalities leads to \eqref{UpperBound-Hi}. This completes the proof.
\end{proof}

\begin{lemma}\label{Lem-Bound-FirstDeriv-Est}
Under the assumption of Lemma \ref{Lem-Zero-OrderEst}, the boundary conditions $w_{1}(\xi, j) = h_{j}(\xi)$ implies
\begin{equation}
\sigma (\lambda_{+} \zeta_{+} - \lambda_{-} \zeta_{-}) = \mathscr{F}_{1}^{1} - h_{j}^{\prime}, \quad j \in \big\{a_{0}, 1\big\}.
\end{equation}
In particular, the incoming components satisfy
\begin{equation}
\begin{aligned}
\zeta_{+} &= \frac{\lambda_{-}}{\lambda_{+}} \zeta_{-} + \frac{\mathscr{F}_{1}^{1} - h_{a_{0}}^{\prime}}{\sigma \lambda_{+}}, \quad \eta = a_{0},\\
\zeta_{-} &= \frac{\lambda_{+}}{\lambda_{-}} \zeta_{+} + \frac{\mathscr{F}_{1}^{1} - h_{1}^{\prime}}{\sigma \lambda_{-}}, \quad \eta = 1.
\end{aligned}
\end{equation}
The coefficients in these relations are uniformly bounded on the fixed admissible set.
\end{lemma}

\begin{proof}
Since $W \in C^{1}(\overline{\Omega_{X}}; \mathbb{R}^{5})$, differentiating the boundary condition $w_{1}(\xi, j) = h_{j}(\xi)$ tangentially gives
\begin{equation*}
\mathbf{e}_{\theta}^{\top} \partial_{\xi} W(\xi, j) = \frac{\mathrm{d}}{\mathrm{d} \xi} w_{1}(\xi, j) = h_{j}^{\prime}(\xi), \quad j \in \big\{a_{0}, 1\big\}.
\end{equation*}
The first component of $\partial_{\xi} W = \mathscr{F}^{1} - \mathscr{A}^{1} \mathcal{P}$ consequently yields
\begin{equation*}
\mathbf{e}_{\theta}^{\top} \mathscr{A}^{1} \mathcal{P} = \mathscr{F}_{1}^{1} - h_{j}^{\prime}.
\end{equation*}
Recalling the duality of the left and right eigenvectors derives
\begin{equation*}
\mathcal{P} = R_{-} \zeta_{-} + R_{+} \zeta_{+} + R_{01} \zeta_{3} + R_{02} \zeta_{4} + R_{03} \zeta_{5} \quad \text{and} \quad \mathscr{A}^{1} \mathcal{P} = \lambda_{-} R_{-} \zeta_{-} + \lambda_{+} R_{+} \zeta_{+}.
\end{equation*}
Noting the expressions for $R_{\pm}$ and $\mathbf{e}_{\theta}$, direct calculation deduces
\begin{equation*}
\mathbf{e}_{\theta}^{\top} \mathscr{A}^{1} \mathcal{P} = \mathbf{e}_{\theta}^{\top} \big(- \lambda_{-} R_{-} \zeta_{-} + \lambda_{+} R_{+} \zeta_{+}\big) = - \sigma \lambda_{-} \zeta_{-} + \sigma \lambda_{+} \zeta_{+}.
\end{equation*}

At the lower side $\eta = a_{0}$, the incoming family has speed $\lambda_{+} > 0$. Solving the above equation for its component leads to
\begin{equation*}
\zeta_{+} = \frac{\lambda_{-}}{\lambda_{+}} \zeta_{-} + \frac{\mathscr{F}_{1}^{1} - h_{a_{0}}^{\prime}}{\sigma \lambda_{+}}.
\end{equation*}
At the upper boundary $\eta = 1$, the incoming family has spped $\lambda_{-} < 0$. In a similar manner,
\begin{equation*}
\zeta_{-} = \frac{\lambda_{+}}{\lambda_{-}} \zeta_{+} + \frac{\mathscr{F}_{1}^{1} - h_{1}^{\prime}}{\sigma \lambda_{-}}.
\end{equation*}
Finally, the fixed admissible set provides constants
\begin{equation*}
\sigma \geq \sigma_{*} > 0, \quad - \overline{\Lambda} \leq \lambda_{-} \leq - \underline{\Lambda} < 0 = \lambda_{0} < \underline{\Lambda} \leq \lambda_{+} \leq \overline{\Lambda},
\end{equation*}
and hence
\begin{equation*}
\Bigg|\frac{\lambda_{-}}{\lambda_{+}}\Bigg|, \Bigg|\frac{\lambda_{+}}{\lambda_{-}}\Bigg| \leq \frac{\overline{\Lambda}}{\underline{\Lambda}}, \quad \Bigg|\frac{\mathscr{F}_{1}^{1} - h_{j}^{\prime}}{\sigma \lambda_{\pm}}\Bigg| \leq \frac{\mathcal{C} |W| + |h_{j}^{\prime}}{\sigma_{*} \underline{\Lambda}}.
\end{equation*}
Therefore,
\begin{equation}\label{Boundary-Bound-zeta+-}
\begin{aligned}
\big| \zeta_{+} (\xi, a_{0}) \big| &\leq \mathcal{C} \Big( \big|\zeta_{-} (\xi, a_{0})\big| + \big|W(\xi, a_{0})\big| + \big|h_{a_{0}}^{\prime}(\xi)\big| \Big),\\
\big| \zeta_{-} (\xi, 1) \big| &\leq \mathcal{C} \Big( \big|\zeta_{-} (\xi, 1)\big| + \big|W(\xi, 1)\big| + \big|h_{1}^{\prime}(\xi)\big| \Big).
\end{aligned}
\end{equation}
More precisely, inside the nozzle $h_{a_{0}}(\xi) = 0,\ h_{1}(\xi) = f^{\prime \prime}(\xi)/\big(1 + (f^{\prime})^{2}(\xi)\big)$. Substituting these arrives at the boundedness of the first order derivative expression on the boundary. This completes the proof.
\end{proof}

\begin{lemma}\label{Lem-Closed-C1Est}
Under the assumptions of Lemma \ref{Lem-Zero-OrderEst}. Then there exist constants $\mathcal{C}_{0},\mathcal{C}_{1} > 0$, independent of $X$ and $\varepsilon$, such that
\begin{equation}\label{CloseEst-Nt}
\mathcal{N}(t) \leq \mathcal{C}_{0} \varepsilon + \mathcal{C}_{1} \int_{0}^{t} \Big(\mathcal{N}(s) + \mathcal{N}(s)^{2}\Big) \mathrm{d} s, \quad 0 \leq t \leq X.
\end{equation}
Moreover, for sufficiently small $\varepsilon$,
\begin{equation}\label{ClosedC1solution-W}
\norm{W}_{C^{1}(\overline{\Omega_{X}})} \leq \mathcal{C}_{L} \varepsilon,
\end{equation}
where the constants depend only on the fixed coefficient bounds, the inner annular solution, $a_{0}$ and $L$.
\end{lemma}

\begin{proof}
Define
\begin{equation*}
V_{0}(t) \doteq \sup_{0 \leq \xi \leq t} \norm{W(\xi, \cdot)}_{L^{\infty}}, \quad V_{1}(t) \doteq \sup_{0 \leq \xi \leq t} \norm{\mathcal{P}(\xi, \cdot)}_{L^{\infty}}, \quad \mathcal{I}(t) \doteq \int_{0}^{t} \Big(\mathcal{N}(s) + \mathcal{N}(s)^{2}\Big) \mathrm{d} s.
\end{equation*}
The zeroth-order estimate of Lemma \ref{Lem-Zero-OrderEst} and the bound for $h_{w}(\xi)$ imply
\begin{equation}\label{UpperBound-V0}
V_{0}(t) \leq A_{0} \varepsilon + A_{1} \mathcal{I}(t),
\end{equation}
with fixed constants $A_{0}, A_{1} > 0$.
Since $W(0, \eta) = 0$, differentiation of the inlet trace gives $\mathcal{P}(0, \xi) = 0$, hence $\zeta_{i}(0, \eta) = 0$. Recalling Lemma \ref{Lem-Firstorder-CharacDecomp} yields
\begin{equation}\label{UpperBound-mathcalHi}
\max_{i} \norm{\mathscr{H}_{i}(\xi, \cdot)}_{L^{\infty}} \leq \mathcal{C} \Big(\mathcal{N}(\xi) + \mathcal{N}(\xi)^{2}\Big).
\end{equation}
The incoming boundary relations of Lemma \ref{Lem-Bound-FirstDeriv-Est} are
\begin{equation}
\begin{cases}
\zeta_{+}(\xi, a_{0}) = c_{a_{0}}(\xi) \zeta_{-}(\xi, a_{0}) + d_{a_{0}}(\xi),\\
\zeta_{-}(\xi, 1) = c_{1}(\xi) \zeta_{+}(\xi, 1) + d_{1}(\xi),
\end{cases}
\end{equation}
where
\begin{equation*}
c_{a_{0}} = \frac{\lambda_{-}}{\lambda_{+}}, \quad c_{1} = \frac{\lambda_{+}}{\lambda_{-}}, \quad d_{a_{0}} = \frac{\mathscr{F}_{1}^{1}}{\sigma \lambda_{+}}, \quad d_{1} = - \frac{\mathscr{F}_{1}^{1} - h_{w}^{\prime}}{\sigma \lambda_{-}}.
\end{equation*}
Using $|\mathscr{F}_{1}^{1}| \leq \mathcal{C} |W|$ and the uniform coefficient bounds, we obtain
\begin{equation}
|c_{a_{0}}| + |c_{1}| \leq \mathcal{C}, \quad \sup_{0 \leq \xi \leq t} \Big(|d_{a_{0}}| + |d_{1}|\Big) \leq \mathcal{C} \big(V_{0}(t) + \varepsilon \big).
\end{equation}
Notice \eqref{Rela-Pzeta}, it gives positive constants $B_{0}, B_{1}, B_{2}$ such that
\begin{equation}\label{UpperBound-V1}
V_{1}(t) \leq B_{0} \varepsilon + B_{1} V_{0}(t) + B_{2} V_{1}(t).
\end{equation}
Combining \eqref{UpperBound-V0} and \eqref{UpperBound-V1}, we conclude that
\begin{equation*}
\begin{aligned}
\mathcal{N}(t) &\leq V_{0}(t) + V_{1}(t)\\
&\leq B_{0} \varepsilon + (1 + B_{1}) V_{0}(t) + B_{2} V_{1}(t)\\
&\leq \big[B_{0} + (1 + B_{1})A_{0}\big] \varepsilon + \big[B_{2} + (1 + B_{1}) A_{1}\big] \mathcal{I}(t),
\end{aligned}
\end{equation*}
which is \eqref{CloseEst-Nt} obtained by setting $
\mathcal{C}_{0} = B_{0} + (1 + B_{1})A_{0}$ and $\mathcal{C}_{1} = B_{2} + (1 + B_{1}) A_{1}$.

In order to obtain a $C^{1}$ estimate for $W$, set $ \mathfrak{m}(t) \doteq \mathcal{C}_{0} \varepsilon + \mathcal{C}_{1} \mathcal{I}(t)$. Then $\mathcal{N} \leq \mathfrak{m},\ \mathfrak{m}(0) = \mathcal{C}_{0} \varepsilon$, and
\begin{equation*}
\mathfrak{m}^{\prime}(t) = \mathcal{C}_{1} \big[\mathcal{N}(t) + \mathcal{N}(t)^{2}\big] \leq \mathcal{C}_{1} \big[\mathfrak{m}(t) + \mathfrak{m}(t)^{2}\big].
\end{equation*}
Consequently,
\begin{equation*}
\frac{\mathrm{d}}{\mathrm{d} t} \Big(\frac{\mathfrak{m}(t)}{1 + \mathfrak{m}(t)}\Big) \leq \frac{\mathfrak{m}^{\prime}(t)}{\big(1 + \mathfrak{m}(t)\big)^{2}} \leq \mathcal{C}_{1} \frac{\mathfrak{m}(t)}{1 + \mathfrak{m}(t)}.
\end{equation*}
Integrating derives
\begin{equation*}
\frac{\mathfrak{m}(t)}{1 + \mathfrak{m}(t)} \leq \frac{\mathcal{C}_{0} \varepsilon}{1 + \mathcal{C}_{0} \varepsilon} \exp \big(\mathcal{C}_{1} t\big).
\end{equation*}
Whenever the denominator below is positive,
\begin{equation}
\mathcal{N}(t) \leq \mathfrak{m}(t) \leq \frac{\mathcal{C}_{0} \varepsilon \exp \big(\mathcal{C}_{1} t\big)}{1 - \mathcal{C}_{0} \varepsilon \big[\exp \big(\mathcal{C}_{1} t\big) - 1\big]}.
\end{equation}
Choose $\varepsilon$ so that
\begin{equation*}
\mathcal{C}_{0} \varepsilon \big[\exp \big(\mathcal{C}_{1} t\big) - 1\big] \leq \frac{1}{2}.
\end{equation*}
Then
\begin{equation}\label{UpperBound-Nt1}
\mathcal{N}(t) \leq 2 \mathcal{C}_{0} \varepsilon \exp \big(\mathcal{C}_{1} L\big), \quad 0 \leq t \leq X.
\end{equation}
Finally, the equation \eqref{Diff-GovernEq-W} and the estimate $|\mathscr{F}^{1}| \leq \mathcal{C} |W|$ indicate
\begin{equation*}
\norm{\partial_{\xi} W}_{L^{\infty}} \leq \norm{\mathscr{F}^{1}}_{L^{\infty}} + \norm{\mathscr{A}^{1}}_{L^{\infty}} \cdot \norm{\mathcal{P}}_{L^{\infty}} \leq \mathcal{C} \Big(V_{0}(X) + V_{1}(X)\Big) \leq \mathcal{C} \mathcal{N}(X).
\end{equation*}
Inserting \eqref{UpperBound-Nt1} into the resulting inequality shows \eqref{ClosedC1solution-W}. This completes the proof.
\end{proof}

\subsection{Global existence on the outer annulus}
In this subsection, the uniform a priori estimates established in Subsection 3.3 are used to extend the local solution to the entire nozzle, so that the global existence of the outer annular solution.

\begin{proposition}\label{Prop-GlobalExis-Outer}
Under the hypotheses of Proposition \ref{Prop-LocalExist-innozzle} and Lemma \ref{Lem-Zero-OrderEst}, there exists $\varepsilon_{0} > 0$ such that, for $0 < \varepsilon \leq \varepsilon_{0}$, the outer annular problem
\begin{equation}
\begin{cases}
\partial_{\xi} Y + \mathscr{A}(\eta, Y) \partial_{\eta} Y = \mathscr{F}(\eta, Y), & (\xi, \eta) \in (0, L) \times (a_{0}, 1),\\
Y(0, \eta) = Y_{\text{in}}(0, \eta), & \eta \in (a_{0}, 1),\\
\theta(\xi, a_{0}) = 0, \quad \theta(\xi, 1) = h_{w}(\xi), & \xi \in (0, L)
\end{cases}
\end{equation}
admits a unique admissible solution $Y \in C^{1}(\overline{\Omega_{X}}; \mathbb{R}^{5})$. Moreover,
\begin{equation}\label{Global-Est}
\norm{Y - Y_{\text{in}}}_{C^{1}(\overline{\Omega_{L}})} \leq \mathcal{C}_{L} \varepsilon,
\end{equation}
where $\mathcal{C}_{L}$ is independent of $\varepsilon$.
\end{proposition}

\begin{proof}
Let $\delta_{\text{adm}} > 0$ be the radius of the admissible perturbation neighborhood used in Lemma \ref{Lem-Closed-C1Est}. Local existence and uniqueness ensures that successive local solutions coincide on their overlaps, thereby determining a single continuation of the initial solution. Set
\begin{equation*}
X_{\text{max}} \doteq \sup \Big\{X \leq L : \text{the local solution has an admissible} \ C^{1} \text{continuation to} \ [0,X] \times [a_{0}, 1] \Big\}.
\end{equation*}
Then $X_{\text{max}} > 0$, and the resulting solution is defined for $0 \leq \xi \leq X_{\text{max}}$. Lemma \ref{Lem-Closed-C1Est} shows that
\begin{equation}\label{Unifrom-Est-X}
\norm{Y - Y_{\text{in}}}_{C^{1}(\overline{\Omega_{X}})} \leq \mathcal{C}_{L} \varepsilon \leq \frac{\delta_{\text{adm}}}{2}
\end{equation}
hold for every $X < X_{\text{max}}$.

Noting \eqref{Unifrom-Est-X} and the boundedness of the inner annular solution in $C^{1}$ on $[0, L]$, it follows that there is $K_{*} < \infty$, independent of $\xi < X_{\text{max}}$, such that
\begin{equation}
\norm{Y(\xi, \cdot)}_{C^{1}\big([a_{0}, 1]\big)} + \norm{h_{w}}_{C^{1}\big([0, L]\big)} \leq K_{*}.
\end{equation}
Besides, we know that the section states $Y(\xi, \eta)\ (a_{0} \leq \eta \leq 1)$ satisfy
\begin{equation*}
\operatorname{dist} \big(Y(\xi, \eta), \partial \mathcal{O}_{\delta_{\text{adm}}}\big) \geq \frac{\delta_{\text{adm}}}{2},
\end{equation*}
which yields uniform positive lower bounds for $r, \rho, T, u, u^{2} - c^{2}, \lambda_{\pm}$ and the absolute incoming boundary factors. The construction in Proposition \ref{Prop-LocalExist-innozzle} therefore fixes constants $K, C, C_{K}$ that are independent of the restart section $\xi = \xi$. In particular one may choose a positive $\tau_{*}$ satisfying
\begin{equation}\label{Extend-Const}
\begin{aligned}
\tau_{*} \leq \frac{1 - a_{0}}{2 \overline{\Lambda}}, \quad K \tau_{*} \leq \frac{\delta_{\text{adm}}}{4}, \quad C \tau_{*} (1 + K) \leq \min \Big\{\frac{1}{2}, \log2\Big\}, \\
C \tau_{*} (1 + K) \exp \Big\{C \tau_{*} (1 + K)\Big\} \leq \frac{1}{2}, \quad 2 C_{K} \tau_{*} \leq \frac{1}{2}.
\end{aligned}
\end{equation}

We verify the restart compatibility conditions. At $j = a_{0}, 1$ write the boundary operator as $B_{j} = \mathbf{e}_{\theta}^{\top}$, with $h_{a_{0}} = 0$ and $h_{1} = h_{w}$. For any known section $\xi_{0} < X_{\text{max}}$, the existing solution satisfies
\begin{equation}
B_{j} Y(\xi_{0}, j) = h_{j}(\xi_{0}).
\end{equation}
Tangential differentiation of the boundary trace, followed by evaluation of the equation at $(\xi_{0}, j)$ gives
\begin{equation}
B_{j} \Big\{\mathscr{F}(j, Y(\xi_{0}, j)) - \mathscr{A}(j, Y(\xi_{0}, j)) \partial_{\eta} Y(\xi_{0}, j)\Big\} = B_{j} \partial_{\xi} Y(\xi_{0}, j) = h_{j}^{\prime}(\xi_{0}).
\end{equation}
Thus, both the zeroth- and first-order corner compatibility conditions required by Proposition \ref{Prop-LocalExist-innozzle} are satisfied by the section data.

Suppose $X_{\text{max}} < L$ and take
\begin{equation*}
\max \Big\{0, X_{\text{max}} - \tau_{*}/2\Big\} < \xi_{0} < X_{\text{max}}, \quad \xi_{1} = \min \Big\{\xi_{0} + \tau_{*}, L\Big\} > X_{\text{max}}.
\end{equation*}
Using Proposition \ref{Prop-LocalExist-innozzle} at $\xi = \xi_{0}$ produces a $C^{1}$ solution $Y^{\text{new}}$ on $[\xi_{0}, \xi_{1}] \times [a_{0}, 1]$. By local uniqueness,
\begin{equation*}
Y^{\text{new}} = Y \quad \text{on} \quad [\xi_{0}, X_{\text{max}}) \times [a_{0}, 1].
\end{equation*}
Hence the two solutions define a single $C^{1}$ continuation through $X_{\text{max}}$. This continuation remains admissible. Indeed, if its state perturbation first reached $\delta_{\text{adm}}$ at some section $\xi = \xi_{\text{ext}} < \xi_{1}$, Lemma \ref{Lem-Firstorder-CharacDecomp} applies on each preceding strip and thus yields
\begin{equation*}
\sup_{a_{0} \leq \eta \leq 1} \big|Y(\xi, \eta) - Y_{\text{in}}(\xi, \eta)\big| \leq \frac{\delta_{\text{adm}}}{2}, \quad \xi < \xi_{\text{ext}}.
\end{equation*}
Continuity gives the same bound at $\xi = \xi_{\text{ext}}$, which contradicts the definition of the first exit. The joined solution therefore extends admissibly to $\xi_{1} > X_{\text{max}}$, contrary to the maximality of $X_{\text{max}}$. It follows that $X_{\text{max}} = L$.

To include the terminal section, restart from any $\xi < L$ sufficiently close to $L$. The same uniform local theorem supplies a solution on the closed strip $[\xi, L] \times [a_{0}, 1]$ which agrees with the existing branch by uniqueness. Consequently, $Y \in C^{1}\big([0, L] \times [a_{0}, 1]\big)$. Applying Lemma \ref{Lem-Firstorder-CharacDecomp} on this closed strip proves \eqref{Global-Est}. Uniqueness on the full strip follows by successive applications of local uniqueness. This completes the proof.
\end{proof}

\section{Global existence of solution in the nozzle}
In this section, we show that the boundary value problem \eqref{axisymmetric-two-Euler}, \eqref{nozzle-problem} admits a global solution in the whole nozzle by gluing the exactly cylindrical reacting flow $U_{\text{in}}$ of Section 2 to the unique outer annular solution $U_{\text{out}}$ of Section 3. To this end, we first state the following result.

\begin{lemma}\label{Lem-GlueSolution}
Let $Y_{\text{in}}(\xi, \eta)$ and $Y_{\text{out}}(\xi, \eta)$ be the inner annular solution and the outer annular solution constructed in Sections 2 and 3, respectively. Then
\begin{equation}
Y_{\text{in}}(\xi, \eta) = Y_{\text{out}}(\xi, \eta) \quad \text{on} \quad \Bigl\{(\xi, \eta) : 0 \leq \xi \leq L,\ a_{0} \leq \eta \leq 1 - \overline{\Lambda} \xi \Bigr\}.
\end{equation}
\end{lemma}

\begin{proof}
In the proof, we follow the notation introduced above and write $W(\xi, \eta) = Y_{\text{out}}(\xi, \eta) - Y_{\text{in}}(\xi, \eta)$. Then we have
\begin{equation*}
\partial_{\xi} W + \mathscr{A}^{1}(\xi, \eta, W) \partial_{\eta} W = \mathscr{F}^{1}(\xi, \eta, W).
\end{equation*}
Define the $5 \times 5$ matrix
\begin{equation}
\mathcal{B}_{0}(\xi, \eta) \doteq \int_{0}^{1} \partial_{W} \mathscr{F}^{1}(\xi, \eta, tW(\xi, \eta)) \mathrm{d} t,
\end{equation}
whose components are
\begin{equation*}
(\mathcal{B}_{0})_{ij} = \int_{0}^{1} \frac{\partial \mathscr{F}_{i}^{1}}{\partial w_{j}}(\xi, \eta, tW(\xi, \eta)) \mathrm{d} t,
\end{equation*}
where $\partial_{W} \mathscr{F}^{1}$ is the Jacobian matrix of $\mathscr{F}^{1}$ with respect to $W$. Since $\mathscr{F}^{1}(\xi, \eta, 0) = 0$, the fundamental theorem of calculus gives
\begin{equation*}
\mathscr{F}^{1}(\xi, \eta, W) = \int_{0}^{1} \frac{\mathrm{d}}{\mathrm{d} t} \mathscr{F}^{1}(\xi, \eta, tW) \mathrm{d} t = \int_{0}^{1} \partial_{W} \mathscr{F}^{1}(\xi, \eta, tW) W \mathrm{d} t = \mathcal{B}_{0} W.
\end{equation*}
Therefore, we obtain
\begin{equation}\label{DiffEq-W2}
\partial_{\xi} W + \mathscr{A}^{1} \partial_{\eta} W = \mathcal{B}_{0} W.
\end{equation}

Next, we set
\begin{equation}\label{mathcalS-definition}
\mathcal{S} \doteq \operatorname{diag} \big(\mathfrak{A},\ I_{3}\big).
\end{equation}
Then at the actual state $Y = Y_{\text{in}} + W$, we get
\begin{equation*}
\mathcal{S} \mathscr{A}^{1} = \begin{pmatrix}
\mathfrak{J} & 0\\
0 & 0_{3 \times 3}
\end{pmatrix}.
\end{equation*}
Recalling the positive definiteness of $\mathfrak{A}$, there exist $m_{\text{nz}},\ M_{\text{nz}} > 0$, such that $M_{\text{nz}} I_{5} \succeq \mathcal{S} \succeq m_{\text{nz}} I_{5}$. Here, the notation $A \succeq B$ indicates that the matrix $ A - B$ is positive semidefinite. Define the scalar energy
\begin{equation}\label{Core-Energy}
\begin{aligned}
\mathcal{E}_{\text{core}}(\xi) &\doteq \frac{1}{2} \int_{a_{0}}^{1 - \overline{\Lambda} \xi} W^{\top} \mathcal{S} W \mathrm{d} \eta\\
&= \frac{1}{2} \int_{a_{0}}^{1 - \overline{\Lambda} \xi} \Big(\mathfrak{a}_{1} w_{1}^{2} + 2 \mathfrak{a}_{2} w_{1} w_{2} + \mathfrak{a}_{3} w_{2}^{2} + w_{3}^{2} + w_{4}^{2} + w_{5}^{2}\Big) \mathrm{d} \eta.
\end{aligned}
\end{equation}
This quadratic functional measures the perturbation of the inner and outer annular solutions on $a_{0} \leq \eta \leq 1 - \overline{\Lambda} \xi$. Applying the positive difiniteness of $\mathcal{S}$ yields
\begin{equation}\label{Energy-Ineq}
\frac{m_{\text{nz}}}{2} \int_{a_{0}}^{1 - \overline{\Lambda} \xi} |W|^{2} \mathrm{d} \eta \leq \mathcal{E}_{\text{core}}(\xi) \leq \frac{M_{\text{nz}}}{2} \int_{a_{0}}^{1 - \overline{\Lambda} \xi} |W|^{2} \mathrm{d} \eta.
\end{equation}

We now proceed to compute $\mathrm{d} \mathcal{E}_{\text{core}}(\xi)/\mathrm{d} \xi$. By direct calculation and the symmetry of $\mathcal{S}$, it follows that
\begin{equation*}
\partial_{\xi}\big(W^{\top} \mathcal{S} W\big) = 2 W^{\top} \mathcal{S} \cdot \partial_{\xi} W + W^{\top} \cdot \partial_{\xi} \mathcal{S} \cdot W.
\end{equation*}
Hence, in view of $W, \mathcal{S} \in C^{1}$, an application of the Leibniz formula derives
\begin{equation*}
\frac{\mathrm{d} \mathcal{E}_{\text{core}}(\xi)}{\mathrm{d} \xi} = -\frac{\overline{\Lambda}}{2} W^{\top} \mathcal{S} W(\xi, 1 - \overline{\Lambda} \xi) + \int_{a_{0}}^{1 - \overline{\Lambda} \xi} W^{\top} \mathcal{S} \partial_{\xi} W \mathrm{d} \eta + \frac{1}{2} \int_{a_{0}}^{1 - \overline{\Lambda} \xi} W^{\top} \partial_{\xi} \mathcal{S} W \mathrm{d} \eta.
\end{equation*}
Thanks to $\mathcal{S} \mathscr{A}^{1}$ is real symmetric and $\partial_{\eta} (\mathcal{S} \mathscr{A}^{1}) = 0$, one has $\partial_{\eta} (W^{\top} \mathcal{S} \mathscr{A}^{1} W) = 2 W^{\top} \mathcal{S} \mathscr{A}^{1} \partial_{\eta} W$. Moreover, by (\ref{DiffEq-W2}), we arrive at
\begin{align*}
\int_{a_{0}}^{1 - \overline{\Lambda} \xi} W^{\top} \mathcal{S} \partial_{\xi} W \mathrm{d} \eta &= \int_{a_{0}}^{1 - \overline{\Lambda} \xi} W^{\top} \mathcal{S} \mathcal{B}_{0} W \mathrm{d} \eta - \int_{a_{0}}^{1 - \overline{\Lambda} \xi} W^{\top} \mathcal{S} \mathscr{A}^{1} \partial_{\eta} W \mathrm{d} \eta\\
&= \int_{a_{0}}^{1 - \overline{\Lambda} \xi} W^{\top} \mathcal{S} \mathcal{B}_{0} W \mathrm{d} \eta - \frac{1}{2} W^{\top} \mathcal{S} \mathscr{A}^{1} W(\xi, 1 - \overline{\Lambda} \xi) + \frac{1}{2}  W^{\top} \mathcal{S} \mathscr{A}^{1} W(\xi, a_{0}).
\end{align*}
Thus,
\begin{equation}\label{Diff-CoreEnergy}
\begin{aligned}
\frac{\mathrm{d} \mathcal{E}_{\text{core}}(\xi)}{\mathrm{d} \xi} &= \frac{1}{2} W^{\top} \mathcal{S} \mathscr{A}^{1} W(\xi, a_{0}) - \frac{1}{2} W^{\top} \big(\overline{\Lambda} \mathcal{S} + \mathcal{S} \mathscr{A}^{1}\big) W(\xi, 1 - \overline{\Lambda} \xi)\\
& \quad + \int_{a_{0}}^{1 - \overline{\Lambda} \xi} W^{\top} \mathcal{S} \mathcal{B}_{0} W \mathrm{d} \eta + \frac{1}{2} \int_{a_{0}}^{1 - \overline{\Lambda} \xi} W^{\top} \partial_{\xi} \mathcal{S} W \mathrm{d} \eta.
\end{aligned}
\end{equation}

In the following, we compute the four terms on the right hand side of the above equation \eqref{Diff-CoreEnergy} successively. According to the boundary conditions, $w_{1}(\xi, a_{0}) = \theta_{\text{out}}(\xi, a_{0}) - \theta_{\text{in}}(\xi, a_{0}) = 0$, so that
\begin{equation}\label{Right-1}
\frac{1}{2} W^{\top} \mathcal{S} \mathscr{A}^{1} W(\xi, a_{0}) = w_{1} w_{2}(\xi, a_{0}) = 0.
\end{equation}
As $\mathcal{S}$ is a real symmetric matrix, there exists an orthogonal matrix $T_{1}$ such that $\mathcal{S} = T_{1} \Lambda_{1} T_{1}^{\top}$, where $\Lambda_{1} = \operatorname{diag}\big(\mu_{1}, \mu_{2}, \cdots, \mu_{5}\big)$ and $\mu_{i} > 0 \ (i = 1,2,\cdots,5)$. Let $\Lambda_{1}^{1/2} \doteq \operatorname{diag}\big(\mu_{1}^{1/2}, \mu_{2}^{1/2}, \cdots, \mu_{5}^{1/2}\big)$ and $\mathcal{S}^{1/2} \doteq T_{1} \Lambda_{1}^{1/2} T_{1}^{\top}$. It follows that $\mathcal{S}^{1/2} \mathcal{S}^{1/2} = \mathcal{S}$ and $\mathcal{S}^{1/2}$ is invertible, with inverse denoted by $\mathcal{S}^{-1/2} = \big(\mathcal{S}^{1/2}\big)^{-1}$. Define
\begin{equation*}
\mathcal{Q}_{S} \doteq \mathcal{S}^{1/2} \mathscr{A}^{1} \mathcal{S}^{- 1/2} = \mathcal{S}^{- 1/2} \big(\mathcal{S} \mathscr{A}^{1}\big) \mathcal{S}^{- 1/2}.
\end{equation*}
Then $\mathcal{Q}_{S}$ is real symmetric and similar to $\mathscr{A}^{1}$, and therefore its eigenvalues are $\lambda_{1}, \lambda_{2}, \lambda_{3}, \lambda_{4}, \lambda_{5}$, where $\lambda_{1} = \lambda_{-},\ \lambda_{2} = \lambda_{3} = \lambda_{4} = \lambda_{0},\ \lambda_{5} = \lambda_{+}$. Diagonalizing $\mathcal{Q}_{S}$ again, we find that there exists an orthogonal matrix $T_{2}$ for which $\mathcal{Q}_{S} = T_{2} \Lambda_{2} T_{2}^{\top}$. Writing $V = (v_{1}, v_{2}, \cdots, v_{5})^{\top} \doteq T_{2} \mathcal{S}^{1/2} W$, we obtain by direct calculation
\begin{equation}\label{Right-2}
W^{\top} \big(- \overline{\Lambda} \mathcal{S} - \mathcal{S} \mathscr{A}^{1}\big) W = W^{\top} \mathcal{S}^{1/2} \big(- \overline{\Lambda} I_{5} - \mathcal{Q}_{S}\big) \mathcal{S}^{1/2} W = V^{\top} \big(- \overline{\Lambda} I_{5} - \Lambda_{2}\big) V = \sum_{i = 1}^{5} \big(- \overline{\Lambda} - \lambda_{i}\big) v_{i}^{2} \leq 0.
\end{equation}
In addition, $W \in C^{1}$ implies that there is a constant $M_{1} > 0$ such that $\norm{\mathcal{B}_{0}}_{L^{\infty}} \leq M_{1}$ and $\norm{\partial_{\xi} \mathcal{S}}_{L^{\infty}} \leq M_{1}$. Consequently, we deduce
\begin{equation}\label{Right-34}
\begin{aligned}
&\Bigg|\int_{a_{0}}^{1 - \overline{\Lambda} \xi} W^{\top} \mathcal{S} \mathcal{B}_{0} W \mathrm{d} \eta\Bigg| \leq M_{\text{nz}} M_{1} \int_{a_{0}}^{1 - \overline{\Lambda} \xi} |W|^{2} \mathrm{d} \eta,\\
&\frac{1}{2} \Bigg|\int_{a_{0}}^{1 - \overline{\Lambda} \xi} W^{\top} \partial_{\xi} \mathcal{S} W \mathrm{d} \eta \Bigg| \leq \frac{M_{1}}{2} \int_{a_{0}}^{1 - \overline{\Lambda} \xi} |W|^{2} \mathrm{d} \eta.
\end{aligned}
\end{equation}

Combining \eqref{Right-1} and \eqref{Right-2} with \eqref{Right-34} gives
\begin{equation*}
\frac{\mathrm{d} \mathcal{E}_{\text{core}}(\xi)}{\mathrm{d} \xi} \leq M_{E} \mathcal{E}_{\text{core}}(\xi), \quad M_{E} \doteq \frac{2M_{\text{nz}} M_{1} + M_{1}}{m_{\text{nz}}}.
\end{equation*}
Moreover, from $W(0, \eta) = 0$ it follows that $\mathcal{E}_{\text{core}}(0) = 0$. Hence,
\begin{equation*}
\frac{\mathrm{d}}{\mathrm{d} \xi}\Big(\exp\big\{-M_{E} \xi \big\} \mathcal{E}_{\text{core}}(\xi)\Big) \leq 0,
\end{equation*}
which leads to $\mathcal{E}_{\text{core}}(\xi) = 0$. By \eqref{Energy-Ineq}, $W(\xi, \cdot)$ vanishes almost everywhere on $a_{0} \leq \eta \leq 1 - \overline{\Lambda} \xi$, and recalling the continuity of $W$ yields $W$ is identically zero on $\Bigl\{(\xi, \eta) : 0 \leq \xi \leq L,\ a_{0} \leq \eta \leq 1 - \overline{\Lambda} \xi \Bigr\}$. This completes the proof.
\end{proof}

In what follows, the above lemma \ref{Lem-GlueSolution} is used to prove the global existence and uniqueness of the solution inside the nozzle, which is precisely the main Theorem \ref{Thm-nozzle} of this paper.

\begin{proof}[Proof of Theorem \ref{Thm-nozzle}]
For $\varepsilon = 0$, the nozzle is the straight cylinder of radius $R_{0}$, and $U_{\text{in}}$ is a solution. Furthermore, it follows from \eqref{nozzle-estimate} that $U = U_{\text{in}}$. Hence it suffices to consider $0 < \varepsilon \leq \varepsilon_{0}$, where $\varepsilon_{0}$ is no larger than the constant given in \eqref{Unifrom-Est-X}. Fix $a_{0}$ and $\eta_{g}$ with $0 < a_{0} < \eta_{g} < 1 - \overline{\Lambda}L$, and set $Q_{L} \doteq [0, L] \times [0,1]$. We prove the theorem in three steps.

\textbf{Step 1}. First, we construct the interior solution in mass coordinates. Denote $Y^{\mathrm{a}}(\xi, \eta)$ the outer annular solution established in Proposition \ref{Prop-GlobalExis-Outer}. In view of Lemma \ref{Lem-GlueSolution}, it follows that $Y^{\mathrm{a}}(\xi, \eta) = Y_{\text{in}}(\xi, \eta),\ 0 \leq \xi \leq L,\ a_{0} \leq \eta \leq 1 - \overline{\Lambda} \xi$. We then define
\begin{equation*}
Y(\xi, \eta) = \begin{cases}
Y_{\text{in}}(\xi, \eta), & 0 \leq \xi \leq L,\ 0 \leq \eta \leq \eta_{g},\\
Y^{\mathrm{a}}(\xi, \eta), & 0 \leq \xi \leq L,\ \eta_{g} < \eta \leq 1.
\end{cases}
\end{equation*}
The strict inequalities among $a_{0},\ \eta_{g}$ and $1 - \overline{\Lambda} L$ imply the existence of $d_{\text{nz}} > 0$ such that $Y^{\mathrm{a}}(\xi, \eta) = Y_{\text{in}}(\xi, \eta) \ (0 \leq \xi \leq L,\ \eta_{g} - d_{\text{nz}} \leq \eta \leq \eta_{g} + d_{\text{nz}})$. Noting further that $Y^{\mathrm{a}}$ and $Y_{\text{in}}$ are $C^{1}$ in their respective regions, one concludes that $Y(\xi, \eta)$ is $C^{1}$ as well. Moreover, $Y = Y_{\text{in}}$ for $0 \leq \eta \leq 1 - \overline{\Lambda} \xi$, which is the last statement of the theorem.

\textbf{Step 2}. Subsequently, we proceed to verify that $Y(\xi, \eta)$ satisfies the mass constraint. From the nozzle boundary values, $r(0, \eta) = R_{0} \eta$, $\rho_{\text{in}} u_{\text{in}} = \mathfrak{j}$, and $2M = \mathfrak{j} R_{0}^{2}$ hold, therefore $r(0, \eta) \partial_{\eta} r(0, \eta) = 2M \eta/\big(\rho(0, \eta) u(0, \eta)\big)$. Applying Lemma \ref{Lem-RadiusCon} then gives
\begin{equation*}
r(\xi, \eta) \partial_{\eta} r(\xi, \eta) = \frac{2M \eta}{\rho(\xi, \eta) u(\xi, \eta)}
\end{equation*}
for all $\eta > 0$. Thus the assembled solution $Y(\xi, \eta)$ satisfies the radius constraint for all $\eta > 0$.

Direct integration of the above radius constraint equation, together with the fact that $\rho u$ has a uniform positive lower bound, yields
\begin{equation*}
\mathcal{C}_{\text{nz}} \eta \leq r(\xi, \eta) \leq \mathcal{C}^{\text{nz}} \eta, \quad \mathcal{C}_{\text{nz}} \leq \partial_{\eta} r(\xi, \eta) \leq \mathcal{C}^{\text{nz}} \quad (\eta > 0),
\end{equation*}
where both $\mathcal{C}_{\text{nz}}$ and $\mathcal{C}^{\text{nz}}$ are positive. Additionally, near the axis, $r = R_{0} \eta$ shows that $\partial_{\eta} r$ admits a continuous and positive extension to $\eta = 0$.
	
\textbf{Step 3}. Finally, the solution is transformed back to physical coordinates and its uniqueness is established. Combining the radius equation \eqref{radius-eq} with the upper wall constraints derives
\begin{equation*}
\partial_{\xi} r(\xi, 1) = f^{\prime}(\xi), \quad r(0, 1) = f(0),
\end{equation*}
and hence $r(\xi, 1) = f(\xi)$. It then follows from $r(\xi, 0) = 0$ and $\partial_{\eta} r \geq c_{\text{nz}} > 0$ that the map
\begin{equation*}
\Phi_{\text{nz}} : Q_{L} \longrightarrow \overline{\Omega_f}, \quad \Phi_{\text{nz}} (\xi, \eta) = (\xi, r(\xi, \eta)),
\end{equation*}
is a $C^{1}$ bijection with a $C^{1}$ inverse, where $\Omega_f = \{(x, r) : 0 < x <L,\ 0 < r < f(x)\}$.
	
By composing $\Phi_{\text{nz}}^{-1}$ with $Y$ and using \eqref{rhoquv-inverse}, we construct $U$. Remark \ref{Recon-GovernEqs} provides the original equations and boundary conditions away from the axis, and the exact inner solution ensures regularity near the axis. Combining Proposition \ref{Prop-GlobalExis-Outer} and Lemma \ref{Lem-GlueSolution}, we arrive at the desired estimate
\begin{equation*}
\norm{U - U_{\text{in}}}_{C^{1}(\overline{\Omega_f})} \leq C \varepsilon,
\end{equation*}
where $C$ depends only on $\mathcal{C}_{L},~ \mathcal{C}_{\text{nz}}$ and $\mathcal{C}^{\text{nz}}$, and hence only on the data in \textup{(H1)--(H5)}. For sufficiently small $\varepsilon$, the preceding estimate also preserves positive density and temperature and gives $u^{2} - c^{2} \ge \kappa_{\text{in}}/2 > 0$. The bound $0 \leq Z \leq 1$ follows from the scalar reaction equation \eqref{reaction-eq}.
	
To prove uniqueness, two solutions $U_{1}$ and $U_{2}$ satisfying \eqref{nozzle-estimate} are considered, and their mass coordinate representations are denoted by $Y_{1}$ and $Y_{2}$. Recalling Lemma \ref{Lem-GlueSolution} and $a_{0} < 1 - \overline{\Lambda}L$, we find that both representations agree with $Y_{\text{in}}$ for $0 \leq \eta \leq a_{0}$. Moreover, their restrictions to $[0, L] \times [a_{0}, 1]$ satisfy the same outer annular problem and share identical boundary conditions
\begin{equation*}
\theta_{i}(\xi, a_{0}) = 0, \quad \theta_{i}(\xi, 1) = \arctan f^{\prime}(\xi), \quad i = 1, 2.
\end{equation*}
By Proposition \ref{Prop-GlobalExis-Outer}, $Y_{1} = Y_{2}$ holds on the outer annulus and therefore on $Q_{L}$. As their radius components also coincide, the corresponding coordinate maps are identical. Consequently, $U_{1} = U_{2}$ on $\overline{\Omega_f}$, which proves uniqueness. This completes the proof.
\end{proof}

\section{Free jet flow outside the nozzle}
In this section, we study the free jet issuing from the nozzle exit. As in \eqref{exterior-boundary-conditions}, the surrounding pressure $p_{a}(x)$ is prescribed on the jet boundary, and the pressure compatibility condition \eqref{pressure-value-matching} holds at the lip $B$, namely $p_{a}(L) = p_{\text{e}}(L) \doteq p(L, f(L))$. The jet is separated from the surrounding gas by the free boundary $r = g(x)$, which is a contact discontinuity across which the pressure is continuous (see Figure \ref{fig-meridian}).

\subsection{Local existence of classical $C^{1}$ jets}
Based on the global existence of the solution inside the nozzle, we set $U_{\text{e}}(r) = U(L, r), \ r \in [0, f(L)]$. To facilitate the discussion on the existence of the exterior solution, we adopt the mass coordinates \eqref{Stream-Func} and the corresponding transformation \eqref{Axi-Trans} introduced in Section 3. The boundary conditions \eqref{exterior-boundary-conditions} yield
\begin{equation*}
\frac{\mathrm{d}}{\mathrm{d} x} \psi(x, g(x)) = \partial_{x} \psi(x, g(x)) + g^{\prime}(x) \partial_{r} \psi(x, g(x)) = 0,
\end{equation*}
which indicates that the mass stream function is constant on the free jet surface, and hence $\psi(x, g(x)) = M$. Furthermore, it follows from $\eta = \sqrt{\psi/M}$ that the free boundary becomes $\eta = 1$, and the corresponding boundary conditions \eqref{exterior-boundary-conditions} reduce to
\begin{equation*}
p(\xi, 1) = p_{a}(\xi), \quad g(\xi) = r(\xi, 1), \quad g^{\prime}(\xi) = \tan \theta(\xi, 1).
\end{equation*}
Thus, the original problem is reformulated as the system \eqref{GovernEq-MatrixForm} with the data
\begin{equation}\label{free-jet-prob-Y}
\begin{cases}
Y(L, \eta) = Y_{\text{e}}(\eta), & \eta \in (0, 1),\\
p(\xi, 1) = p_{a}(\xi), & \xi > L,\\
g^{\prime}(\xi) = \tan \theta(\xi, 1), \ g(\xi) = r(\xi, 1), & \xi > L,\\
g(L) = 1.
\end{cases}
\end{equation}

We turn to the compatibility conditions at point $B$ for the above boundary value problem.  In light of the global existence of the interior nozzle solution, direct calculation gives
\begin{equation*}
\Sigma_{1} \doteq \mathbf{e}_{p}^{\top} \Big\{\mathscr{F}(1, Y_{\text{e}}(1)) - \mathscr{A}(1, Y_{\text{e}}(1)) Y_{\text{e}}^{\prime}(1)\Big\},
\end{equation*}
where $\Sigma_{1}$ represents the tangential derivative of the pressure at the nozzle exit $B$. In particular, in the physical coordinates $(x, r)$, one has
\begin{equation*}
\Sigma_{1} = \big(\partial_{x} p + f^{\prime}(L) \partial_{r} p\big)(x, f(L^{-})).
\end{equation*}
Recall from \eqref{Delta-measure-comp} that the first-order compatibility condition at $B$ is $\Delta_{1} = p_{a}^{\prime}(L) - \Sigma_{1}$. Assuming this condition, we obtain the following result.

\begin{theorem}\label{Thm-localexist-outnozzle}
Let the hypotheses of Theorem \ref{Thm-nozzle} hold. Suppose $p_{a} \in C^{1}([L, L + L_{\mathfrak{g}}])$ be positive and satisfies $\Delta_{1} = 0$. Then there exists $l \in (0, L_{\mathfrak{g}}]$, the free boundary value problem \eqref{axisymmetric-two-Euler}, \eqref{jet-problem} admits a classical solution $(U, g)$, with
\begin{equation}\label{Freejet-1}
g \in C^{2}([L, L + l]), \quad g(L) = f(L), \quad g^{\prime}(L) = f^{\prime}(L), \quad g^{\prime \prime}(L) = f^{\prime \prime}(L).
\end{equation}
and
\begin{equation}
U \in C^{1}\Big(\overline{\Omega_{l}(g)};\ \mathbb{R}^{5}\Big), \quad \Omega_{l}(g) \doteq \Big\{(x, r) : L < x < L + l,\ 0 < r < g(x)\Big\}.
\end{equation}
\end{theorem}

\begin{proof}
We divide the proof into three steps.

\textbf{Step 1}. Under the assumptions of Theorem \ref{Thm-nozzle}, and given that the interior solution satisfies $\rho_{\text{in}} > 0, T_{\text{in}} > 0, u_{\text{in}} > 0$ and $u_{\text{in}}^{2} - c_{\text{in}}^{2} > 0$ at the exit, the right hand side of the ODE \eqref{ODE-InnerSolu} remains in the regular region. Thus, the interior annular solution $Y_{\text{in}}^{\text{e}}$ can be extended locally to $x > L$.

We next solve the problem in a fixed domain
\begin{equation}\label{OutNozzle-OProb}
\begin{cases}
\partial_{\xi} Y + \mathscr{A}(\eta, Y) \partial_{\eta} Y = \mathscr{F}(\eta, Y), & (\xi, \eta) \in (L, L + l) \times (a_{0}, 1),\\
Y(L, \eta) = Y_{\text{e}}(\eta), & \eta \in (a_{0}, 1),\\
\theta(\xi, a_{0}) = 0, \quad p(\xi, 1) = p_{a}(\xi), & \xi \in (L, L + l).
\end{cases}
\end{equation}
Since the exit data near the lower boundary corner coincide with the innear solution $Y_{\text{in}}^{\text{e}}$, the	 compatibility conditions of order zero and order one at corner $B$ are automatically satisfied. On the upper boundary, there is only one incoming characteristic and $\mathbf{e}_{p}^{\top} R_{-} = 1 \neq 0$, the pressure boundary condition uniquely determines the incoming acoustic component, in accordance with Proposition \ref{Prop-LocalExist-innozzle}. Besides, the zeroth- and first-order compatibility conditions at corner $B$ are precisely
\begin{equation*}
p_{a}(L) = p_{\text{e}}(L) \quad \text{and} \quad \Delta_{1} = 0.
\end{equation*}
Therefore, Proposition \ref{Prop-LocalExist-innozzle} applies to \eqref{OutNozzle-OProb} after shifting the initial section from $\xi = 0$ to $\xi = L$. It yields a unique local solution $Y^{\text{e}} \in C^{1}\big([L, L + l] \times [a_{0}, 1]\big)$ for some $l > 0$. By taking $l$ smaller if necessary, we ensure the solution remains in a fixed admissible neighborhood and
\begin{equation*}
- \overline{\Lambda} \leq \lambda_{-} \leq - \underline{\Lambda} < 0 = \lambda_{0} < \underline{\Lambda} \leq \lambda_{+} \leq \overline{\Lambda} \quad \text{on} \quad [L, L + l] \times [a_{0}, 1].
\end{equation*}

\textbf{Step 2}. We now turn to identity a common region in which $Y^{\text{e}}$ agrees with the continued inner solution $Y_{\text{in}}^{\text{e}}$. Set
\begin{equation*}
\mathfrak{b}_{\text{e}}(\xi) = b_{L} - \overline{\Lambda}(\xi - L).
\end{equation*}
Provided $l$ is sufficiently small such that $b_{L} - \overline{\Lambda} l > a_{0}$. Consequently, using Lemma \ref{Lem-GlueSolution} to the system \eqref{DiffEq-W2} again on the domain $\mathfrak{D}_{\text{e,l}} \doteq \Big\{(\xi, \eta) : L \leq \xi \leq L + l, a_{0} \leq \eta \leq \mathfrak{b}_{\text{e}}(\xi) \Big\}$ arrives at
\begin{equation}\label{Outnozzle-Gluesolu}
Y^{\text{e}} = Y_{\text{in}}^{\text{e}} \quad \text{on} \quad \mathfrak{D}_{\text{e,l}}.
\end{equation}
Select $\eta_{\text{e}} > 0$ satisfying $a_{0} < \eta_{\text{e}} < \mathfrak{b}_{\text{e}}(L + l)$. Define the composite state $Y(\xi, \eta)$ by
\begin{equation}\label{Outnozzle-compsolu1}
Y(\xi, \eta) \doteq \begin{cases}
Y_{\text{in}}^{\text{e}}(\xi, \eta), & 0 \leq \eta \leq \eta_{\text{e}},\\
Y^{\text{e}}(\xi, \eta), & \eta_{\text{e}} < \eta \leq 1.
\end{cases}
\end{equation}
Recalling \eqref{Outnozzle-Gluesolu}, the two definitions coincide in an open neighborhood of the interface $\eta = \eta_{\text{e}}$. Consequently, $Y(\xi, \eta) \in C^{1}(\mathfrak{D}_{\text{e,l}}; \mathbb{R}^{5})$.

Noting that the radius constraint holds at $\xi = L$, Lemma \ref{Lem-RadiusCon} implies its validity across the full region of local existence. Furthermore, using the boundedness of the coefficients, we obtain that the radius mapping $\widetilde{\Phi}(\xi, \eta) \doteq (x, r(\xi, \eta))$ is invertible. Defining $g(\xi) = r(\xi, 1)$ leads to $g^{\prime}(\xi) = \partial_{\xi} r(\xi, 1) = \tan \theta(\xi, 1)$, and combining this with the $C^{1}$ regularity of the boundary, we deduce that $g \in C^{2}$.

\textbf{Step 3}. In what follows, we use the superscripts $+$ and $-$ to denote the states of the solution on the outer and inner sides of the nozzle, respectively. Recalling the above construction, we infer $Y^{+}(\xi, \eta) = Y^{-}(\xi, \eta) = Y_{\text{e}}(\eta)$. Since both states are $C^{1}$ up to the exit section, differentiating the common trace derives $\partial_{\eta} Y^{+}(L, \eta) = Y_{\text{e}}^{\prime}(\eta) = \partial_{\eta} Y^{-}(L, \eta)$. Substituting the exit section into \eqref{GovernEq-MatrixForm} gives
\begin{equation*}
\partial_{\xi} Y^{\pm}(L, \eta) = \mathscr{F}(\eta, Y_{\text{e}}(\eta)) - \mathscr{A}(\eta, Y_{\text{e}}(\eta)) Y_{\text{e}}^{\prime}(\eta).
\end{equation*}
In particular, we have
\begin{equation*}
\theta^{+}(L, 1) = \theta^{-}(L, 1), \quad \partial_{\xi} \theta^{+} (L, 1) = \partial_{\xi} \theta^{-} (L, 1), \quad g(L) = r^{+}(L, 1) = r^{-}(L, 1) = f(L).
\end{equation*}
Moreover, the interior slip condition and the exterior kinematic condition give
\begin{equation*}
f^{\prime}(\xi) = \tan \theta^{-}(\xi, 1), \quad g^{\prime}(\xi) = \tan \theta^{+}(\xi, 1).
\end{equation*}
Hence $g^{\prime}(L) = f^{\prime}(L)$. Differentiation of these identities along the fixed boundary $\eta = 1$, together with taking the corresponding one sided traces at $\xi = L$, shows
\begin{equation*}
g^{\prime \prime}(L) = \sec^{2} \theta^{+}(L, 1) \partial_{\xi} \theta^{+}(L, 1) = \sec^{2} \theta^{-}(L, 1) \partial_{\xi} \theta^{-}(L, 1) = f^{\prime \prime}(L).
\end{equation*}
This completes the proof.
\end{proof}

The preceding analysis establishes that a classical local $C^{1}$ jet exists in the exterior region provided that the first-order compatibility condition is satisfied. In view of the possible variation of the atmospheric pressure outside the nozzle, it is natural to investigate whether $\Delta_{1} = 0$ necessarily holds at the point $B$. The following lemma shows that this is not the case in general.

\begin{lemma}\label{Lem-C1jet-no-exist}
Under the assumptions of Lemma \ref{Lem-Zero-OrderEst}. Suppose further that the inner solution $Y_{\text{in}}(\xi, \eta)$ satisfies $p_{\text{in}}^{\prime}(L) > 0$. There is $\varepsilon_{1} > 0$ such that, for $0 \leq \varepsilon \leq \varepsilon_{1}$, the constructed nozzle exit satisfies
\begin{equation}\label{OutSigma-1}
\Sigma_{1} \geq \frac{p_{\text{in}}^{\prime}(L)}{2} > 0.
\end{equation}
Consequently, for the constant pressure $p_{a}(\xi) \equiv p_{B}$, no exterior jet with the prescribed exit data can be $C^{1}$ up to the nozzle lip.
\end{lemma}

\begin{proof}
Applying the $C^{1}$ estimate in Lemma \ref{Lem-Closed-C1Est} derives
\begin{equation*}
\Big|\Sigma_{1} - p_{\text{in}}^{\prime}(L)\Big| = |\partial_{\xi} p(L, 1) - p_{\text{in}}^{\prime}(L)| \leq \mathcal{C}_{L} \varepsilon.
\end{equation*}
Take $\varepsilon_{1}$ with $\mathcal{C}_{L} \varepsilon_{1} \leq p_{\text{in}}^{\prime}(L)/2$. Therefore, $\Sigma_{1} \geq p_{\text{in}}^{\prime}(L) - \mathcal{C}_{L} \varepsilon \geq p_{\text{in}}^{\prime}(L)/2 > 0$, which proves \eqref{OutSigma-1}.

Assuming that an exterior jet with these exit data is $C^{1}$ up to the lip and satisfies $p(\xi, 1) = p_{B}$. Differentiating this boundary identity and evaluating the trace at $\xi = L$ gives $\partial_{\xi} p(L, 1) = 0$. On the other hand, combining the prescribed initial trace with the governing system \eqref{GovernEq-MatrixForm}, we arrive at
\begin{equation*}
\partial_{\xi} p(L, 1) = \mathbf{e}_{p}^{\top} \Big\{\mathscr{F}(1, Y_{\text{e}}(1)) - \mathscr{A}(1, Y_{\text{e}}(1)) Y_{\text{e}}^{\prime}(1)\Big\} = \Sigma_{1} > 0,
\end{equation*}
a contradiction. This completes the proof.
\end{proof}

The result above shows that the pressure compatibility condition \eqref{pressure-value-matching} alone does not guarantee a classical $C^{1}$ jet. When the first-order compatibility condition fails, we therefore seek a continuous and piecewise $C^{1}$ solution with a single weak discontinuity.

\subsection{Local existence of jets with a weak discontinuity}
In this subsection, we construct local jets with a weak discontinuity in the case $\Delta_{0} = 0$ and $\Delta_{1} \neq 0$. More precisely, we first define continuous and piecewise $C^{1}$ solutions of the jet problem whose first derivatives may jump across the incoming acoustic characteristic $\Gamma$ issued from the lip $B$. We then derive the jump relations across $\Gamma$ and finally establish the local existence of such solutions.

\begin{definition}[Continuous and piecewise $C^{1}$ solution]\label{Def-ContiPieceC1Solu}
Let
\begin{equation*}
\Gamma \doteq \big\{(\xi, \chi(\xi)) : L < \xi < L + l\big\}, \quad \chi \in C^{1}\big([L, L + l]\big), \quad \chi(L) = 1,
\end{equation*}
 be a curve issued from the corner $(L, 1)$, and divide $\mathfrak{D}_{\text{e,l}}$ into
\begin{equation*}
\mathfrak{D}_{\text{e,l}}^{-} \doteq \big\{(\xi, \eta) \in \mathfrak{D}_{\text{e,l}} : \eta < \chi(\xi)\big\} \quad \text{and} \quad \mathfrak{D}_{\text{e,l}}^{+} \doteq \big\{(\xi, \eta) \in \mathfrak{D}_{\text{e,l}} : \eta > \chi(\xi)\big\}.
\end{equation*}
A function $Y(\xi, \eta)$ is a continuous and piecewise $C^{1}$ solution across $\Gamma$ if
\begin{equation*}
Y \in C^{0}\Big(\overline{\mathfrak{D}_{\text{e,l}}}\Big), \quad Y^{\pm} \doteq Y\big|_{\mathfrak{D}_{\text{e,l}}^{\pm}} \in C^{1}\Big(\overline{\mathfrak{D}_{\text{e,l}}^{\pm}}\Big),
\end{equation*}
and $Y^{\pm}$ satisfy the governing equations \eqref{GovernEq-MatrixForm} in their respective regions, together with the prescribed initial and boundary conditions. The jump of a quantity $V$ across $\Gamma$ is denoted by
\begin{equation*}
\llbracket V \rrbracket \doteq V^{+}\big|_{\Gamma} - V^{-}\big|_{\Gamma}.
\end{equation*}
\end{definition}

Before constructing such solutions, we derive in the following proposition the jump conditions that their first derivatives must satisfy across $\Gamma$ and show how these jumps affect the free boundary.

\begin{proposition}\label{Prop-FirstDerivJumpRela}
Let $Y$ be an admissible continuous and piecewise $C^{1}$ solution of the free boundary value problem \eqref{GovernEq-MatrixForm}, \eqref{free-jet-prob-Y} across $\Gamma$, where $\chi^{\prime}(\xi) = \lambda_{-}\big(\chi, Y|_{\Gamma}\big)$. Assume that $Y$ satisfies the radius constraint $\partial_{\eta} r > 0$. Then there exists $\mathfrak{a} \in C^{0}([L, L + l])$ such that
\begin{equation}\label{Jump-YGamma}
\llbracket \partial_{\eta} Y \rrbracket = \mathfrak{a} R_{-}, \quad \llbracket \partial_{\xi} Y \rrbracket = - \lambda_{-} \mathfrak{a} R_{-}, \quad \llbracket \partial_{r} p \rrbracket = \frac{\mathfrak{a}}{\partial_{\eta} r} \quad \text{on} \quad \Gamma.
\end{equation}
Moreover, at the lip $B = (L, 1)$,
\begin{equation}\label{PointB-Jump}
\mathfrak{a}(L) = \frac{\Sigma_{1} - p_{a}^{\prime}(L)}{\lambda_{-}(B)} \quad \text{and} \quad g^{\prime \prime}(L) - f^{\prime \prime}(L) = \sec^{2} \theta(B) \sigma(B) \Delta_{1}.
\end{equation}
\end{proposition}

\begin{proof}
In the proof, we retain the notation of Definition \ref{Def-ContiPieceC1Solu} and write $Y^{\text{c}}(\xi) \doteq Y^{+}(\xi, \chi(\xi)) = Y^{-}(\xi, \chi(\xi))$. Differentiating both sides along $\eta = \chi(\xi)$ gives
\begin{equation*}
\partial_{\xi} Y^{+} + \chi^{\prime}(\xi) \partial_{\eta} Y^{+} = \partial_{\xi} Y^{-} + \chi^{\prime}(\xi) \partial_{\eta} Y^{-}.
\end{equation*}
Hence, we obtain
\begin{equation}\label{Jump-chi1}
\llbracket \partial_{\xi} Y \rrbracket + \chi^{\prime} \llbracket \partial_{\eta} Y \rrbracket = 0.
\end{equation}
In addition, the continuity of $Y$ implies $\mathscr{A}^{+} = \mathscr{A}^{-} \doteq \mathscr{A}^{\text{c}}$ and $\mathscr{F}^{+} = \mathscr{F}^{-} \doteq \mathscr{F}^{\text{c}}$. Substituting $Y^{+}$ and $Y^{-}$ into the governing system \eqref{GovernEq-MatrixForm} separately and taking the difference then yields
\begin{equation}\label{Jump-mathscrA1}
\llbracket \partial_{\xi} Y \rrbracket + \mathscr{A}^{\text{c}} \llbracket \partial_{\eta} Y \rrbracket = 0.
\end{equation}
Subtraction of \eqref{Jump-chi1} from \eqref{Jump-mathscrA1} reads
\begin{equation*}
\big(\mathscr{A}^{\text{c}} - \chi^{\prime} I_{5}\big) \llbracket \partial_{\eta} Y \rrbracket = 0.
\end{equation*}
From $\chi^{\prime} = \lambda_{-}$, it follows that $\llbracket \partial_{\eta} Y \rrbracket$ is the right eigenvector of the matrix $\mathscr{A}^{\text{c}}$ for the eigenvalue $\lambda_{-}$. Thus there exists $\mathfrak{a}$ with $\llbracket \partial_{\eta} Y \rrbracket = \mathfrak{a} R_{-}$. Inserting this into (\ref{Jump-chi1}), we get $\llbracket \partial_{\xi} Y \rrbracket = - \lambda_{-} \mathfrak{a} R_{-}$.

Recalling the definition of $R_{-}$ shows
\begin{equation}\label{YComp-Jump}
- \mathfrak{a} \sigma = \llbracket \partial_{\eta} \theta \rrbracket, \quad \mathfrak{a} = \llbracket \partial_{\eta} p \rrbracket, \quad \llbracket \partial_{\xi} \theta \rrbracket = \lambda_{-} \mathfrak{a} \sigma, \quad \llbracket \partial_{\xi} p \rrbracket = - \lambda_{-} \mathfrak{a}, \quad \llbracket \partial_{j} S \rrbracket = \llbracket \partial_{j} Z \rrbracket = \llbracket \partial_{j} r \rrbracket = 0,
\end{equation}
where $j \in \{\xi, \eta\}$. By virtue of the radius constraint and strict positivity, one has
\begin{equation*}
\partial_{\eta} r^{+} = \partial_{\eta} r^{-} = \frac{2M \chi}{r^{\text{c}} \rho^{\text{c}} u^{\text{c}}}.
\end{equation*}
At fixed $\xi$, the chain rule in inverse coordinates is expressed as $\partial_{r} p^{\nu} = \partial_{\eta} p^{\nu}/\partial_{\eta} r^{\nu} \ (\nu \in \{+, -\})$. Therefore,
\begin{equation}
\llbracket \partial_{r} p \rrbracket = \frac{\partial_{\eta} p^{+}}{\partial_{\eta} r^{+}} - \frac{\partial_{\eta} p^{-}}{\partial_{\eta} r^{-}} = \frac{\llbracket \partial_{\eta} p \rrbracket}{\partial_{\eta} r^{\text{c}}} = \frac{\mathfrak{a}}{\partial_{\eta} r^{\text{c}}}.
\end{equation}
Since the one sided $\partial_{\eta} p$ traces are continuous, $\mathfrak{a} \in C^{0}$ along the front $\eta = \chi(\xi)$. Besides,
\begin{equation*}
\llbracket \ell_{-} \partial_{\eta} Y \rrbracket = \ell_{-}^{\text{c}} \llbracket \partial_{\eta} Y \rrbracket = \mathfrak{a} \ell_{-}^{\text{c}} R_{-}^{\text{c}} = \mathfrak{a},
\end{equation*}
which proves \eqref{Jump-YGamma}.

Now, let us prove \eqref{PointB-Jump}. For the problem considered, differentiating boundary condition $p^{+}(\xi, 1) = p_{a}(\xi)$ in $\xi$ derives $\partial_{\xi} p^{+}(L, 1) = p_{a}^{\prime}(L)$. Combining boundary condition $Y^{-}(L, \eta) = Y_{\text{e}}(\eta)$ and the system \eqref{GovernEq-MatrixForm} deduces
\begin{equation*}
\begin{aligned}
\partial_{\xi} p^{-}\big|_{B} &= \mathbf{e}_{p}^{\top} \big\{\mathscr{F}(\eta, Y^{-}(\xi, \eta)) - \mathscr{A}(\eta, Y^{-}(\xi, \eta)) \partial_{\eta} Y^{-}(\xi, \eta)\big\}\Big|_{B}\\
&= \mathbf{e}_{p}^{\top} \big\{\mathscr{F}(\eta, Y_{\text{e}}(\eta)) - \mathscr{A}(\eta, Y_{\text{e}}(\eta)) Y_{\text{e}}^{\prime}(\eta)\big\}\Big|_{B}\\
&= \Sigma_{1}.
\end{aligned}
\end{equation*}
Thanks to \eqref{YComp-Jump}, we obtain
\begin{equation}\label{aL-Identity}
- \lambda_{-}(B) \mathfrak{a}(L) = \big(\partial_{\xi} p^{+} - \partial_{\xi} p^{-}\big)\big|_{B} = p_{a}^{\prime}(L) - \Sigma_{1},
\end{equation}
which indicates the first equation of \eqref{PointB-Jump}.

As in Step 3 of Theorem \ref{Thm-localexist-outnozzle}, one gets by direct calculation
\begin{equation*}
\begin{aligned}
&f^{\prime}(\xi) = \tan \theta^{-}(\xi, 1), \quad f^{\prime \prime}(\xi) = \sec^{2} \theta^{-}(\xi, 1) \partial_{\xi} \theta^{-}(\xi, 1),  \\
& g^{\prime}(\xi) = \tan \theta^{+}(\xi, 1), \quad g^{\prime \prime}(\xi) = \sec^{2} \theta^{+}(\xi, 1) \partial_{\xi} \theta^{+}(\xi, 1).
\end{aligned}
\end{equation*}
Their first derivatives agree at $\xi = L$ by continuity of the state. Noting \eqref{YComp-Jump} and \eqref{aL-Identity}, we infer
\begin{equation*}
\begin{aligned}
g^{\prime \prime}(L) - f^{\prime \prime}(L) &= \sec^{2} \theta(B) \Big(\partial_{\xi} \theta^{+}(L, 1) - \partial_{\xi} \theta^{-}(L, 1)\Big)\\
&= \sec^{2} \theta(B) \lambda_{-}(B) \sigma(B) \mathfrak{a}(L)\\
&= \sec^{2} \theta(B) \sigma(B) \cdot \big(\Sigma_{1} - p_{a}^{\prime}(L)\big).
\end{aligned}
\end{equation*}
Finally, making use of the difference of the second order derivatives above, we deduce the relation between the curvatures at the point $B$. Using the definition of curvature, direct calculation yields
\begin{equation*}
\kappa_{\text{wall}}(L^{-}) = \frac{f^{\prime \prime}(L)}{\Big(1 + \big(f^{\prime}(L)\big)^{2}\Big)^{3/2}} \quad \text{and} \quad \kappa_{\text{out}}(L^{+}) = \frac{g^{\prime \prime}(L)}{\Big(1 + \big(g^{\prime}(L)\big)^{2}\Big)^{3/2}},
\end{equation*}
where $\kappa_{\text{wall}}(L^{-})$ and $\kappa_{\text{out}}(L^{+})$ represent the curvatures at the point $B$ inside and outside the nozzle, respectively. Applying $g^{\prime}(L^{+}) = f^{\prime}(L^{-}) = \tan \theta(B)$ arrives at
\begin{equation}
\kappa_{\text{out}}(L^{+}) - \kappa_{\text{wall}}(L^{-}) = \frac{g^{\prime \prime}(L) - f^{\prime \prime}(L)}{\Big(1 + \big(g^{\prime}(L)\big)^{2}\Big)^{3/2}} = \cos \theta(B) \sigma(B) \Delta_{1}.
\end{equation}
This completes the proof.
\end{proof}

We next turn to the local existence of continuous and piecewise $C^{1}$ solutions to the free boundary value problem \eqref{GovernEq-MatrixForm}, \eqref{free-jet-prob-Y}. Following the decomposition in Definition \ref{Def-ContiPieceC1Solu}, we first consider the solution on the Cauchy side below $\Gamma$. This solution depends only on the nozzle exit data and also determines $\Gamma$, as presented in the following lemma.

\begin{lemma}\label{Lem-OutsideCau-ContinuationFront}
Let $0 < a_{0} < \eta_{g} < b_{L} < 1$, and $ Y_{\text{e}} = (\theta_{\text{e}}, p_{\text{e}} , S_{\text{e}}, Z_{\text{e}}, r_{\text{e}})^{\top} \in C^{1}([a_0, 1]; \mathbb{R}^{5})$ be admissible exit data satisfying the radius constraint
\begin{equation*}
r_{\text{e}}^{\prime}(\eta) = \frac{2M \eta}{r_{\text{e}}(\eta) \rho_{\text{e}}(\eta) u_{\text{e}}(\eta)} \quad \text{and} \quad Y_{\text{e}}(\eta) = Y_{\text{in}}(L, \eta), \quad a_0 \leq \eta \leq b_{L}.
\end{equation*}
Assume that the inner solution $Y_{\text{in}}$ admits an admissible continuation beyond $\xi = L$, and that the annular coefficients satisfy the regularity and nondegeneracy hypotheses of the local theory in Proposition \ref{Prop-LocalExist-innozzle}. Then there exist $0 < \delta_{\text{e}} < \min \{a_{0}, 1 - a_{0}\},\ \Lambda_{\text{e}} > 0,\ L_{0} > 0,$ and an admissible $C^{1}$ extension $\widetilde Y_{\text{e}}$ of $Y_{\text{e}}$ to $I_{\text{e}} = [\eta_{\mathrm{lo}}, \eta_{\mathrm{hi}}], \ \eta_{\mathrm{lo}} = a_0 - \delta_{\text{e}}, \ \eta_{\mathrm{hi}} = 1 + \delta_{\text{e}}$, such that the Cauchy problem
\begin{equation}\label{OutsideNozz-CauchyProb}
\begin{cases}
\partial_{\xi} Y^{0} + \mathscr A(\eta, Y^{0}) \partial_{\eta} Y^{0} = \mathscr F(\eta, Y^{0}),\\
Y^{0}(L, \eta) = \widetilde Y_{\text{e}}(\eta)
\end{cases}
\end{equation}
has a unique admissible $C^{1}$ solution on
\begin{equation}\label{OutsideNozzle-DomainCauchy}
\mathfrak{D}_{L_{0}} = \Big\{(\xi, \eta) : L \leq \xi \leq L + L_{0}, \ \eta_{\mathrm{lo}} + \Lambda_{\text{e}} (\xi - L) \leq \eta \leq \eta_{\mathrm{hi}} - \Lambda_{\text{e}} (\xi - L)\Big\}.
\end{equation}
The constants may be chosen so that $
\Lambda_{\text{e}} L_{0} < \min \big\{ \delta_{\text{e}}/2, \ b_{L} - \eta_{g} \big\}$.
The solution satisfies the radius constraint and
\begin{equation}\label{OutsideCau-Coreagreement}
Y^{0}(\xi, \eta) =  Y_{\text{in}}(\xi, \eta), \quad L \leq \xi \leq L + L_{0}, \quad  a_{0} \leq \eta \leq b_{L} - \Lambda_{\text{e}} (\xi - L).
\end{equation}
	
Moreover, there exists a unique $\chi \in C^{2}([L, L + L_{0}])$, with
\begin{equation}\label{OutsideCau-Frontode}
\chi(L) = 1, \qquad \chi^{\prime}(\xi) = \lambda_{-} \big(\chi(\xi), Y^{0}(\xi, \chi(\xi))\big),
\end{equation}
such that, for some $c_*,C_*>0$,
\begin{equation}\label{OutsideCau-Frontbounds}
c_{*} (\xi - L) \leq 1 - \chi(\xi) \leq C_{*} (\xi - L), \quad \chi(\xi) > \eta_{g}, \quad L \leq \xi \leq L + L_{0}.
\end{equation}
The trace $\mathfrak{H}(\xi) \doteq Y^{0}(\xi, \chi(\xi))$ belongs to $C^{1}([L, L + L_{0}]; \mathbb{R}^{5})$ and satisfies
\begin{equation}\label{OutsideCau-Fronttrace}
\mathfrak{H}^{\prime} = \mathscr{F}^{\text{c}} + (\lambda_{-}^{\text{c}} I_{5} - \mathscr{A}^{\text{c}}) \partial_{\eta} Y^{0} (\xi,\chi(\xi)), \quad \ell_{-}^{\text{c}} \mathfrak{H}^{\prime} = \ell_{-}^{\text{c}} \mathscr{F}^{\text{c}}.
\end{equation}
Here the superscript $c$ indicates that the coefficients are taken at $(\chi(\xi), \mathfrak{H}(\xi))$.
	
On a common sufficiently short interval, the characteristic $\chi$, the trace $\mathfrak{H}$, and the restriction of $Y^{0}$ to $a_{0} \leq \eta \leq \chi(\xi)$	are independent of the auxiliary extension beyond $\eta = 1$.
\end{lemma}

\begin{proof}
The proof is divided into the following five steps.

\textbf{Step 1. Extension of the exit data.} Write $\mathfrak{y}_{\text{e}}(\eta) = (\theta_{\text{e}}, p_{\text{e}}, S_{\text{e}}, Z_{\text{e}})^{\top}(\eta)$. Using the corresponding inner annular states $Y_{\text{in}}$ at $\xi = L$, we extend $\mathfrak{y}_{\text{e}}$ below $a_{0}$. In view of the agreement of $Y_{\text{e}}$ with the inner solution $Y_{\text{in}}$ on $[a_{0}, b_{L}]$, this extension introduces no mismatch in values or first derivatives at $a_{0}$. Define
\begin{equation}\label{OutsideCau-IniDatExt}
\widetilde{\mathfrak{y}}_{\text{e}}(1 + t) = 2 \mathfrak{y}_{\text{e}}(1) - \mathfrak{y}_{\text{e}}(1 - t), \quad 0 \leq t \leq \delta_{\text{e}},
\end{equation}
for $\eta > 1$, and $\widetilde{\mathfrak{y}}_{\text{e}}(\eta) = \mathfrak{y}_{\text{e}}(\eta)$ for $\eta \in [a_{0}, 1]$. Then direct calculation yields
\begin{equation*}
\widetilde{\mathfrak{y}}_{\text{e}}^{\prime}(1 + t) = \mathfrak{y}_{\text{e}}^{\prime}(1 - t), \quad \widetilde{\mathfrak{y}}_{\text{e}}(1^{+}) = \mathfrak{y}_{\text{e}}(1),\quad
\widetilde{\mathfrak{y}}_{\text{e}}^{\prime}(1^{+}) = \mathfrak{y}_{\text{e}}^{\prime}(1).
\end{equation*}
Moreover,
\begin{equation*}
\big|\widetilde{\mathfrak{y}}_{\text{e}}(1 + t) - \mathfrak{y}_{\text{e}}(1)\big| \leq t \norm{\mathfrak{y}_{\text{e}}^{\prime}}_{L^{\infty}}.
\end{equation*}

The quantities $\widetilde{\rho}_{\text{e}}$ and $\widetilde{u}_{\text{e}}$ are recovered from the extended state variables by means of the same equation of state and Bernoulli constant used in the nozzle. Noting that the coefficient admissibility conditions are open, $\delta_{\text{e}}$ can be chosen sufficiently small to guarantee that the extended states retain positive density, temperature, and axial velocity, as well as a positive axial supersonicity margin.
	
With regard to the radial extension, we define
\begin{equation}\label{OutsideCau-RadiusExtension}
\widetilde{r}_{\text{e}}(\eta)^{2} = (R_{0} \eta_{\mathrm{lo}})^{2} + 4M \int_{\eta_{\mathrm{lo}}}^{\eta} \frac{s}{\widetilde{\rho}_{\text{e}}(s) \widetilde{u}_{\text{e}}(s)} \mathrm{d}s.
\end{equation}
Then $\widetilde{r}_\text{e} > 0$ and
\begin{equation*}
\widetilde{r}_{\text{e}}^{\prime} = \frac{2M \eta}{\widetilde{r}_{\text{e}} \widetilde{\rho}_{\text{e}} \widetilde{u}_{\text{e}}}.
\end{equation*}
For $\eta < a_{0}$, the inner annular identity $\widetilde{\rho}_{\text{e}} \widetilde{u}_{\text{e}} = \mathfrak{j}$ and $2M = \mathfrak{j} R_{0}^{2}$ give $\widetilde{r}_{\text{e}}(\eta) = R_{0} \eta$. On $[a_0,1]$, the derivatives of $\widetilde{r}_{\text{e}}^{2}$ and $r_{\text{e}}^{2}$ are both $4M \eta/(\rho_{\text{e}} u_{\text{e}})$, and their values at $a_{0}$ coincide. Hence $\widetilde{r}_{\text{e}} = r_{\text{e}}$ there. Thus $\widetilde{Y}_{\text{e}} = (\widetilde{\mathfrak{y}}_{\text{e}}, \widetilde{r}_{\text{e}})^{\top}$ provides a constrained $C^{1}$ extension of the exit data.
	
It is worth remarking that, with the above extension of \eqref{OutsideCau-IniDatExt}, the variable $Z$ may no longer belong to $[0, 1]$. This, however, has no effect on the conclusion, since for the variable $Z$, it is only in the part $\eta > 1$ that $Z$ may lie outside, whereas the problem under consideration is ultimately constructed only on $[a_{0}, 1]$.
	
\textbf{Step 2. Local solvability of the Cauchy problem.} As in the construction of the $\mathcal{K}_{\delta_{\text{adm}}}$ in Section 3.2, we choose a compact neighborhood $\mathcal K_e$ of the extended boundary values, contained in the coefficient domain, such that
\begin{equation*}
\eta \geq \eta_{*} > 0, \quad r, \rho, T, u \geq c_{0} > 0, \quad u^{2} - c^{2} \geq \kappa_{\text{in}}/4 > 0.
\end{equation*}
In addition, for a small neighborhood of $\xi \geq L$, the graph associated with the inner solution $Y_{\text{in}}$ is included in $\mathcal{K}_{\text{e}}$, which means $(\eta, Y_{\text{in}}(\xi, \eta)) \in \mathcal{K}_{\text{e}}$.
	
Take $\Lambda_{\text{e}}$ to be strictly greater than the absolute values of all characteristic speeds on $\mathcal{K}_{\text{e}}$. For every backward $C_{i}$ characteristic through $(\xi, \eta) \in \mathfrak{D}_{L_{0}}$,
\begin{equation*}
|\Gamma_{i}(s) - \eta| \leq \Lambda_{\text{e}}(t - s), \quad 0 \leq s \leq \xi.
\end{equation*}
Consequently,
\begin{equation}\label{OutsideCau-FootpointBounds}
\eta_{\mathrm{lo}} + \Lambda_{\text{e}} s \leq \Gamma_{i}(s) \leq \eta_{\mathrm{hi}} - \Lambda_{\text{e}}s, \quad 0 \leq s \leq \xi.
\end{equation}
Every backward characteristic therefore reaches the initial interval $I_{\text{e}}$, and no lateral boundary data are required.
	
We adopt the characteristic iteration underlying the local construction in Section 3. Setting $V^{0}(\xi, \eta) = \widetilde{Y}_{\text{e}}(\eta)$, we proceed to solve successively
\begin{equation}\label{OutsideCau-Picard}
\partial_{\xi} \mathcal{V}^{n+1} + \mathscr{A}(\eta, \mathcal{V}^{n}) \partial_{\eta} \mathcal{V}^{n+1} = \mathscr{F}(\eta, \mathcal{V}^{n}), \quad \mathcal{V}^{n+1}(L, \eta) = \widetilde{Y}_{\text{e}}(\eta).
\end{equation}
The linear characteristic solver can be applied on the strip contracted by \eqref{OutsideCau-FootpointBounds}.
To estimate first derivatives, put $\mathscr{A}_{n} = \mathscr{A}(\eta, \mathcal{V}^{n}), \ \mathscr{F}_{n} = \mathscr{F}(\eta, \mathcal{V}^{n}), \ \mathcal{P}^{n+1} = \partial_{\eta} \mathcal{V}^{n+1}$. Differentiation of the frozen equations \eqref{OutsideCau-Picard} gives
\begin{equation*}
\partial_{\xi} \mathcal{P}^{n+1} + \mathscr{A}_{n} \partial_{\eta} \mathcal{P}^{n+1} = \partial_{\eta} \mathscr{F}_{n} - \partial_{\eta} \mathscr{A}_{n} \mathcal{P}^{n+1},
\end{equation*}
where
\begin{equation*}
\partial_{\eta} \mathscr{F}_{n} = \partial_{\eta} \mathscr{F}(\eta, \mathcal{V}^{n}) + \partial_{Y} \mathscr F(\eta, \mathcal{V}^{n}) \partial_{\eta} \mathcal{V}^{n}, \quad \partial_{\eta} \mathscr{A}_{n} = \partial_{\eta} \mathscr{A}(\eta, \mathcal{V}^{n}) + \partial_{Y} \mathscr{A}(\eta, \mathcal{V}^{n})[\partial_{\eta} \mathcal{V}^{n}].
\end{equation*}
The characteristic estimates show that
\begin{equation}\label{OutsideCau-Derivativebound}
\norm{\mathscr{D} \mathcal{V}^{n+1}}_{L^{\infty}} \leq \big(C_{\mathrm{dat}} + CL_{0}(1 + K)\big) \exp\{CL_{0} (1 + K)\}
\end{equation}
holds whenever $\norm{\mathscr{D} \mathcal{V}^{n}}_{L^{\infty}} \leq K$, with $C_{\mathrm{dat}} = C(1 + \norm{\widetilde{Y_{\text{e}}^{\prime}}})$. Here $\mathscr{D} \mathcal{V}^{n} \doteq \big(\partial_{\xi} \mathcal{V}^{n}, \partial_{\eta} \mathcal{V}^{n}\big)$ for all $n \geq 0$. With $K$ sufficiently large and $L_{0}$ reduced so that the right hand side is at most $K$, we notice that the vertical segment from $(L, \eta)$ to $(\xi, \eta)$ lies in $\mathfrak{D}_{L_{0}}$, and hence
\begin{equation*}
|\mathcal{V}^{n+1}(\xi, \eta) - \widetilde{Y}_{\text{e}}(\eta)| \leq KL_{0}.
\end{equation*}
A further reduction of $L_{0}$ keeps all iterates in the fixed coefficient neighborhood.
	
For $n \geq 1$, let $\mathcal{U}^{n+1} \doteq \mathcal{V}^{n+1} - \mathcal{V}^{n}$. Then $\mathcal{U}^{n+1}(L, \eta) = 0$ and
\begin{equation*}
\begin{aligned}
\partial_{\xi} \mathcal{U}^{n+1} + \mathscr{A}_{n} \partial_{\eta} \mathcal{U}^{n+1} = \mathscr{F}(\eta, \mathcal{V}^{n}) - \mathscr{F}(\eta, \mathcal{V}^{n-1}) - \big[\mathscr{A}(\eta, \mathcal{V}^{n}) - \mathscr{A}(\eta, \mathcal{V}^{n-1}) \big] \partial_{\eta}\mathcal{V}^{n}.
\end{aligned}
\end{equation*}
The source is bounded by $C(1+K) \norm{\mathcal{U}^{n}}_{L^{\infty}}$. Combining it with the zero boundary value $\mathcal{U}^{n+1}(L, \eta) = 0$ and applying the estimate in Proposition {\ref{Prop-LocalExist-innozzle}} yields
\begin{equation*}
\norm{\mathcal{U}^{n+1}}_{L^{\infty}} \leq CL_{0} (1 + K) \exp\{CL_{0} (1 + K)\} \norm{\mathcal{U}^{n}}_{L^{\infty}}.
\end{equation*}
Select $L_{0}$ so that the coefficient is at most $1/2$. The iterates then converge uniformly.
	
To establish the $C^{1}$ regularity of the limit, let $\omega_{n}$ be the joint continuity modulus of $\mathscr{D} \mathcal{V}^{n}$. Following the local construction in Section 3, we subtract the differentiated characteristic formulas to obtain
\begin{equation}\label{OutsideCau-Modulus}
\omega_{n+1}(d) \leq C_K \big(\omega_{\text{e}} (K_{0} d) + d\big) + C_{K} L_{0} \big(\omega_{n} (K_{0} d) + \omega_{n + 1}(K_{0} d)\big),
\end{equation}
where $\omega_{\text{e}}(d) \to 0$ is determined by the fixed initial derivative, and $K_{0}$ is a uniform Lipschitz bound for the characteristic dependence on their endpoints. Set $\Omega_{\text{out}}(d) \doteq \sup_{n \geq 0} \omega_{n}(d),\ \vartheta_{\text{out}} \doteq 2C_{K} L_{0} < 1$ and $\widehat{\omega}_{\text{e}}(d) \doteq \omega_{\text{e}}(d) + \omega_{\mathscr{D} \mathcal{V}^{0}}(d) + d$. After enlarging the fixed modulus to include the seed and the term $d$, iteration of \eqref{OutsideCau-Modulus} leads to
\begin{equation*}
\Omega_{\text{out}}(d) \leq C_{K} \sum_{j = 0}^{N-1} \vartheta_{\text{out}}^{j} \widehat{\omega}_{\text{e}}(K_{0}^{j + 1} d) + 2K \vartheta_{\text{out}}^{N}.
\end{equation*}
First choose $N$ so that the remainder is small, and then let $d \to 0$. It follows that $\Omega_{\text{out}}(d) \to 0$. Thus the first derivatives are equicontinuous. Arzel\`a--Ascoli and the fundamental theorem of calculus identify the uniform limit as a $C^{1}$ solution of \eqref{OutsideNozz-CauchyProb}. The difference equation and the characteristic estimate demonstrate uniqueness by Gronwall's inequality.
	
The constrained initial radius and Lemma \ref{Lem-RadiusCon} imply propagation of the radius constraint. Reduce $L_{0}$ to ensure that the inner solution continuation exists on $[0, L_{0}]$ and
$\Lambda_{\text{e}} L_{0} < \delta_{\text{e}}/2$. The fixed annulus $[a_{0}, 1]$ then lies strictly inside the lateral boundaries of $\mathfrak{D}_{L_{0}}$.
	
\textbf{Step 3. Coincidence with the inner solution.} Set
\begin{equation*}
\alpha_{\text{out}}(\xi) = \eta_{\mathrm{lo}} + \Lambda_{\text{e}}(\xi - L), \quad \beta_{\text{out}}(\xi) = b_{L} - \Lambda_{\text{e}}(\xi - L),
\end{equation*}
and consider $W = Y^{0} - Y_{\text{in}}$ on $\alpha_{\text{out}}(\xi) \leq \eta \leq \beta_{\text{out}}(\xi)$. By virtue of $\partial_{\eta} Y_{\text{in}} = R_{0} \mathbf{e}_{r},\ \mathscr{A}(\eta, Y) \mathbf{e}_{r} = 0$ for every admissible state, subtraction of the equations derives
\begin{equation*}
\partial_{\xi} W + \mathscr{A}(\eta, Y^{0}) \partial_{\eta} W = \mathcal{B}W,
\end{equation*}
where
\begin{equation*}
\mathcal{B} = \int_{0}^{1} \partial_{Y} \mathscr{F}(\eta, Y_{\text{in}} + sW) \mathrm{d} s.
\end{equation*}
The coefficient neighborhood may be chosen such that these segments remain in the coefficient domain. Thus $\mathcal{B}$ is bounded.
	
Let $\mathcal{S}_{\text{out}} \doteq \operatorname{diag}(\mathfrak{A}, I_{3})$ be the symmetrizer evaluated at $Y^{0}$, for which
\begin{equation*}
\mathcal{S}_{\text{out}} \mathscr{A} = \operatorname{diag}(\mathfrak{J}, 0, 0, 0).
\end{equation*}
Define
\begin{equation*}
\mathcal{E}_{\text{out}}(\xi) = \frac{1}{2} \int_{\alpha_{\text{out}}(\xi)}^{\beta_{\text{out}}(\xi)} W^{\top} \mathcal{S}_{\text{out}} W \mathrm{d} \eta.
\end{equation*}
Leibniz' rule and integration by parts yield
\begin{align}\label{OutsideCau-CoreEnergy}
\mathcal{E}_{\text{out}}^{\prime}(\xi) =& \frac{1}{2} W^{\top} \mathcal{S}_{\text{out}} (\beta_{\text{out}}^{\prime} I_{5} - \mathscr{A})W\Big|_{\eta = \beta_{\text{out}}(\xi)} + \frac{1}{2} W^{\top} \mathcal{S}_{\text{out}}(\mathscr{A} - \alpha_{\text{out}}^{\top} I_{5})W\Big|_{\eta = \alpha_{\text{out}}(\xi)} \nonumber\\
&+ \frac{1}{2} \int_{\alpha_{\text{out}}(\xi)}^{\beta_{\text{out}}(\xi)} W^{\top} \big(\partial_{\xi} \mathcal{S}_{\text{out}} + \mathcal{S}_{\text{out}} \mathcal{B} + \mathcal{B}^{\top} \mathcal{S}_{\text{out}}\big) W \mathrm{d} \eta.
\end{align}
In view of the facts that $\beta_{\text{out}}^{\prime} = - \Lambda_{\text{e}}, \ \alpha_{\text{out}}^{\prime} = \Lambda_{\text{e}}$, and all eigenvalues of $\mathscr{A}$ lie in $[- \Lambda_{\text{e}}, \Lambda_{\text{e}}]$, both boundary quadratic forms are nonpositive. By the uniform positivity of $\mathcal{S}_{\text{out}}$ and boundedness of the remaining coefficients, we get $\mathcal{E}_{\text{out}}^{\prime}(\xi) \leq C\mathcal{E}_{\text{out}}(\xi)$. The extended boundary data agree with the inner solution on $[\eta_{\mathrm{lo}},b_L]$, which indicates $\mathcal{E}_{\text{out}}(0) = 0$. Application of Gronwall's inequality implies $\mathcal{E}_{\text{out}}(\xi) = 0$. Since $\alpha_{\text{out}}(\xi) < a_{0}$, this establishes \eqref{OutsideCau-Coreagreement}.
	
Decrease $L_{0}$ further so that $\Lambda_{\text{e}} L_{0} < b_{L} - \eta_{g}$. Subsequently Choose
\begin{equation*}
0 < d_{g} < \min\{\eta_{g} - a_{0},\ b_{L} - \Lambda_{\text{e}} L_{0} - \eta_{g}\}.
\end{equation*}
Then $Y^{0}(\xi, \eta) = Y_{\text{in}}(\xi, \eta)$ on $[L, L + L_{0}] \times (\eta_{g} - d_{g}, \eta_{g} + d_{g})$.

\textbf{Step 4. The characteristic interface and its trace.} The function $v_{-}(\xi, \eta) = \lambda_{-}(\eta, Y^{0}(\xi, \eta))$ is $C^{1}$ near $(L, 1)$. Strict admissibility ensures that there are constants $c_{*}, C_{*} > 0$ for which $- C_{*} \leq v_{-}(\xi, \eta) \leq - c_{*} < 0$ on a sufficiently small neighborhood. The associated initial value problem
\begin{equation*}
\chi^{\prime} = v_{-} (\xi, \chi), \quad \chi(L) = 1
\end{equation*}
therefore has a unique local solution. Recalling $v_{-} \in C^{1}$, we deduce that the solution belongs to $C^{2}$. Integration of the speed bounds yields $c_{*} (\xi - L) \leq 1 - \chi(\xi) \leq C_{*} (\xi - L)$. After decreasing $L_{0}$, the curve remains in $\mathfrak{D}_{L_{0}}$ and satisfies $\chi(\xi) > \eta_{g} + d_{g}$. This proves \eqref{OutsideCau-Frontode} and \eqref{OutsideCau-Frontbounds}.

The composition $\mathfrak{H}(\xi) = Y^{0}(\xi, \chi(\xi)) \in C^1$. it follows from the chain rule that
\begin{equation*}
\mathfrak{H}^{\prime} = \partial_{\xi} Y^{0}(\xi,\chi(\xi)) + \chi^{\prime}(\xi) \partial_{\eta} Y^{0}(\xi, \chi(\xi)) = \mathscr{F}^{\text{c}} + (\lambda_{-}^{\text{c}}I_{5} - \mathscr{A}^{\text{c}}) \partial_{\eta} Y^{0} (\xi, \chi(\xi)).
\end{equation*}
Multiplication by $\ell_{-}^{\text{c}}$, together with $\ell_{-}^{\text{c}} \mathscr{A}^{\text{c}} = \lambda_{-}^{\text{c}} \ell_{-}^{\text{c}}$, gives $\ell_{-}^{\text{c}} \mathfrak{H}^{\prime} = \ell_{-}^{\text{c}} \mathscr{F}^{\text{c}}$. Thus \eqref{OutsideCau-Fronttrace} holds.

\textbf{Step 5. Independence of the auxiliary extension.} Let two admissible extensions, identical on the true exit interval and using the same lower reference extension, produce solutions $Y^{0,1}, Y^{0,2}$ and characteristics $\chi_{1}, \chi_{2}$. The discussion is restricted to a common sufficiently short interval on which both solutions are defined near the two curves.
	
Write $W_{12} = Y^{0,1} - Y^{0,2}$. On $a_{0} \leq \eta \leq \chi_{1}(\xi)$, it satisfies
\begin{equation*}
\partial_{\xi}W_{12} + \mathscr{A}_{0,1} \partial_{\eta}W_{12} = \mathcal{B}_{12} W_{12}, \quad \mathscr{A}_{0,1} \doteq \mathscr{A}(\eta, Y^{0,1}),
\end{equation*}
where, for $v \in \mathbb{R}^{5}$,
\begin{equation*}
\mathcal{B}_{12} v = \int_{0}^{1} \Big\{\partial_{Y} \mathscr{F}(\eta, Y^{0,2} + sW_{12}) v - \partial_{Y} \mathscr{A}(\eta, Y^{0,2} + sW_{12}) [v] \partial_{\eta} Y^{0,2} \Big\} \mathrm{d}s.
\end{equation*}
This matrix is bounded. The initial difference vanishes on $[a_{0}, 1]$ and Step 3 leads to $W_{12}(\xi, a_{0}) = 0$.
	
Let $\mathcal{S}_{\text{o,1}}$ be the symmetrizer evaluated at $Y^{0,1}$ and define
\begin{equation*}
\mathcal{E}_{12}(t) = \frac{1}{2} \int_{a_{0}}^{\chi_{1}(\xi)} W_{12}^{\top} \mathcal{S}_{\text{o,1}} W_{12} \mathrm{d} \eta.
\end{equation*}
The lower boundary term vanishes. At the upper boundary,
\begin{equation*}
\chi_{1}^{\prime} = \lambda_-(\chi_{1}, Y^{0,1}(t,\chi_{1}))
\end{equation*}
is the smallest eigenvalue of $\mathscr{A}_{0,1}$. Hence $W_{12}^{\top} \mathcal{S}_{\text{o,1}} (\chi_{1}^{\prime}I_{5} - \mathscr{A}_{\text{o,1}}) W_{12} \leq 0$. The same energy calculation as in \eqref{OutsideCau-CoreEnergy} arrives at $\mathcal{E}_{12}^{\prime}(\xi) \leq C\mathcal{E}_{12}(\xi), \ \mathcal{E}_{12}(0)=0$. Therefore $Y^{0,1} = Y^{0,2}$ for $a_{0} \leq \eta \leq \chi_{1}(\xi)$.

In particular, $\chi_{1}$ also solves the characteristic initial value problem associated with $Y^{0,2}$. The uniqueness of that ODE implies $\chi_{1} = \chi_{2}$. This completes the proof.
\end{proof}

The Cauchy continuation constructed in Lemma \ref{Lem-OutsideCau-ContinuationFront} determines an incoming acoustic characteristic $\eta=\chi(\xi)$ and its state trace $\mathfrak{H}(\xi) = Y^{0}(\xi, \chi(\xi))$, which both satisfy \eqref{OutsideCau-Frontode}--\eqref{OutsideCau-Fronttrace}.

We seek the pressure side state in the region
\begin{equation}\label{OutsidePressure-Region}
\mathfrak{D}_{\text{e,l}}^{+} \doteq \{(\xi,\eta) : L < \xi < L + l,\ \chi(\xi) < \eta < 1\}
\end{equation}
as a solution of the problem
\begin{equation}\label{OutsidePressureside-Problem}
\begin{cases}
\partial_{\xi} Y^{+} + \mathscr{A}(\eta, Y^{+})\partial_{\eta} Y^{+} = \mathscr{F}(\eta, Y^{+}), & (\xi, \eta) \in \mathfrak{D}_{\text{e,l}}^{+},\\
Y^{+}(\xi, \chi(\xi)) = \mathfrak{H}(\xi), & L \leq \xi \leq L + l,\\
p^{+}(\xi, 1) = p_{a}(\xi), & L \leq \xi \leq L + l.
\end{cases}
\end{equation}
This boundary value problem \eqref{OutsidePressureside-Problem} is a standard one for quasilinear hyperbolic system on the angular domain $\mathfrak{D}_{\text{e,l}}^{+}$. To establish a local solution, we first reduce it to a typical boundary value problem in functional form as presented in the classical monograph of Li and Yu \cite{Li-Yu1985}, and then verify the corresponding assumptions in the literature, which yields the existence of a local solution.

\begin{lemma}\label{Lem-OutsidePressure-Existence}
Given $Y^{0}, \chi(\xi), \mathfrak{H}$ from Lemma \ref{Lem-OutsideCau-ContinuationFront}, take $p_{a} \in C^{1}([L, L + L_{\mathfrak{g}}])$ to be positive. Assume that
\begin{equation}\label{OutsidePressure-ValueCompatibility}
p_{a}(L) = \mathfrak{H}_{p}(L) = \textbf{e}_{p}^{\top} \mathfrak{H}(L) = p^{0}(L, \chi(L)).
\end{equation}
Then there exists $l \in (0, L_{\mathfrak{g}}]$ such that \eqref{OutsidePressureside-Problem} admits a unique admissible solution
\begin{equation*}
Y^{+} \in C^{1}(\overline{\mathfrak{D}_{\text{e,l}}^{+}}; \mathbb{R}^{5}).
\end{equation*}
\end{lemma}

\begin{proof}The proof is divided into four steps as follows.

\textbf{Step 1}. We reduce \eqref{OutsidePressureside-Problem} to a typical boundary value problem in functional form. Let $\mathfrak{b}_{\text{op}}(\xi) = 1 - \chi(\xi)$ and define
\begin{equation*}
\mathfrak{a}_{\text{op}}(\xi) = \begin{cases}
\dfrac{\mathfrak{b}_{\text{op}}(\xi)}{\xi - L}, & \xi > L,\\
\mathfrak{b}_{\text{op}}^{\prime}(L), & \xi = L.
\end{cases}
\end{equation*}
Thanks to $\mathfrak{b}_{\text{op}} \in C^{2},\ \mathfrak{b}_{\text{op}}(L) = 0$, and $\mathfrak{b}_{\text{op}}(L) > 0$, the identity $ \mathfrak{a}_{\text{op}}(\xi) = \int_{0}^{1} \mathfrak{b}_{\text{op}}^{\prime}\big(L + s(\xi - L)\big) \mathrm{d} s$ shows that $\mathfrak{a}_{\text{op}} \in C^{1}$ and $\mathfrak{a}_{\text{op}} > 0$ on a sufficiently short interval. The transformation
\begin{equation}\label{OutsidePressure-AngularTrans}
\eta = 1 - \mathfrak{a}_{\text{op}}(\xi) y
\end{equation}
maps $\mathcal{R}_{\text{o,l}} = \{(\xi, y) : L < \xi < L + l,\ 0 < y < \xi - L \}$
onto $\mathfrak{D}_{\text{e,l}}^{+}$. It extends as a nondegenerate $C^{1}$ coordinate transformation to the vertex. The boundaries $y = 0$ and $y = \xi - L$ correspond to $\eta = 1$ and $\eta = \chi(\xi)$, respectively.
	
Write $Y^{+}(\xi, 1 - \mathfrak{a}_{\text{op}}(\xi)y) = \mathfrak{H}(\xi) + w(\xi, y)$. The transformed equation is
\begin{equation}\label{OutsidePressure-transformedEqs}
\partial_{\xi} w - \frac{\mathscr{A}(1 - \mathfrak{a}_{\text{op}}(\xi)y, \mathfrak{H} + w) + \mathfrak{a}_{\text{op}}(\xi) y I_{5}}{\mathfrak{a}_{\text{op}}(t)} \partial_{y} w = \mathscr{F}(1 - \mathfrak{a}_{\text{op}}(\xi)y, \mathfrak{H} + w) - \mathfrak{H}^{\prime}(\xi).
\end{equation}
For any $\mathfrak{v} \in C^{1}(\overline{\mathcal{R}_{\text{o,l}}}; \mathbb{R}^{5})$, with $\mathfrak{v}(L, 0) = 0$, define
\begin{equation*}
(\mathcal{P}_{\text{op}} \mathfrak{v})(\xi, y) \doteq \mathfrak{v}(\xi, y) - \mathfrak{v}(\xi, \xi - L), \quad  \mathcal{E}_{\text{op}}[\mathfrak{v}](\xi, y) \doteq \mathfrak{H}(\xi) + (\mathcal{P}_{\text{op}} \mathfrak{v})(\xi, y).
\end{equation*}
It follows by definition that $\mathcal{E}_{\text{op}}[\mathfrak{v}](\xi, \xi) = \mathfrak{H}(\xi)$. Consider
\begin{equation}\label{OutsidePressure-FunctionalEqs}
\partial_{\xi} w + \mathcal{B}_{\text{op}}[w] \partial_{y} w = \mathcal{G}_{\text{op}}[w],
\end{equation}
where
\begin{equation}\label{OutsidePressure-FunctionalCoeff}
\begin{aligned}
\mathcal{B}_{\text{op}}[\mathfrak{v}](\xi, y) &= - \frac{\mathscr{A}(1 - \mathfrak{a}_{\text{op}}(\xi)y, \mathcal{E}_{\text{op}}[\mathfrak{v}](\xi, y)) + \mathfrak{a}_{\text{op}}(\xi)yI_{5}}{\mathfrak{a}_{\text{op}}(\xi)},\\
\mathcal{G}_{\text{op}}[\mathfrak{v}](\xi, y) &= \mathscr{F}\big(1 - \mathfrak{a}_{\text{op}}(\xi)y, \mathcal{E}_{\text{op}}[\mathfrak{v}](\xi, y)\big) - \mathfrak{H}^{\prime}(\xi).
\end{aligned}
\end{equation}
We prescribe
\begin{equation}\label{OutsidePressure-FrontProj}
\ell_{i}(B) w(\xi, \xi - L) = 0 \quad (i = +, S, Z, r)
\end{equation}
along $y = \xi - L$, and
\begin{equation}\label{OutsidePressure-UpperCond}
\mathbf{e}_{p}^{\top} w(\xi, 0) = p_{a}(\xi) - \mathfrak{H}_{p}(\xi)
\end{equation}
on $y = 0$, where $\ell_{i}(B)$ denote the fixed left eigenvectors at the lip state.

The present formulation retains the characteristic nature of $y = \xi - L$ for every such $\mathfrak{v}$. After the auxiliary problem has been solved, we recover the full trace $w(\xi, \xi - L) = 0$.

\textbf{Step 2}. We now verify that the above functional system \eqref{OutsidePressure-FunctionalEqs} satisfies the conditions on the corresponding coefficients and characteristic directions in the Li–Yu \cite{Li-Yu1985}. Choose a compact admissible neighborhood $\mathcal{K}_{\text{op}}$ of $\mathfrak{H}(L)$. Fix $\mathfrak{v} \in C^{1}(\overline{\mathcal{R}_{\text{o,l}}}; \mathbb{R}^{5})$ with $\mathfrak{v}(L, 0) = 0$ and $\norm{(\partial_{\xi}\mathfrak{v}, \partial_{y} \mathfrak{v})}_{L^{\infty}} \leq K$. In view of
\begin{equation*}
\big|\mathcal{E}_{\text{op}}[\mathfrak{v}](\xi, y) - \mathfrak{H}(L)\big| \leq l \big(\norm{\mathfrak{H}^{\prime}}_{L^{\infty}} + K\big),
\end{equation*}
all states $\mathcal{E}_{\text{op}}[\mathfrak{v}]$ lie in $\mathcal{K}_{\text{op}}$ provided $l$ is sufficiently small. The coefficients and their derivatives up to order two are therefore uniformly bounded, and the characteristic frame and its inverse are uniformly bounded as well.
	
For $0 < h \leq l$, set $\mathcal{R}_{\text{o,h}} \doteq \{(\xi, y) : L \leq \xi \leq L + h, 0 \leq y \leq \xi - L\}$. Noting the definition of $\mathcal{P}_{\text{op}}$, we conclude that $\mathcal{P}_{\text{op}}\big|_{\mathcal{R}_{\text{o,h}}}$ depend only on $\mathfrak{v}\big|_{\mathcal{R}_{\text{o,h}}}$. Furthermore, we obtain
\begin{equation*}
\norm{\mathcal{P}_{\text{op}} \mathfrak{v} - \mathcal{P}_{\text{op}} \widetilde{\mathfrak{v}}}_{L^{\infty}(\mathcal{R}_{\text{o,h}})} \leq 2 \norm{ \mathfrak{v} - \widetilde{\mathfrak{v}}}_{L^{\infty}(\mathcal{R}_{\text{o,h}})},
\end{equation*}
as well as
\begin{equation*}
\begin{aligned}
\partial_{\xi}(\mathcal{P}_{\text{op}} \mathfrak{v}) &= \partial_{\xi} \mathfrak{v}(\xi, y) - \partial_{\xi} \mathfrak{v}(\xi, \xi - L) - \partial{y} \mathfrak{v}(\xi, \xi - L),\\
\partial_{y}(\mathcal{P}_{\text{op}} \mathfrak{v}) &= \partial_{y} \mathfrak{v}(\xi, y).
\end{aligned}
\end{equation*}
Consequently, its $C^{1}$ bounds and derivative continuity moduli are controlled by those of $\mathfrak{v}$. Combining these estimates with the coefficient regularity and the prescribed regularity of $\mathfrak{a}_{\text{op}}$ and $\mathfrak{H}$, one verifies the coefficient bounds and continuity requirements of \cite[Section 6 (Chapter 2)]{Li-Yu1985}.

Direct calculation yields the eigenvalues of $\mathcal{B}_{\text{op}}[\mathfrak{v}]$ as
\begin{equation*}
\nu_{i}[\mathfrak{v}](\xi, \eta) = -\frac{\lambda_{i} (1 - \mathfrak{a}_{\text{op}}(\xi)y, \mathcal{E}_{\text{op}}[\mathfrak{v}]) + \mathfrak{a}_{\text{op}}^{\prime}(\xi)y}{\mathfrak{a}_{\text{op}}(\xi)}, \quad i = +, -, S, Z, r.
\end{equation*}
Specifically,
\begin{equation}\label{OutsidePressure-leftCharSpeeds}
\nu_{+}[\mathfrak{v}] < 0, \quad \nu_{S}[\mathfrak{v}] = \nu_{Z}[\mathfrak{v}] = \nu_{r}[\mathfrak{v}] = 0
\end{equation}
holds on $y = 0$. On $y = \xi - L$, the identity $\mathcal{E}_{\text{op}}[\mathfrak{v}] = \mathfrak{H}$, together with \eqref{OutsidePressureside-Problem}, gives
\begin{equation}\label{pressure-right-characteristic-speed}
\nu_{-}[\mathfrak{v}](\xi, \xi - L) = \frac{ - \lambda_{-}(\chi(\xi), \mathfrak{H}(\xi)) - (\xi - L) \mathfrak{a}_{\text{op}}^{\prime}(\xi) }{\mathfrak{a}_{\text{op}}(\xi)} = \frac{\mathfrak{b}_{\text{op}}^{\prime}(\xi) - (\xi - L) \mathfrak{a}_{\text{op}}^{\prime}(\xi)}{\mathfrak{a}_{\text{op}}(\xi)} = 1.
\end{equation}
Thus the characteristic inequalities hold with boundary slopes $0$ and $1$ (See \cite[Chapter 2 (6.19) and (6.21)]{Li-Yu1985}).

\textbf{Step 3}. Introduce the fixed vertex characteristic variables
\begin{equation*}
\mathfrak{z}_{\text{op}} \doteq \mathfrak{L}_{B} w, \quad \mathfrak{L}_{B} \doteq \begin{pmatrix}
\ell_{+}(B), & \ell_{S}(B), & \ell_{Z}(B), &\ell_{r}(B), &\ell_{-}(B)
\end{pmatrix}^{\top}.
\end{equation*}
Condition (\ref{OutsidePressure-FrontProj}) is rewritten as $\mathfrak{z}_{j}(\xi, \xi - L) = 0,\ j = 1,\ldots,4$. Applying the pressure normalization to the acoustic eigenvectors leads to $w_{p} = \mathfrak{z}_{1} + \mathfrak{z}_{5}$. Hence \eqref{OutsidePressure-UpperCond} is equivalent to $\mathfrak{z}_{5}(\xi, 0) = p_{a}(\xi) - \mathfrak{H}_{p}(\xi) - \mathfrak{z}_{1}(\xi, 0)$. By virtue of \eqref{OutsidePressure-ValueCompatibility}, these vertex conditions uniquely determine $\mathfrak{z}(L, 0) = 0$.
	
The associated characterizing matrix is
\begin{equation*}
\mathcal{H}_{\text{op}} = \begin{pmatrix}
0  & 0 & 0 & 0 & 0\\
0  & 0 & 0 & 0 & 0\\
0  & 0 & 0 & 0 & 0\\
0  & 0 & 0 & 0 & 0\\
-1 & 0 & 0 & 0 & 0
\end{pmatrix}.
\end{equation*}
For $ D_{\epsilon} = \operatorname{diag}\{1,1,1,1,\epsilon\} \ (\epsilon > 0)$, we have
\begin{equation*}
\norm{D_{\epsilon} \mathcal{H}_{\text{op}} D_{\epsilon}^{-1}}_{L^{\infty}} = \epsilon.
\end{equation*}
Therefore,
\begin{equation}\label{OutsidePressure-MinCharNumb}
|\mathcal{H}_{\text{op}}|_{\min} = 0 < 1.
\end{equation}
All hypotheses of \cite[Theorem 6.1 (Chapter 2)]{Li-Yu1985} are satisfied. It follows that, for sufficiently small $l > 0$, the auxiliary problem admits a unique solution $ w \in C^{1}(\overline{\mathcal{R}_{\text{o,l}}}; \mathbb{R}^{5})$.

\textbf{Step 4}. Let $\mathfrak{q}_{\text{op}}(\xi) = w(\xi, \xi - L)$. Using \eqref{OutsidePressure-FrontProj} and the duality of the vertex eigenvectors derives $ \mathfrak{q}_{\text{op}}(\xi) = \mathfrak{c}_{\text{op}}(\xi) R_{-}(B)$ for some $\mathfrak{c}_{\text{op}} \in C^{1}([0, l])$. At $y = \xi - L$, the vector $\ell_{-}^{c}(\xi)$ is a left eigenvector of $\mathcal{B}_{\text{op}}[w]$ with eigenvalue $1$. Taking the boundary trace of \eqref{OutsidePressure-FunctionalEqs} therefore deduces
\begin{equation*}
\ell_{-}^{c} \mathfrak{q}_{\text{op}}^{\prime} = \ell_{-}^{c}(\partial_{\xi} w + \partial_{y}w)\big|_{y = \xi - L} = \ell_{-}^{c}(\mathscr{F}^{c} - \mathfrak{H}^{\prime}) = 0,
\end{equation*}
where the last equality follows from \eqref{OutsidePressureside-Problem}. Consequently, $\mathfrak{c}_{\text{op}}^{\prime}(\xi) \ell_{-}^{c}(\xi) R_{-}(B) = 0$. Since $\ell_{-}^{c}(L) R_{-}(B) = 1$, the second factor remains nonzero on a shorter interval. The vertex value $\mathfrak{q}_{\text{op}}(L) = 0$ then yields $\mathfrak{c}_{\text{op}} = 0$, which indicates $w(\xi, \xi - L) = 0$.
	
It follows that $\mathcal{P}_{\text{op}}w = w$, and the auxiliary equation is precisely \eqref{OutsidePressure-transformedEqs}. Returning through \eqref{OutsidePressure-AngularTrans}, we arrive at a solution of \eqref{OutsidePressureside-Problem} with its full characteristic trace. Continuity at the vertex allows $l$  to be reduced while preserving the admissibility of the solution.

Finally, any $C^{1}$ solution of \eqref{OutsidePressureside-Problem} has $w(\xi, \xi - L) = 0$ and therefore solves the auxiliary problem. Uniqueness is guaranteed by \cite[Theorem 6.1 (Chapter 2)]{Li-Yu1985}. This completes the proof.
\end{proof}

Based on the conclusions of Lemmas \ref{Lem-OutsideCau-ContinuationFront} and \ref{Lem-OutsidePressure-Existence}, we now proceed to establish the local existence of a continuous and piecewise $C^{1}$ solution outside the nozzle.

\begin{theorem}\label{Thm-PhysicalJet}
Under the assumptions of Lemma \ref{Lem-OutsideCau-ContinuationFront}, let $p_{a} \in C^{1}([L, L + L_{\mathfrak{g}}])$ be positive and satisfy $p_{a}(L) = \textbf{e}_{p}^{\top} Y_{\text{e}}(1)$. Then, for some $l \in (0, L_{\mathfrak{g}}]$, the free boundary problem admits a continuous and piecewise $C^{1}$ solution $U(x, r)$ in $\overline{\Omega_{l}(g)}$
with exit state $U_e$, a single incoming acoustic interface $r = \chi_{\mathrm{phys}}(x)$, and a free boundary $g \in C^{2}([L, L + l])$ satisfying
\begin{equation*}
g(L) = f(L), \quad p(x, g(x)) = p_{a}(x), \quad g^{\prime}(x) = \frac{v(x, g(x))}{u(x, g(x))}.
\end{equation*}
The pair $(U, g)$ is locally unique among admissible solutions of this regularity and interface structure that agree with $U_{\text{in}}$ on $0 \leq r \leq R_{0} \eta_{g}$. Its mass coordinate representation satisfies the jump relations of Proposition \ref{Prop-FirstDerivJumpRela}.
\end{theorem}

\begin{proof}
The proof is divided into the following three steps.

\textbf{Step 1}. To begin with, the solution is constructed in mass coordinates. Lemma \ref{Lem-OutsideCau-ContinuationFront} provides a continuous interior solution $Y_{\text{in}}$, a solution $Y^{0}$ near the nozzle exit, and the characteristic interface $\eta = \chi(\xi)$, with trace $\mathfrak{H}(\xi) = Y^{0}(\xi, \chi(\xi))$. The pressure compatibility condition $p_{a}(L) = \mathbf{e}_{p}^{\top} Y_{\text{e}}(1)$ allows us to apply Lemma \ref{Lem-OutsidePressure-Existence}, which yields a solution $Y^{+}$ near the free jet end such that
\begin{equation*}
Y^{+}(\xi, \chi(\xi)) = \mathfrak{H}(\xi), \quad
\mathbf{e}_{p}^{\top} Y^{+}(\xi, 1) = p_{a}(\xi).
\end{equation*}
	
Choose a common existence interval $[L, L + l]$, short enough to guarantee that the fixed open overlap about $\eta = \eta_{g}$ lies strictly below $\chi(\xi)$. Define
\begin{equation}\label{Physical-jetassembly}
Y(\xi, \eta) = \begin{cases}
Y_{\text{in}}(\xi, \eta), & (\xi, \eta) \in \mathfrak{D}_{\text{core}},\\
Y^{0}(\xi, \eta), & (\xi, \eta) \in \mathfrak{D}_{\text{mid}},\\
Y^{+}(\xi, \eta), & (\xi, \eta) \in \mathfrak{D}_{\text{press}},
\end{cases}
\end{equation}
where $\mathfrak{D}_{\text{core}} \doteq \{(\xi, \eta) : L \leq \xi \leq L + l,\ 0 \leq \eta \leq \eta_{g}\},\ \mathfrak{D}_{\text{mid}} \doteq \{(\xi, \eta) : L \leq \xi \leq L + l,\ \eta_{g} \leq \eta \leq \chi(\xi)\},\ \mathfrak{D}_{\text{press}} \doteq \{(\xi, \eta) : L \leq \xi \leq L + l,\ \chi(\xi) \leq \eta \leq 1\}$. Since $Y^{0} = Y_{\text{in}}$ on the open overlap, the artificial join $C^{1}$. The common trace $\mathfrak{H}$ ensures the characteristic join remains continuous. Thus $Y$ is continuous and piecewise $C^{1}$, satisfies the governing equations in each open region, and possesses the prescribed exit and pressure traces.

\textbf{Step 2}. We next demonstrate that the radius constraint is indeed satisfied. Recalling the radius equation derives $\partial_{\xi}r^{\pm} = \tan \theta^{\pm}$. Combining it with the angle is continuous across the interface deduces $\llbracket \partial_{\xi} r \rrbracket = 0$. Differentiating the common radius trace along $\eta = \chi(\xi)$, we obtain $\llbracket \partial_{\xi} r \rrbracket + \chi^{\prime} \llbracket \partial_{\eta} r \rrbracket = 0$. Noting $\chi'=\lambda_-^c<0$, it follows that
\begin{equation}\label{Physical-jetradiusmatching}
\llbracket \partial_{\eta} r \rrbracket = 0.
\end{equation}
In conjunction with the open overlap equality, these identities show that the assembled radius is $C^{1}$.
	
From Lemma \ref{Lem-OutsideCau-ContinuationFront}, the states in $\mathfrak{D}_{\text{core}}$ and $\mathfrak{D}_{\text{mid}}$ satisfy
\begin{equation}\label{Physical-JetRadiusConst}
r \partial_{\eta} r = \frac{2M \eta}{\rho u}.
\end{equation}
In the region $\mathfrak{D}_{\text{press}}$, define
\begin{equation*}
\mathfrak{D}_{\text{o,r}} \doteq r \partial_{\eta} r - \frac{2M \eta}{\rho u}.
\end{equation*}
It follows from the continuity of state and \eqref{Physical-jetradiusmatching} that the interface trace of $\mathfrak{D}_{\text{o,r}}$ vanishes. Consequently, the $C^1$ constraint propagation result of Lemma \ref{Lem-RadiusCon} gives the integral form of
\begin{equation}\label{Physical-jetdefectequation}
\partial_\xi \mathfrak{D}_{\text{o,r}} = \frac{\tan \theta}{r} \mathfrak{D}_{\text{o,r}}.
\end{equation}
For arbitrary $P_{\text{pr}} = (\xi, \eta) \in \mathfrak{D}_{\text{press}}$, the strict monotonicity of $\chi(\xi)$ determines a unique entry point $P_{\text{ext}} = (\xi_{\mathrm{ent}}(\eta), \eta) \in \Gamma$. Integrating \eqref{Physical-jetdefectequation} along the segment $\overline{P_{\text{ext}} P_{\text{pr}}}$ from $\xi_{\text{ent}}$ to $\xi$ leads to
\begin{equation*}
\mathfrak{D}_{\text{o,r}}(\xi, \eta) = \mathfrak{D}_{\text{o,r}}(\xi_{\mathrm{ent}}(\eta), \eta) \exp\Bigg(\int_{\xi_{\mathrm{ent}}(\eta)}^{\xi} \frac{\tan \theta(s, \eta)}{r(s, \eta)} \mathrm{d}s \Bigg) = 0.
\end{equation*}
The identity extends to the pressure boundary by continuity, and hence \eqref{Physical-JetRadiusConst} holds throughout the assembled strip.

\textbf{Step 3}. As a finial step, the existence and uniqueness of the solution in the original physical coordinate is established. The exact inner solution gives $r(\xi, 0) = 0$. Using this and integrating \eqref{Physical-JetRadiusConst}, we find
\begin{equation}\label{Physical-JetRadiusIntegral}
r(\xi, \eta)^{2} = 4M \int_{0}^{\eta} \frac{s}{\rho(\xi, s) u(\xi, s)} \mathrm{d}s.
\end{equation}
Moreover, the uniform admissibility bounds imply
\begin{equation}\label{Physical-JetMapBound}
c_{r} \eta \leq r(\xi, \eta) \leq C_{r} \eta, \quad 0 < c_{1} \leq \partial_{\eta}r(\xi, \eta) \leq C_{1}
\end{equation}
for $\eta > 0$, with positive constants $c_{r}, C_{r}$. In addition, since $r = R_{0} \eta$ near the axis, the same nondegeneracy is also valid there.

Set $\mathcal{Q}_{\text{o,l}} \doteq (L, L + l) \times (0, 1),\ g(x) \doteq r(x, 1)$. Then the map
\begin{equation}\label{Physical-JetCoordinatemap}
\Phi_{\text{op}} : \overline{\mathcal{Q}_{\text{o,l}}} \longrightarrow \overline{\Omega_{l}(g)}, \quad \Phi_{\text{op}}(\xi, \eta) = (\xi, r(\xi, \eta)),
\end{equation}
is bijective and belongs to $C^{1}$, with its inverse also being $C^{1}$. Indeed, strict monotonicity in $\eta$ ensures bijectivity on each section, while $\partial_{r} \eta = 1/\partial_{\eta} r,\ \partial_{x} \eta = - \partial_{\xi} r/\partial_{\eta} r$ and \eqref{Physical-JetMapBound} furnish the inverse regularity. By employing the state equation \eqref{StateEqs} and the Bernoulli relation, one recovers the physical state from $Y$ and then composes it with $\Phi_{\text{op}}^{-1}$. The resulting $U$ is continuous, locally Lipschitz, and of class piecewise $C^{1}$. Accordingly, the characteristic interface becomes
\begin{equation}\label{Physical-JetInterface}
\Gamma_{\mathrm{phys}} \doteq \{(x, \chi_{\mathrm{phys}}(x)) : L \leq x \leq L + l\}, \quad \chi_{\mathrm{phys}}(x) \doteq r(x, \chi(x)).
\end{equation}
Besides, it satisfies
\begin{equation*}
\chi_{\mathrm{phys}}(L) = f(L),\quad \chi_{\mathrm{phys}}(x) < g(x) \ (x > L) \quad \text{and} \quad \chi_{\mathrm{phys}}^{\prime} = \big(\partial_{\xi} r + \lambda_{-} \partial_{\eta} r\big)\big|_{\eta = \chi(\xi)},
\end{equation*}
which is the physical negative acoustic characteristic slope.
	
On the free boundary,
\begin{equation*}
p(x, g(x)) = p_{a}(x), \quad g^{\prime}(x) = \partial_{\xi} r(x, 1) = \tan \theta(x, 1) = \frac{v(x, g(x))}{u(x, g(x))}.
\end{equation*}
In view of $\theta \in C^{1}(\mathfrak{D}_{\text{press}})$, the above relation yields $g \in C^{2}$. Noting the relations $g(L) = f(L),\ g^{\prime}(L) = f^{\prime}(L)$ obtained from the exit radius and angle, together with $U = U_{\text{in}}$ on $0 \leq r \leq R_{0} \eta_{g}$ provided by the exact inner solution, we see that Proposition \ref{Prop-FirstDerivJumpRela} applies and yields the stated jump relations.
	
Finally, any competing physical solution in the stated class induces, through the same mass normalization, a solution of the mass coordinate problem. Lemma \ref{Lem-OutsideCau-ContinuationFront} determines the region $\mathfrak{D}_{\text{mid}}$ and the incoming interface $\eta = \chi(\xi)$, while Lemma \ref{Lem-OutsidePressure-Existence} identifies the solution in the region $\mathfrak{D}_{\text{press}}$. Therefore the inverse radius functions coincide, and so do the physical states and free boundaries, which yields local uniqueness. This completes the proof.
\end{proof}

By construction, $Y^{0}$ is also defined in $\mathfrak{D}_{\text{press}}$, where the pressure side solution $Y^{+}$ is constructed. What, then, is the difference between $Y^{0}$ and $Y^{+}$? The following lemma compares the two solutions in this region.

\begin{lemma}\label{Lem-PressureStability}
Let $Y^{0}$ and $Y^{+}$ be the solutions constructed in Lemmas \ref{Lem-OutsideCau-ContinuationFront} and \ref{Lem-OutsidePressure-Existence}, respectively, and fix a common existence length $l_{*} > 0$ on which the admissibility margins and $C^{1}$ bounds obtained there hold uniformly. Then, for every $0 < l \leq l_{*}$,
\begin{equation}\label{Pressure-Stab}
\norm{Y^{+} - Y^{0}}_{C^{0}(\mathfrak{D}_{\text{press}})} \leq Cl \norm{p_{a}^{\prime} - \partial_{\xi} p^{0}(\cdot, 1)}_{C^{0}([L, L + l])},
\end{equation}	
where $C > 0$ depends only on the fixed data, these uniform bounds, and $l_{*}$, but is independent of $l$.
\end{lemma}

\begin{proof}
Set
\begin{equation*}
W_{\text{dif}}(\xi, \eta) = Y^{+}(\xi, \eta) - Y^{0}(\xi, \eta), \quad d_{\text{dif}}(\xi) = p_{a}(\xi) - p^{0}(\xi, 1).
\end{equation*}
Utilizing both the common interface trace and the pressure boundary condition, we arrive at
\begin{equation}\label{Pressure-StabilityBoundaryData}
W_{\text{dif}}(\xi, \chi(\xi)) = 0, \quad \textbf{e}_{p}^{\top} W_{\text{dif}}(\xi, 1) = d_{\text{dif}}(\xi).
\end{equation}
Subtracting the governing equations for $Y^{+}$ and $Y^{0}$, we obtain
\begin{equation}\label{Pressure-StabilityDiffEqs}
\partial_{\xi} W_{\text{dif}} + A_{\text{dif}} \partial_{\eta} W_{\text{dif}} = B_{\text{dif}} W_{\text{dif}},
\end{equation}
where
\begin{equation*}
A_{\text{dif}} \doteq \mathscr A(\eta, Y^{+}), \quad B_{\text{dif}}v = \int_{0}^{1} \Big\{\partial_{Y} \mathscr{F}(\eta, Y^{0} + sW_{\text{dif}})v - \partial_{Y} \mathscr{A}(\eta, Y^{0} + sW_{\text{dif}})[v] \partial_{\eta}Y^{0} \Big\} \mathrm{d} s.
\end{equation*}
The local state neighborhood may be chosen in such a way that the segments in this formula remain in the coefficient domain. The assumed bounds imply $\norm{B_{\text{dif}}}_{L^{\infty}} \leq C$.
	
Let $\mathsf{L}_{\text{dif}}, \mathsf{R}_{\text{dif}} = \mathsf{L}_{\text{dif}}^{-1}$ be the characteristic matrices of $A_{\text{dif}}$, and put $Z^{\text{dif}} \doteq \mathsf{L}_{\text{dif}} W_{\text{dif}}$. Then
\begin{equation}\label{Pressure-stabilitycharEqs}
(\partial_{\xi} + \lambda_{i} \partial_{\eta}) Z_{i}^{\text{dif}} = (\mathsf{C}_{\text{dif}} Z^{\text{dif}})_{i},
\end{equation}
where
\begin{equation*}
\mathsf{C}_{\text{dif}} \doteq \big(\partial_{\xi} \mathsf{L}_{\text{dif}} + \boldsymbol{\Lambda} \partial_{\eta} \mathsf{L}_{\text{dif}} + \mathsf{L}_{\text{dif}} B_{\text{dif}}\big) \mathsf{R}_{\text{dif}}, \quad \boldsymbol{\Lambda} = \operatorname{diag}\{\lambda_{1}, \lambda_{2}, \cdots, \lambda_{5}\}.
\end{equation*}
Combining the coefficient regularity and the $C^{1}$ bounds for the two solutions yields
\begin{equation}\label{Pressure-StabilityCoeffBound}
\norm{\mathsf{C}_{\text{dif}}}_{L^{\infty}} \leq C.
\end{equation}
Moreover, the uniform invertibility of the frame produces
\begin{equation}\label{Pressure-stabilityFrameEqui}
C^{-1} |W_{\text{dif}}| \leq |Z^{\text{dif}}| \leq C|W_{\text{dif}}|.
\end{equation}
	
The interface $\eta = \chi(\xi)$ is characterized by $Z^{\text{dif}} = 0$. Meanwhile, on the pressure boundary $\eta = 1$, the pressure normalization of the acoustic eigenvectors provides
\begin{equation}\label{Pressure-StabilityReflection}
Z_{-}^{\text{dif}}(\xi, 1) + Z_{+}^{\text{dif}}(\xi, 1) = d_{\text{dif}}(\xi).
\end{equation}
Define
\begin{equation*}
M_{\text{dif}}(t) \doteq \sup_{\substack{L \leq \xi \leq t\\ \chi(\xi) \leq \eta \leq 1}} |Z^{\text{dif}}(\xi, \eta)|, \quad D_{\text{dif}}(t) \doteq \sup_{L \leq \xi \leq t} |d_{\text{dif}}(\xi)|.
\end{equation*}
As the backward $C_{+}$ and $C_{0}$ characteristics from any point in $\mathfrak{D}_{\text{press}}$ meet the interface $\eta = \chi(\xi)$, integration of \eqref{Pressure-stabilitycharEqs} from the interface footpoints gives
\begin{equation}\label{Pressure-StabilityOutgoingEst}
|Z_{i}^{\text{dif}}(\xi, \eta)| \leq C \int_{L}^{\xi} M_{\text{dif}}(s) \mathrm{d} s \quad (i = +, S, Z, r).
\end{equation}
However, for any point in $\mathfrak{D}_{\text{press}}$, its $C_{-}$ characteristic must intersect the pressure boundary $\eta = 1$, unless the point lies on the interface $\eta = \chi(\xi)$. Regarding the estimate of the $C_{-}$ characteristics, we first integrate \eqref{Pressure-stabilitycharEqs}, and subsequently substitute its integral formula via the boundary footpoint relation \eqref{Pressure-StabilityReflection}. Since the two characteristic integration intervals are disjoint and both are contained in $[L, \xi]$, we get
\begin{equation}\label{Pressure-stabilityIncomingEst}
|Z_{-}^{\text{dif}}(\xi, \eta)| \leq D_{\text{dif}}(\xi) + C \int_{L}^{\xi} M_{\text{dif}}(s) \mathrm{d} s.
\end{equation}
Furthermore, by continuity, the above estimates can be extended to the corner poin $B$. Taking the supremum in \eqref{Pressure-StabilityOutgoingEst} and \eqref{Pressure-stabilityIncomingEst} derives
\begin{equation*}
M_{\text{dif}}(t) \leq D_{\text{dif}}(t) + C \int_{L}^{t} M_{\text{dif}}(s) \mathrm{d} s.
\end{equation*}
Since $D_{\text{dif}}$ is nondecreasing, Gronwall's inequality and \eqref{Pressure-stabilityFrameEqui} imply
\begin{equation}\label{Pressure-stabilityValueBound}
\norm{W_{\text{dif}}}_{C^{0}(\mathfrak{D}_{\text{press}})}\leq C \exp\Big(Cl\Big) \norm{d_{\text{dif}}}_{C^{0}([L, L + l])}.
\end{equation}
	
Finally, noting $d_{\text{dif}}(L) = 0$, we infer
\begin{equation*}
d_{\text{dif}}(\xi) = \int_{L}^{\xi} \big( p_{a}^{\prime}(s) - \partial_{\xi} p^{0}(s, 1)\big) \mathrm{d} s.
\end{equation*}
It follows that
\begin{equation*}
\norm{d_{\text{dif}}}_{C^{0}([L, L + l])} \leq l \norm{p_{a}^{\prime} - \partial_{\xi} p^{0}(\cdot, 1)}_{C^{0}([L, L + l])}.
\end{equation*}
Combining this estimate with \eqref{Pressure-stabilityValueBound}, and using $l \leq l_{*}$, proves \eqref{Pressure-Stab}.
\end{proof}

\begin{remark}
The preceding estimate \eqref{Pressure-Stab} shows that the state difference across the interface $\eta = \chi(\xi)$ can be diminished by shortening the local solution outside the nozzle. Nevertheless, Proposition \ref{Prop-FirstDerivJumpRela}  indicates that, since $\mathfrak{a}(L) = \big(\Sigma_{1} - p_{a}^{\prime}(L)\big)/\lambda_{-}(B)$ is independent of the local length $l$,  the derivative at the exit still undergoes a jump however short the length is made. This precisely reflects the mathematical phenomenon of a continuous state while its gradient may possess a finite discontinuity.
\end{remark}

\section{Evolution of the weak discontinuity}
In this section, we study the amplitude $\mathfrak{a}$ of the weak discontinuity constructed in Section 5. We derive its Riccati equation along $\Gamma$ and show that, for a cylindrical nozzle, $\mathfrak{a}$ blows up when $\Gamma$ first reaches the symmetry axis, provided that the jet can be continued up to that point.

\begin{lemma}\label{Lem-ProjectedDerivativeTraces}
Let $Y^{0}$ and $Y^{+}$ be the sector solutions used in Theorem \ref{Thm-localexist-outnozzle}. Along $\Gamma$, set
\begin{equation*}
P_{\text{wd}}^{\nu}(\xi) = \partial_{\eta} Y^{\nu}(\xi, \chi(\xi)), \quad \ell^{\text{c}}(\xi) = \ell_{-}(\chi(\xi), Y^{\text{c}}(\xi)), \quad \zeta_{\text{wd}}^{\nu} = \ell^{\text{c}} P_{\text{wd}}^{\nu}, \quad \nu \in \{0, +\}.
\end{equation*}
Then $\zeta_{\text{wd}}^{\nu}$ is $C^{1}$ on every compact interface segment of positive radius and satisfies
\begin{equation}\label{Projected-TraceDerivative}
\frac{\mathrm{d} \zeta_{\text{wd}}^{\nu}}{\mathrm{d} \xi} = (\ell^{\text{c}})^{\prime} P_{\text{wd}}^{\nu} + \ell^{\text{c}} \big\{\partial_{\eta} \mathscr{F} + \partial_{Y} \mathscr{F} P_{\text{wd}}^{\nu} - \partial_{\eta} \mathscr{A} P_{\text{wd}}^{\nu} - \partial_{Y} \mathscr{A}[P_{\text{wd}}^{\nu}]P_{\text{wd}}^{\nu}\big\}.
\end{equation}
All coefficients here are evaluated at $(\chi(\xi), Y^{\text{c}}(\xi))$. Consequently, $\mathfrak{a} = \zeta^{+} - \zeta^{0}$ is $C^{1}$ along the interface $\eta = \chi(\xi)$.
\end{lemma}

\begin{proof}
Since the common state $Y^{\text{c}}$ is $C^{1}$ along $\Gamma$, it follows that $\ell^{\text{c}}$ is $C^{1}$ as well. What remains is to establish the identity for the projected derivative traces. To simplify notation, for any fixed sector, we denote
\begin{equation*}
Y = Y^{\nu}, \quad P_{\text{wd}} = \partial_{\eta}Y, \quad \lambda = \lambda_{-}(\eta, Y), \quad \zeta_{\text{wd}} = \ell_{-}(\eta, Y)P_{\text{wd}}.
\end{equation*}
Differentiating the governing system for $Y$ with respect to $\eta$ in the sense of distributions gives
\begin{equation*}
\partial_{\xi} P_{\text{wd}} + \partial_{\eta}(\mathscr{A} P_{\text{wd}}) = \partial_{\eta} \mathscr{F} + \partial_{Y} \mathscr{F} P_{\text{wd}}.
\end{equation*}
Using $\ell_{-} \mathscr{A} = \lambda \ell_{-}$ and the product rule, we obtain $(\partial_{\xi} + \lambda \partial_{\eta}) \zeta_{\text{wd}} = \mathcal{T}_{\text{wd}}$ in the sense of distributions, where
\begin{equation*}
\mathcal{T}_{\text{wd}} = \ell_{-} \big\{\partial_{\eta} \mathscr{F} + \partial_{Y} \mathscr{F} P_{\text{wd}} - \partial_{\eta} \mathscr{A} P_{\text{wd}} - \partial_{Y} \mathscr{A}[P_{\text{wd}}]P_{\text{wd}}\big\} + \big(\partial_{\xi} \ell_{-} + \lambda \partial_{\eta} \ell_{-}\big) P_{\text{wd}}.
\end{equation*}
The derivatives of $\ell_{-}$ here are total derivatives within the sector. In particular, $\mathcal{T}_{\text{wd}}$ involves only first derivatives of $Y$ and is continuous up to $\Gamma$. The characteristic integration argument of Lemma \ref{Lem-Bound-FirstDeriv-Est} therefore yields
\begin{equation}\label{Interior-ProjectedTrace}
\zeta_{\text{wd}}(\xi_{2}, \gamma^{\text{wd}}(\xi_{2})) - \zeta_{\text{wd}}(\xi_{1}, \gamma^{\text{wd}}(\xi_{1})) = \int_{\xi_{1}}^{\xi_{2}} \mathcal{T}_{\text{wd}}(s, \gamma^{\text{wd}}(s)) \mathrm{d} s
\end{equation}
along every incoming characteristic $\gamma^{\text{wd}}$ contained in the open sector.
	
On a compact interface segment of positive radius, fix $L < \xi_{1} < \xi_{2}$. Let $\gamma_{\delta_{\text{w}}}^{\text{wd}}$ be the incoming characteristic starting at
\begin{equation*}
\gamma_{\delta_{\text{w}}}^{\text{wd}}(\xi_{1}) = \chi(\xi_{1}) \pm \delta_{\text{w}},
\end{equation*}
with its sign determined by the sector. Noting that the sector speed is locally Lipschitz up to $\Gamma$, we find that uniqueness and continuous dependence for the characteristic equation lead to
\begin{equation*}
\sup_{\xi_{1} \leq s \leq \xi_{2}} |\gamma_{\delta_{\text{w}}}^{\text{wd}}(s) - \chi(s)| \leq \delta_{\text{w}} \exp\{C (\xi_{2} - \xi_{1})\}.
\end{equation*}
Using the fact that these characteristics remain in the chosen sector for sufficiently small $\delta_{\text{w}}$, together with the continuity of $\zeta_{\text{wd}}$ and $\mathcal{T}_{\text{wd}}$ up to $\Gamma$, we pass to the limit in \eqref{Interior-ProjectedTrace}
\begin{equation*}
\zeta_{\text{wd}}^{\nu}(\xi_{2}) - \zeta_{\text{wd}}^{\nu}(\xi_{1}) = \int_{\xi_{1}}^{\xi_{2}} \mathcal{T}_{\text{wd}}^{\nu, \text{c}}(s) \mathrm{d} s.
\end{equation*}
Along $\Gamma$, the characteristic relation derives
\begin{equation*}
\big(\partial_{\xi} \ell_{-}^{\nu} + \lambda \partial_{\eta} \ell_{-}^{\nu}\big)^{\text{c}} = \frac{\mathrm{d} \ell^{\text{c}}}{\mathrm{d} \xi}.
\end{equation*}
Exploiting the identity of the integrand with the right hand side of \eqref{Projected-TraceDerivative} and its resulting continuity, we conclude $\zeta_{\text{wd}}^{\nu} \in C^{1}$. Furthermore, by extending the sector derivatives continuously to the lip, we let $\xi_{1} \downarrow L$, which deduces the corresponding right derivative there.
	
Finally, the established jump relation and normalization imply
\begin{equation*}
\zeta_{\text{wd}}^{+} - \zeta_{\text{wd}}^{0} = \ell^{\text{c}}(P_{\text{wd}}^{+} - P_{\text{wd}}^{0}) = \mathfrak{a} \ell^{\text{c}} R_{-}^{\text{c}} = \mathfrak{a},
\end{equation*}
which indicates that $\mathfrak{a}$ is $C^{1}$ along the interface $\eta = \chi(\xi)$. This completes the proof.
\end{proof}

\begin{lemma}\label{Lem-Riccatiamplitude}
Under the hypotheses and notation of Lemma \ref{Lem-ProjectedDerivativeTraces}, let $\mathfrak{a}$ be the jump amplitude defined in Proposition \ref{Prop-FirstDerivJumpRela}, and set $R^{c}(\xi) = R_{-}(\chi(\xi), Y^{\text{c}}(\xi))$. Then, on every compact positive radius segment of $\Gamma$,
\begin{equation}\label{jump-amplitude-riccati}
\mathfrak{a}^{\prime} + \mathfrak{b}_{1} \mathfrak{a} + \mathfrak{b}_{2} \mathfrak{a}^{2} = 0,
\end{equation}
where
\begin{equation}\label{riccati-quadratic-coefficient}
\begin{aligned}
\mathfrak{b}_{1} \doteq& \ell^{\text{c}}(R^{\text{c}})^{\prime} - \ell^{\text{c}} \partial_{Y} \mathscr{F} R^{\text{c}} + \ell^{\text{c}} \partial_{\eta} \mathscr{A} R^{\text{c}} + \ell^{\text{c}} \partial_{Y} \mathscr{A} [P^{0}] R^{\text{c}} + \ell^{\text{c}} \partial_{Y} \mathscr{A} [R^{\text{c}}] P^{0}, \\
\mathfrak{b}_{2} \doteq& \ell^{\text{c}} \partial_{Y} \mathscr{A} [R^{\text{c}}] R^{\text{c}} = (\nabla_{Y} \lambda_{-})^{\text{c}} \cdot R^{\text{c}}.
\end{aligned}
\end{equation}
All the coefficient matrices above and their derivatives take values at  $(\chi(\xi), Y^{\text{c}}(\xi))$. Additionally, the coefficients $\mathfrak{b}_{1}$ and $\mathfrak{b}_{2}$ are continuous and depend upon $Y^{0}$.
\end{lemma}

\begin{proof}
By Lemma \ref{Lem-ProjectedDerivativeTraces}, the projected traces are differentiable along $\Gamma$. Subtracting their differential identities and using Proposition \ref{Prop-FirstDerivJumpRela} gives
\begin{equation}\label{amplitude-projected-difference}
\begin{aligned}
\mathfrak{a}^{\prime} =& \big(\ell^{\text{c}}(P^{+} - P^{0})\big)^{\prime}\\
=& (\ell^{\text{c}})^{\prime} (P^{+} - P^{0}) + \ell^{\text{c}} \partial_{Y} \mathscr{F} (P^{+} - P^{0}) - \ell^{\text{c}} \partial_{\eta} \mathscr{A} (P^{+} - P^{0}) - \ell^{\text{c}} \big\{\partial_{Y} \mathscr{A}[P^{+}] P^{+} - \partial_{Y} \mathscr{A}[P^{0}] P^{0}\big\}\\
=& \mathfrak{a} (\ell^{\text{c}})^{\prime} R^{\text{c}} + \mathfrak{a} \ell^{\text{c}} \partial_{Y} \mathscr{F} R^{\text{c}} - \mathfrak{a} \ell^{\text{c}} \partial_{\eta} \mathscr{A} R^{\text{c}} - \ell^{\text{c}} \big\{\partial_{Y} \mathscr{A} [P^{+}] P^{+} - \partial_{Y} \mathscr{A} [P^{0}] P^{0}\big\}.
\end{aligned}
\end{equation}
Combining $P^{+} = P^{0} + \mathfrak{a} R^{\text{c}}$ and the  bilinearity yields
\begin{equation}\label{amplitude-quadratic-expansion}
\partial_{Y} \mathscr{A} [P^{+}] P^{+} - \partial_{Y} \mathscr{A} [P^{0}] P^{0} = \mathfrak{a} \partial_{Y} \mathscr{A} [P^{0}] R^{\text{c}} + \mathfrak{a} \partial_{Y} \mathscr{A} [R^{\text{c}}] P^{0} + \mathfrak{a}^{2} \partial_{Y} \mathscr{A} [R^{\text{c}}] R^{\text{c}}.
\end{equation}
Moreover, differentiating $\ell^{\text{c}} R^{\text{c}} = 1$ along the interface gives $(\ell^{\text{c}})^{\prime} R^{\text{c}} = - \ell^{\text{c}} (R^{\text{c}})^{\prime}$. Substitution it and \eqref{amplitude-quadratic-expansion} into \eqref{amplitude-projected-difference} therefore derives
\begin{equation*}
\mathfrak{a}^{\prime} = - \mathfrak{a} \big\{\ell^{\text{c}} (R^{\text{c}})^{\prime} - \ell^{\text{c}} \partial_{Y} \mathscr{F} R^{\text{c}} + \ell^{\text{c}} \partial_{\eta} \mathscr{A} R^{\text{c}} + \ell^{\text{c}} \partial_{Y} \mathscr{A} [P^{0}] R^{\text{c}} + \ell^{\text{c}} \partial_{Y} \mathscr{A} [R^{\text{c}}] P^{0}\big\} - \mathfrak{a}^{2} \ell^{\text{c}} \partial_{Y} \mathscr{A} [R^{\text{c}}] R^{\text{c}},
\end{equation*}
which proves \eqref{jump-amplitude-riccati} with the stated expressions for $\mathfrak{b}_{1}$ and $\mathfrak{b}_{2}$.
	
To identify the quadratic coefficient, differentiate the eigenvalue identity $\mathscr{A} R_{-} = \lambda_{-} R_{-}$ with respect to $Y$ in the direction $R_{-}$, with $\eta$ held fixed
\begin{equation*}
\partial_{Y} \mathscr{A} [R_{-}] R_{-} + \mathscr{A} \partial_{Y} R_{-} [R_{-}] = (\nabla_{Y} \lambda_{-} \cdot R_{-}) R_{-} + \lambda_{-} \partial_{Y} R_{-}[R_{-}].
\end{equation*}
Multiplication by $\ell_{-}$, together with $\ell_{-} \mathscr{A} = \lambda_{-} \ell_{-}$ and $\ell_{-} R_{-} = 1$, deduces
\begin{equation*}
\ell_{-} \partial_{Y} \mathscr{A} [R_{-}] R_{-} = \nabla_{Y} \lambda_{-} \cdot R_{-}.
\end{equation*}
Evaluation on $\Gamma$ proves the second expression in \eqref{riccati-quadratic-coefficient}.
	
Finally, the governing system in $\mathfrak{D}_{\text{mid}}$ shows
\begin{equation*}
(Y^{\text{c}})^{\prime} = \mathscr{F}^{\text{c}} + (\lambda_{-}^{\text{c}} I_{5} - \mathscr{A}^{\text{c}}) P^{0}.
\end{equation*}
Then, differentiating $R^{\text{c}}$ directly and substituting it into the resulting equation leads to
\begin{equation*}
(R^{\text{c}})^{\prime} = \lambda_{-}^{\text{c}}(\partial_{\eta} R_{-})^{\text{c}} + (\partial_{Y} R_{-})^{\text{c}} \big\{\mathscr{F}^{\text{c}} + (\lambda_{-}^{\text{c}} I_{5} - \mathscr{A}^{\text{c}}) P^{0}\big\}.
\end{equation*}
Therefore, the quantities $\mathfrak{b}_{1}$ and $\mathfrak{b}_{2}$ involve only the derivatives of the coefficient, the state $Y^{0}$, and its first derivative traces. It follows that their continuity is a consequence of the established regularity. This completes the proof.
\end{proof}

It follows from Lemma \ref{Lem-Riccatiamplitude} that the amplitude $\mathfrak{a}$ of the weak discontinuity satisfies the initial value problem for the following ordinary differential equation
\begin{equation}\label{RicEq-InitialProb}
\begin{aligned}
\frac{\mathrm{d} \mathfrak{a}(\xi)}{\mathrm{d} \xi} + \mathfrak{b}_{1}(\xi) \mathfrak{a}(\xi) + \mathfrak{b}_{2}(\xi) \mathfrak{a}^{2}(\xi) &= 0,\\
\mathfrak{a}(L) &= \frac{\Sigma_{1} - p_{a}^{\prime}(L)}{\lambda_{-}(B)}.
\end{aligned}
\end{equation}
Next, under appropriate assumptions, we first obtain the explicit solution of (\ref{RicEq-InitialProb}) and proceed to discuss its blow up criterion.

\begin{lemma}\label{Lem-amplitude-representation}
Let $\mathfrak{a}$ be the amplitude in Lemma \ref{Lem-Riccatiamplitude}, and set
\begin{equation*}
\mathfrak{a}_{\text{in}} = \mathfrak{a}(L),\quad \mathfrak{B}_{1}(\xi) = \int_{L}^{\xi} \mathfrak{b}_{1}(s) \mathrm{d} s, \quad D_{\mathfrak{a}}(\xi) = 1 + \mathfrak{a}_{\text{in}} \int_{L}^{\xi} \mathfrak{b}_{2}(s) \exp\{- \mathfrak{B}_{1}(s)\} \mathrm{d} s.
\end{equation*}
Then, throughout its interval of existence,
\begin{equation}\label{amplitude-representation}
\mathfrak{a}(\xi) = \frac{\mathfrak{a}_{\text{in}} \exp\{- \mathfrak{B}_{1}(\xi)\}}{D_{\mathfrak{a}}(\xi)}, \quad D_{\mathfrak{a}}(\xi) > 0.
\end{equation}
In particular, $\mathfrak{a}$ vanishes identically whenever $\mathfrak{a}_{\text{in}} = 0$. Otherwise, $\mathfrak{a}$ remains nonzero and retains the sign of $\mathfrak{a}_{\text{in}}$.

Furthermore, for a continuation of the scalar equation \eqref{jump-amplitude-riccati}, suppose that $D_{\mathfrak{a}}$ has a finite first zero at $\xi_{*}$ and that $\mathfrak{b}_{1}$ remains bounded on $[L, \xi_{*})$. Thus $|\mathfrak{a}(\xi)| \longrightarrow \infty$ as $\xi \uparrow \xi_{*}$.
\end{lemma}

\begin{proof}
If $\mathfrak{a}_{\text{in}} = 0$, uniqueness for the scalar initial value problem gives $\mathfrak{a} \equiv 0$, in which case the representation holds with $D_{\mathfrak{a}} \equiv 1$.
	
When $\mathfrak{a}_{\text{in}} \neq 0$, noting that the right hand side of $\mathfrak{a}^{\prime} = -\mathfrak{b}_{1} \mathfrak{a} - \mathfrak{b}_{2} \mathfrak{a}^{2}$ is locally Lipschitz in $\mathfrak{a}$, we deduce from uniqueness that $\mathfrak{a}$ cannot vanish at any point of its interval of existence. Indeed, the solution through a zero value is identically zero, contradicting $\mathfrak{a}(L) \neq 0$.
	
Introducing
\begin{equation*}
\mathfrak{w}(\xi) \doteq \exp\{\mathfrak{B}_{1}(\xi)\} \mathfrak{a}(\xi)
\end{equation*}
and applying the Riccati equation \eqref{jump-amplitude-riccati}, we obtain
\begin{equation*}
\mathfrak{w}^{\prime} = \exp\{\mathfrak{B}_{1}\}(\mathfrak{a}^{\prime} + \mathfrak{b}_{1} \mathfrak{a}) = - \mathfrak{b}_{2} \exp\{- \mathfrak{B}_{1}\} \mathfrak{w}^{2}.
\end{equation*}
As $\mathfrak{w} \neq 0$, integration of $(1/\mathfrak{w})^{\prime} = \mathfrak{b}_{2} \exp\{- \mathfrak{B_{1}}\}$ derives
\begin{equation*}
\frac{1}{\mathfrak{w}(\xi)} = \frac{1}{\mathfrak{a}_{\text{in}}} + \int_{L}^{\xi} \mathfrak{b}_{2}(s) \exp\{- \mathfrak{B_{1}}(s)\} \mathrm{d} s = \frac{D_{\mathfrak{a}}(\xi)}{\mathfrak{a}_{\text{in}}}.
\end{equation*}
This proves \eqref{amplitude-representation} and shows that $D_{\mathfrak{a}}$ cannot vanish while $\mathfrak{a}$ remains finite. In view of $D_{\mathfrak{a}}(L) = 1$, continuity implies that $D_{\mathfrak{a}} > 0$ throughout the interval of existence. The assertions concerning nonvanishing and sign follow immediately.
	
Conversely, \eqref{amplitude-representation} directly satisfies the scalar equation wherever $D_{\mathfrak{a}} \neq 0$. Thus, if $D_{\mathfrak{a}}$ has a first zero at $\xi_{*}$, it represents the scalar solution on $[L, \xi_{*})$. If $|\mathfrak{b}_{1}(\xi)| \leq M_{\text{wd}} \ (L \leq \xi < \xi_{*})$, it follows that $\exp\{-\mathfrak{B}_{1}(\xi)\} \geq \exp\{-M_{\text{wd}} (\xi_{*} - L)\}$. Consequently,
\begin{equation*}
|\mathfrak{a}(\xi)| \geq \frac{|\mathfrak{a}_{\text{in}}| \exp\{-M_{\text{wd}} (\xi_{*} - L)\}}{D_{\mathfrak{a}}(\xi)} \longrightarrow \infty \quad \text{as} \quad \xi \uparrow \xi_{*}.
\end{equation*}
This completes the proof.
\end{proof}

\begin{lemma}\label{Lem-negative-quadratic-coefficient}
The quadratic coefficient $\mathfrak{b}_{2}$ in Lemma \ref{Lem-Riccatiamplitude} satisfies
\begin{equation}\label{quadratic-coefficient-cylindrical}
\mathfrak{b}_{2} = \lambda_{-} \frac{(\gamma + 1) q^{2}} {2 \rho c^{2}(q^{2} - c^{2})} < 0
\end{equation}
at each admissible coefficient state $(\eta, Y)$ with $\theta = 0$ and $\eta, r > 0$. Moreover, for every compact set $\mathcal{K}$ of these states, an admissible neighborhood $\mathcal{K}_{wd}$ of $\mathcal{K}$ and a constant $\beta_{\mathcal{K}} > 0$ exist such that
\begin{equation*}
\mathfrak{b}_{2} \leq - \beta_{\mathcal{K}} \quad \text{on} \quad \mathcal{K}_{wd}.
\end{equation*}
\end{lemma}

\begin{proof}
Recalling the expression of the acoustic eigenvalue formula leads to
\begin{equation*}
\lambda_{-} = \frac{r \rho q}{2M \eta}\frac{c^{2} \sin \theta - c \sqrt{q^{2} - c^{2}} \cos \theta}{q^{2} \cos^{2} \theta - c^{2}}.
\end{equation*}
Specifically, at $\theta = 0$ we have
\begin{equation*}
\lambda_{-} = - \frac{r \rho qc}{2M \eta \sqrt{q^{2} - c^{2}}}, \quad R_{-} = (- \sigma, 1, 0, 0, 0)^{\top}, \quad \sigma = \frac{q^{2} - c^{2}}{\rho c q^{2}}.
\end{equation*}
Consequently,
\begin{equation}\label{quadratic-coefficient-directional}
\mathfrak{b}_{2} = \partial_{p}\lambda_{-} - \sigma \partial_{\theta} \lambda_{-}.
\end{equation}
All expressions below are evaluated at $\theta = 0$ unless otherwise indicated.
	
Taking $S, Z, r, \eta$ fixed, we obtain from the equation of state and Bernoulli relation that
\begin{equation*}
\partial_{p} \rho = \frac{1}{c^{2}}, \quad \partial_{p} c = \frac{\gamma - 1}{2 \rho c}, \quad \partial_{p} \mathfrak{h} = \frac{1}{\rho}, \quad \partial_{p} q = - \frac{1}{\rho q}.
\end{equation*}
In particular,
\begin{equation*}
\partial_{p} (q^{2} - c^{2}) = 2q \partial_{p} q - 2c \partial_{p} c = - \frac{\gamma + 1}{\rho}.
\end{equation*}
Differentiation of the zero angle expression for $\lambda_{-}$ with respect to $p$ derives
\begin{equation}\label{incoming-speed-pressure-derivative}
\frac{\partial_{p} \lambda_{-}}{\lambda_{-}} = \frac{\partial_{p} \rho}{\rho} + \frac{\partial_{p} q}{q} + \frac{\partial_{p} c}{c} - \frac{\partial_{p} (q^{2} - c^{2})}{2 (q^{2} - c^{2})} = \frac{\gamma + 1}{2\rho c^{2}} - \frac{1}{\rho q^{2}} + \frac{\gamma + 1}{2\rho (q^{2} - c^{2})}.
\end{equation}
Noting that $\rho, q, c$ are independent of $\theta$, for the angle derivative we differentiate $\lambda_{-}$ first and then set $\theta = 0$, which yields
\begin{equation*}
\partial_{\theta} \lambda_{-}\big|_{\theta = 0} = \frac{r \rho q c^{2}}{2M \eta (q^{2} - c^{2})}.
\end{equation*}
It follows that
\begin{equation}\label{incoming-speed-angle-contribution}
- \sigma \partial_{\theta} \lambda_{-} = - \frac{rc}{2M \eta q \sqrt{q^{2} - c^{2}}} = \frac{\lambda_{-}}{\rho q^{2}}.
\end{equation}
Combining \eqref{quadratic-coefficient-directional}--\eqref{incoming-speed-angle-contribution} gives
\begin{equation*}
\mathfrak{b}_{2} = \lambda_{-} \Bigg(\frac{\gamma + 1}{2 \rho c^{2}} + \frac{\gamma + 1}{2 \rho (q^{2} - c^{2})}\Bigg) = \lambda_{-} \frac{(\gamma + 1) q^{2}} {2 \rho c^{2} (q^{2} - c^{2})}.
\end{equation*}
Applying the facts that all factors other than $\lambda_{-}$ are positive and that $\lambda_{-} < 0$, we establish \eqref{quadratic-coefficient-cylindrical}.
	
Finally, since $\mathfrak{b}_{2}$ is continuous on the admissible coefficient domain, for a compact set $\mathcal K$ as in the statement, let
\begin{equation*}
m_{\mathcal{K}} \doteq \min_{\mathcal{K}}(- \mathfrak{b}_{2}) > 0.
\end{equation*}
By virtue of continuity, one can find an admissible neighborhood $\mathcal{K}_{wd}$ of $\mathcal{K}$ on which
\begin{equation*}
\mathfrak{b}_{2} \leq - \frac{m_{\mathcal{K}}}{2}.
\end{equation*}
Choosing $\beta_{\mathcal{K}} = m_{\mathcal{K}}/2$ completes the proof.
\end{proof}

It follows from Lemma \ref{Lem-negative-quadratic-coefficient} and $\mathfrak{a}_{\text{in}} < 0$ that
\begin{equation*}
D_{\mathfrak{a}}(\xi) = 1 + \mathfrak{a}_{\text{in}} \int_{L}^{\xi} \mathfrak{b}_{2}(s) \exp\{- \mathfrak{B}_{1}(s)\} \mathrm{d} s \geq 1.
\end{equation*}
on any interval where $\mathfrak{b}_{2} < 0$. Consequently, $\mathfrak{a}$ cannot blow up through the vanishing of the denominator in \eqref{amplitude-representation}, and its possible blow-up is determined by the numerator, to which we now turn.

\begin{lemma}\label{Lem-compatibility-defect-amplitude}
Following the notation of Lemma \ref{Lem-amplitude-representation}, assume that $\mathfrak{b}_{2} < 0$ on the interface interval under consideration. Set
\begin{equation*}
\kappa_{B} \doteq - \lambda_{-}(B) > 0, \quad J_{\mathfrak{b}_{2}}(\xi) \doteq \int_{L}^{\xi} |\mathfrak{b}_{2}(s)| \exp\{-\mathfrak{B}_{1}(s)\} \mathrm{d} s.
\end{equation*}
Then we have
\begin{equation}\label{amplitude-defect-representation}
D_{\mathfrak{a}}(\xi) = 1 + \frac{\Delta_{1}}{\kappa_{B}} J_{\mathfrak{b}_{2}}(\xi), \quad \mathfrak{a}(\xi) = - \frac{\Delta_{1} \exp\{- \mathfrak{B}_{1}(\xi)\}} {\kappa_{B} + \Delta_{1} J_{\mathfrak{b}_{2}}(\xi)}.
\end{equation}
	
Furthermore, when $\Delta_{1} \geq 0$, we obtain
\begin{equation}\label{nonnegative-defect-amplitude-bound}
D_{\frak{a}}(\xi) \geq 1, \quad |\mathfrak{a}(\xi)| \leq \frac{\Delta_{1}}{\kappa_{B}} \exp\{- \mathfrak{B}_{1}(\xi)\}.
\end{equation}
In particular, for every compact interval $[L, X]$ of existence,
\begin{equation}\label{amplitude-uniform-defect-bound}
\norm{\mathfrak{a}}_{C^{0}([L, X])} \leq \frac{\Delta_{1}}{\kappa_{B}} \exp\Bigg(\int_{L}^{X} |\mathfrak{b}_{1}(s)| \mathrm{d} s\Bigg).
\end{equation}
For a continuation of the scalar equation with $\Delta_{1} < 0$, a finite first zero at $\xi_{*}$ of the denominator exists precisely when
\begin{equation}\label{negative-defect-threshold}
J_{\mathfrak{b}_{2}}(\xi_{*}) = \frac{\kappa_{B}}{|\Delta_{1}|}.
\end{equation}
Provided $\mathfrak{b}_{1}$ is bounded on $[L, \xi_{*})$, one gets $\mathfrak{a}(\xi) \longrightarrow +\infty$ as $\xi \uparrow \xi_{*}$.
\end{lemma}

\begin{proof}
Applying $\mathfrak{b}_{2} < 0$ yields
\begin{equation*}
\int_{L}^{\xi} \mathfrak{b}_{2}(s) \exp\{-\mathfrak{B}_{1}(s)\} \mathrm{d} s = - J_{\mathfrak{b}_{2}}(\xi).
\end{equation*}
Substituting into the representation from Lemma \ref{Lem-amplitude-representation} gives
\begin{equation*}
D_{\mathfrak{a}}(\xi) = 1 - \mathfrak{a}_{\text{in}} J_{\mathfrak{b}_{2}}(\xi) = 1 + \frac{\Delta_{1}}{\kappa_{B}} J_{\mathfrak{b}_{2}}(\xi) \quad \text{and} \quad \mathfrak{a}(\xi) = - \frac{\Delta_{1} \exp\{-\mathfrak{B}_{1}(\xi)\}}{\kappa_{B} + \Delta_{1} J_{\mathfrak{b}_{2}}(\xi)}.
\end{equation*}
This proves \eqref{amplitude-defect-representation}.
	
Since the integrand defining $J_{\mathfrak{b}_{2}}$ is continuous and strictly positive, it follows that
\begin{equation*}
J_{\mathfrak{b}_{2}}(L) = 0, \quad J_{\mathfrak{b}_{2}}^{\prime}(\xi) = |\mathfrak{b}_{2}(\xi)| \exp\{- \mathfrak{b}_{2}(\xi)\} > 0.
\end{equation*}
If $\Delta_{1} \geq 0$, we immediately deduce $D_{\mathfrak{a}} \geq 1$ and
\begin{equation*}
|\mathfrak{a}(\xi)| = \frac{\Delta_{1} \exp\{- \mathfrak{B_{1}}(\xi)\}}{\kappa_{B} + \Delta_{1} J_{\mathfrak{b}_{2}}(\xi)} \leq \frac{\Delta_{1}}{\kappa_{B}} \exp\{- \mathfrak{B}_{1}(\xi)\}.
\end{equation*}
Moreover, for $L \leq \xi \leq X$,
\begin{equation*}
- \mathfrak{B}_{1}(\xi) = - \int_{L}^{\xi} \mathfrak{b}_{1}(s) \mathrm{d} s \leq \int_{L}^{X} |\mathfrak{b}_{1}(s)| \mathrm{d} s.
\end{equation*}
Taking the supremum proves \eqref{amplitude-uniform-defect-bound}.
	
If $\Delta_{1} < 0$, then
\begin{equation*}
D_{\mathfrak{a}}(\xi) = 1 - \frac{|\Delta_{1}|}{\kappa_{B}} J_{\mathfrak{b}_{2}}(\xi), \quad D_{\mathfrak{a}}^{\prime}(\xi) = - \frac{|\Delta_{1}|}{\kappa_{B}} |\mathfrak{b}_{2}(\xi)| \exp\{- \mathfrak{B}_{1}(\xi)\} < 0.
\end{equation*}
Combining $D_{\mathfrak{a}}(L) = 1$ with its continuity and strict monotonicity, we conclude that a finite first zero occurs precisely when $J_{\mathfrak{b}_{2}}$ attains the threshold in \eqref{negative-defect-threshold}. Before this zero,
\begin{equation*}
\mathfrak{a}(\xi) = \frac{|\Delta_{1}| \exp\{- \mathfrak{B}_{1}(\xi)\}}{\kappa_{B} - |\Delta_{1}| J_{\mathfrak{b}_{2}}(\xi)} > 0.
\end{equation*}
If $|\mathfrak{b}_{1}| \leq M_{\text{wd}}$ on $[L, \xi_{*})$, then
\begin{equation*}
|\Delta_{1}| \exp\{- \mathfrak{B}_{1}(\xi)\} \geq |\Delta_{1}| \exp\{-M_{\text{wd}} (\xi_{*} - L)\} > 0,
\end{equation*}
whereas the denominator tends to zero from above. Consequently, $\mathfrak{a}(\xi) \longrightarrow +\infty$ as $\xi \uparrow \xi_{*}$.
\end{proof}

The above amplitude representation \eqref{amplitude-representation} indicates possible mechanisms for the derivative jump to blow up. We now consider the exactly cylindrical nozzle under constant external pressure to further investigate these mechanisms.

\begin{theorem}\label{Thm-conditional-axis-amplification}
Let the nozzle be the straight cylinder $f(x) \equiv R_{0}$, and assume \eqref{SuffCond-BackExtend} and $p_{a}(x) \equiv p_{\text{in}}(L)$.

$\mathrm{(i)}$. There is a unique $\xi_{\mathfrak{a}} > L$ such that
\begin{equation*}
\int_{L}^{\xi_{\mathfrak{a}}}[- \lambda_{-}^{\text{in}}(s)] \mathrm{d} s = 1,
\end{equation*}
that is, the characteristic $\Gamma$ issued from the lip reaches the axis $\eta = 0$ at $\xi = \xi_{\mathfrak{a}}$.

$\mathrm{(ii)}$. Suppose that the solution $Y$ of Theorem \ref{Thm-PhysicalJet} can be continued on every compact subinterval of $[L, \xi_{\mathfrak{a}})$ as a continuous and piecewise $C^{1}$ solution with a single incoming characteristic interface $\eta = \chi(\xi)$. Then $Y = Y_{\text{in}}$ below this interface, and there is a constant $C_{\mathfrak{a}} < 0$ such that
\begin{equation}\label{conditional-axis-limits}
\lim_{\xi \uparrow \xi_{\mathfrak{a}}} \frac{\chi(\xi)}{\xi_{\mathfrak{a}} - \xi} = - \lambda_{-}^{\text{in}}(\xi_{\mathfrak{a}}) > 0, \quad \lim_{\xi \uparrow \xi_{a}} \mathfrak{a}(\xi) \sqrt{\chi(\xi)} = C_{\mathfrak{a}}.
\end{equation}
Moreover, along the physical interface $r = \chi_{\text{phys}}(x)$, we have
\begin{equation*}
\llbracket \partial_{r} p \rrbracket = \frac{\mathfrak{a}}{R_{0}}, \quad \partial_{r} p^{+} \longrightarrow - \infty \quad \text{as} \quad \xi \uparrow \xi_{\mathfrak{a}}.
\end{equation*}
\end{theorem}

\begin{proof}
The proof is divided into the following four steps.

\textbf{Step 1}. To begin with, we determine the incoming characteristic interface $\eta = \chi(\xi)$ that corresponds to the inner annular solution. By virtue of assumption \eqref{SuffCond-BackExtend} and recalling \eqref{Bound-InnerSolu}, there exists positive constants $\lambda_{*}$ and $\lambda^{*}$ such that  $0 < \lambda_{*} \leq - \lambda_{-}^{\text{in}}(\xi) \leq \lambda^{*} < \infty$. Proposition \ref{Prop-FirstDerivJumpRela} then gives $\chi^{\prime}(\xi) = \lambda_{-}^{\text{in}}(\xi), \ \chi(L) = 1$ on the interface $\Gamma$. This further yields
\begin{equation*}
\chi(\xi) = 1 + \int_{L}^{\xi} \lambda_{-}^{\text{in}}(s) \mathrm{d} s.
\end{equation*}
Thanks to $\lambda_{-}^{\text{in}} < 0$, the resulting curve possesses a unique finite first zero $\xi_{\mathfrak{a}} > L$, with $1/\lambda^{*} \leq \xi_{\mathfrak{a}} - L \leq 1/\lambda_{*}$. For $\xi < \xi_{\mathfrak{a}}$,
\begin{equation*}
\chi(\xi) = \int_{\xi}^{\xi_{\mathfrak{a}}} \Big[- \lambda_{-}^{\text{in}}(s)\Big] \mathrm{d} s,
\end{equation*}
and therefore
\begin{equation}\label{interface-axis-comparison}
\lambda_{*}(\xi_{\mathfrak{a}} - \xi) \leq \chi(\xi) \leq \lambda^{*}(\xi_{\mathfrak{a}} - \xi).
\end{equation}
Continuity of $\lambda_{-}^{\text{in}}$ at $\xi_{\mathfrak{a}}$ proves the first limit in \eqref{conditional-axis-limits}.

\textbf{Step 2}. We next proceed to compute the coefficients $\mathfrak{b}_{1}$ and $\mathfrak{b}_{2}$. Expression \eqref{acoustic-eq} shows that the matrix $\mathfrak{A}$ can be represented as follows
\begin{equation*}
\mathfrak{A} = \begin{pmatrix}
\mathfrak{a}_{1} & \mathfrak{a}_{2}\\
\mathfrak{a}_{2} & \mathfrak{a}_{3}
\end{pmatrix} = \frac{2M \eta}{r} \begin{pmatrix}
q \cos \theta & - \dfrac{\sin \theta}{\rho q}\\
- \dfrac{\sin \theta}{\rho q} & \dfrac{\cos \theta ( q^{2} - c^{2})}{\rho^{2} c^{2} q^{3}}
\end{pmatrix} \doteq \frac{2M \eta}{r} \widetilde{\mathfrak{A}}(\theta, p, S, Z).
\end{equation*}
Then the definition of $\mathscr{A}$ ensures the existence of a matrix $\widetilde{\mathscr{A}}(\theta, p, S, Z)$ for which
\begin{equation*}
\mathscr{A} = \frac{r}{2M \eta} \widetilde{\mathscr{A}}(\theta, p, S, Z).
\end{equation*}
Therefore, for the inner solution $Y_{\text{in}}$, a direct calculation yields
\begin{equation*}
\partial_{\eta} \mathscr{A} + \partial_{Y} \mathscr{A} [P^{0}] = \partial_{\eta} \mathscr{A} + R_{0} \partial_{r} \mathscr{A} = \frac{R_{0} \eta - r}{2M \eta^{2}} \widetilde{\mathscr{A}} = 0 \quad \text{and} \quad \partial_{Y} \mathscr{A} [R^{\text{c}}] P^{0} = 0.
\end{equation*}
The coefficient formula in Lemma \ref{Lem-Riccatiamplitude} consequently reduces to
\begin{equation*}
\mathfrak{b}_{1} = \ell^{\text{c}} (R^{\text{c}})^{\prime} - \ell^{\text{c}} \partial_{Y} \mathscr{F} R^{\text{c}}.
\end{equation*}
	
Define
\begin{equation*}
\mathcal{S}_{\text{reac}}(p, S, Z) \doteq \frac{(\gamma - 1) \mathfrak{q}_{0} \rho \varphi(T) Zq}{q^{2} - c^{2}} \quad \text{and} \quad \sigma_{\text{in}} = \frac{\sqrt{u_{\text{in}}^{2} - c_{\text{in}}^{2}}}{\rho_{\text{in}} c_{\text{in}} u_{\text{in}}^{2}}.
\end{equation*}
Accordingly, the left and right eigenvectors of the matrix $\mathscr{A}$ are given by
\begin{equation*}
R^{\text{c}} = (- \sigma_{\text{in}}, 1, 0, 0, 0)^{\top}, \quad \ell^{\text{c}} = \Big(- \frac{1}{2 \sigma_{\text{in}}}, \frac{1}{2}, 0, 0, 0\Big).
\end{equation*}
Hence, we get
\begin{equation*}
\ell^{\text{c}} (R^{\text{c}})^{\prime} = \frac{\sigma_{\text{in}}^{\prime}}{2 \sigma_{\text{in}}}.
\end{equation*}
 Differentiating the right hand side of the system \eqref{GovernEq-MatrixForm} and restricting it to the inner solution $Y_{\text{in}}$ derives
\begin{equation*}
\begin{aligned}
\partial_{\theta} \mathscr{F}^{(\theta)} = \frac{p_{\text{in}}^{\prime}}{\rho_{\text{in}} u_{\text{in}}^{2}}, \quad \partial_{p} \mathscr{F}^{(\theta)} = 0, \quad \partial_{\theta} \mathscr{F}^{(p)} = - \frac{1}{\mathfrak{a}_{3} \chi}, \quad \partial_{p} \mathscr{F}^{(p)} = \partial_{p} \mathcal{S}_{\text{reac}}(p_{\text{in}}, S_{\text{in}}, Z_{\text{in}}),
\end{aligned}
\end{equation*}
where the superscript denotes the corresponding entry in $\mathscr{F}$. Moreover, the above expressions demonstrate that the third equation contributes to the geometric source term. Using $- \sigma_{\text{in}}/(\mathfrak{a}_{3})_{\text{in}} = \lambda_{-}^{\text{in}}$, we obtain
\begin{equation*}
\ell^{\text{c}} \partial_{Y} \mathscr{F} R^{\text{c}} = \frac{p_{\text{in}}^{\prime}}{2 \rho_{\text{in}} u_{\text{in}}^{2}} - \frac{\lambda_{-}^{\text{in}}}{2 \chi} + \frac{1}{2}\partial_{p} \mathcal S_{\text{reac}} (p_{\text{in}}, S_{\text{in}}, Z_{\text{in}}).
\end{equation*}
Consequently,
\begin{equation}\label{cylindrical-linear-coefficient}
\mathfrak{b}_{1} = \mathfrak{b}_{1}^{0} + \frac{\chi^{\prime}}{2 \chi},
\end{equation}
where
\begin{equation*}
\mathfrak{b}_{1}^{0} \doteq \frac{\sigma_{\text{in}}^{\prime}}{2 \sigma_{\text{in}}} - \frac{p_{\text{in}}^{\prime}}{2 \rho_{\text{in}} u_{\text{in}}^{2}} - \frac{1}{2} \partial_{p} \mathcal{S}_{\text{reac}}(p_{\text{in}}, S_{\text{in}}, Z_{\text{in}}).
\end{equation*}
The regularity and strict bounds of the inner solution $Y_{\text{in}}$ imply that $\mathfrak{b}_{1}^{0}$ extends continuously to $\xi_{\mathfrak{a}}$. In addition, Lemma \ref{Lem-negative-quadratic-coefficient} gives
\begin{equation*}
\mathfrak{b}_{2} = \lambda_{-}^{\text{in}} \frac{(\gamma + 1) u_{\text{in}}^{2}}{2 \rho_{\text{in}} c_{\text{in}}^{2} (u_{\text{in}}^{2} - c_{\text{in}}^{2})},
\end{equation*}
which likewise has a continuous negative extension to $\xi_{\mathfrak{a}}$.

\textbf{Step 3}. In this step, we consider the limit of the amplitude $\mathfrak{a}(\xi)$ mentioned above. Let
\begin{equation*}
\mathfrak{B}_{\text{reg}}(\xi) \doteq \int_{L}^{\xi} \mathfrak{b}_{1}^{0}(s) \mathrm{d} s.
\end{equation*}
Substituting the above expression into (\ref{cylindrical-linear-coefficient}) and applying $\chi(L) = 1$, we deduce
\begin{equation*}
\mathfrak{B}_{1}(\xi) = \mathfrak{B}_{\text{reg}}(\xi) + \frac{1}{2} \log \chi(\xi) \quad \text{and} \quad \exp\{- \mathfrak{B}_{1}(\xi)\} = \exp\{- \mathfrak{B}_{\text{reg}}(\xi)\} \chi(\xi)^{-1/2}.
\end{equation*}
The bounds in \eqref{interface-axis-comparison} and the boundedness of $\mathfrak{b}_{1}^{0}, \mathfrak{b}_{2}$ yield
\begin{equation*}
\int_{L}^{\xi_{\mathfrak{a}}} |\mathfrak{b}_{2}(s)| \exp\{- \mathfrak{B}_{\text{reg}}(s)\} \chi(s)^{-1/2} \mathrm{d} s \leq C \int_{L}^{\xi_{\mathfrak{a}}}(\xi_{\mathfrak{a}} - s)^{-1/2} \mathrm{d} s < \infty.
\end{equation*}
Therefore,
\begin{equation*}
I_{\mathfrak{a}} \doteq \int_{L}^{\xi_{\mathfrak{a}}} \mathfrak{b}_{2}(s) \exp\{- \mathfrak{B}_{\mathrm{reg}}(s)\} \chi(s)^{-1/2} \mathrm{d} s
\end{equation*}
is finite and strictly negative.
	
Since the nozzle is cylindrical and the exterior pressure is constant, $\mathfrak{a}_{\text{in}} = p_{\text{in}}^{\prime}(L)/\lambda_{-}^{\text{in}}(L) < 0$. An application of Lemma \ref{Lem-amplitude-representation} then arrives at
\begin{equation}\label{AmpAsympBehav}
D_{\mathfrak{a}}(\xi) \longrightarrow D_{\mathfrak{a},*} \doteq 1 + \mathfrak{a}_{\text{in}} I_{\mathfrak{a}} > 1 \quad \text{and} \quad \mathfrak{a}(\xi) \sqrt{\chi(\xi)} \longrightarrow C_{\mathfrak{a}} \doteq \frac{\mathfrak{a}_{\text{in}} \exp\{- \mathfrak{B}_{\text{reg}}(\xi_{\mathfrak{a}})\}}{D_{\mathfrak{a}, *}} < 0.
\end{equation}

\textbf{Step 4}. Lastly, we investigate the pressure jump at the physical interface. In view of Theorem \ref{Thm-PhysicalJet}, we have
\begin{equation*}
r = \chi_{\text{phys}}(\xi) \doteq r(\xi, \chi(\xi)) = R_{0} \chi(\xi).
\end{equation*}
It follows that its common state satisfies
\begin{equation*}
r^{\text{c}} = R_{0} \chi, \quad \rho^{\text{c}} u^{\text{c}} = \mathfrak{j}, \quad 2M = \mathfrak{j} R_{0}^{2}.
\end{equation*}
The radius constraint \eqref{Radius-Constr} therefore implies
\begin{equation*}
\partial_{\eta} r^{\nu}\big|_{\Gamma} = \frac{2M \chi}{R_{0} \chi \mathfrak{j}} = R_{0}, \qquad \nu\in\{0,+\}.
\end{equation*}
By $\xi = x$, we know that $\llbracket \partial_{r} p \rrbracket = \llbracket \partial_{\eta} p \rrbracket/R_{0} = \mathfrak{a}/R_{0}$. Recalling the solution in $\mathfrak{D}_{\text{e,l}}^{-}$ coincides with the inner solution $Y_{\text{in}}$, one deduces that its radial derivative is zero on that side up to the interface. Combining it with \eqref{AmpAsympBehav}, we conclude
\begin{equation*}
\partial_{r} p^{0}\big|_{\Gamma} = 0, \quad
\partial_{r} p^{+}\big|_{\Gamma} = \frac{\mathfrak{a}}{R_{0}} \longrightarrow -\infty.
\end{equation*}
All interface identities have been used only on compact intervals preceding $\xi_{\mathfrak{a}}$, as permitted by the continuation hypothesis. This completes the proof.
\end{proof}

\vspace{0.6cm}
\noindent \textbf{ACKNOWLEDGMENTS}

This work is supported by the National Natural Science Foundation of China (12061084), and the Project of Yunnan Provincial Department of Education Science Research Fund (2026Y0149).
\vspace{0.2cm}

\noindent \textbf{AUTHOR DECLARATIONS}
\vspace{0.4cm}

\noindent \textbf{Conflict of Interest}

The authors declare no conflicts of interest.

\vspace{0.6cm}

\noindent \textbf{AUTHORS}

\noindent  Hongbing Jiang, Department of Mathematics, Yunnan University, Kunming, Yunnan 650091, China. E-mail\,$:$  jianghongbing@stu.ynu.edu.cn (H.Jiang)\\

\noindent  Hanchun Yang, Department of Mathematics, Yunnan University, Kunming, Yunnan 650091, China. E-mail\,$:$  hyang@ynu.edu.cn (H.Yang)\\

\noindent  Xuzhou Yang, School of Mathematics, Yunnan Normal University, Kunming {650500}, China. E-mail\,$:$  yxz@ynnu.edu.cn (X.Yang)

\end{document}